\documentclass[11pt, reqno]{amsart}
\usepackage{amssymb,latexsym,amsmath,amsfonts,mathdots,enumitem}
\usepackage{latexsym}
\usepackage[mathscr]{eucal}
\usepackage{colortbl,xcolor}
\usepackage{lmodern}
\usepackage{sansmathaccent}
\usepackage[latin1]{inputenc}
\usepackage{tikz}
\usepackage{physics}
\usetikzlibrary{shapes,arrows}
\allowdisplaybreaks
\usetikzlibrary{matrix,calc,shapes,arrows,positioning}
\pdfmapfile{+sansmathaccent.map}

\usepackage[a4paper,margin=27mm]{geometry}

\numberwithin{equation}{section}
\theoremstyle{plain}

\newtheorem{thm}{Theorem}[section]

\newtheorem{cor}[thm]{Corollary}
\newtheorem{lem}[thm]{Lemma}
\newtheorem{prop}[thm]{Proposition}
\theoremstyle{definition}
\newtheorem{defn}[thm]{Definition}
\newtheorem{rem}[thm]{Remark}

\numberwithin{equation}{section}

\def\C{{\mathbb C}}
\def\D{{\mathbb D}}

\def\beq{\begin{eqnarray}}
	\def\eeq{\end{eqnarray}}
\def\beqa{\begin{eqnarray*}}
	\def\eeqa{\end{eqnarray*}}

\def\beqn{\begin{equation}}
	\def\eeqn{\end{equation}}

\def\mg#1{}

\renewcommand{\epsilon}{\varepsilon}
\renewcommand{\phi}{\varphi}

\renewcommand{\sf}[1]{\textsf{#1}}

\renewcommand{\ker}[1]{\sf{ker}(#1)}

\numberwithin{equation}{section}
\allowdisplaybreaks[4] 

\setlist[enumerate]{font=\upshape,noitemsep, topsep=0pt} 
\setlist[itemize]{noitemsep, topsep=0pt}

\begin{document}
	
	\title[Operator theory on $G_{1,n}$]{Operator theory on domains arising from $\mu$-synthesis: functional models and rational dilation}
	\author{Aparna Gupta, \, Shubhankar Mandal, \, Avijit Pal, \ and \, Bhaskar Paul}

\address[A. Gupta] {Department of Mathematics, IIT Bhilai, 6th Lane Road, Jevra, Chhattisgarh 491002}
	\email{A. Gupta:aparnagupta@iitbhilai.ac.in}
	
\address[S. Mandal]{Department of Mathematics, IIT Bhilai, 6th Lane Road, Jevra, Chhattisgarh 491002}
\email{S. Mandal:shubhankarm@iitbhilai.ac.in}

\address[A. Pal]{Department of Mathematics, IIT Bhilai, 6th Lane Road, Jevra, Chhattisgarh 491002 }
\email{A. Pal:avijit@iitbhilai.ac.in}
\address[B. Paul]{Department of Mathematics, IIT Bhilai, 6th Lane Road, Jevra, Chhattisgarh 491002}
	\email{B. Paul:bhaskarpaul@iitbhilai.ac.in} 
\subjclass[2020]{Primary 47A13, 47A20, 47A25;
Secondary 47A15, 47A45, 47B32.}	
	\keywords{Spectral sets; fundamental operators;
canonical decomposition; Wold decomposition;
functional models; invariant subspaces;
rational dilation; cotangent operator spaces.}

	\begin{abstract}
We develop an operator theory for the domains $G_{1,n}$
arising from the structured singular value associated with
a scalar block and a repeated scalar block. For commuting
tuples of bounded operators having
$\Gamma_{1,n}=\overline{G_{1,n}}$ as a spectral set, we
establish the existence and uniqueness of two families
of fundamental operators and investigate their structural
properties. We obtain a canonical decomposition of
$\Gamma_{1,n}$-contractions, characterize
$\Gamma_{1,n}$-unitaries and $\Gamma_{1,n}$-isometries,
and establish a Wold-type decomposition for the latter.
We construct functional models for pure
$\Gamma_{1,n}$-isometries in terms of multiplication
operators with paired affine operator-valued symbols on
vector-valued Hardy spaces and obtain a complete set of
unitary invariants. These models lead to a
Beurling--Lax--Halmos-type characterization of common
invariant subspaces and a description of common
co-invariant and reducing subspaces. Finally, we establish
that the closed tetrablock is a linear retract of
$\Gamma_{1,n}$ and, invoking the recent result of Mandal
and Ray, deduce the failure of rational dilation on
$\Gamma_{1,n}$ for every positive integer $n$. We further
investigate the associated cotangent operator-space
embeddings and the transfer of Parrott-type homomorphisms.
\end{abstract}
\maketitle
	
	\section{Introduction}

The theory of spectral sets provides a natural framework for
investigating the interplay between the geometry of domains in
several complex variables and the structure of commuting tuples
of bounded operators on Hilbert spaces. A fundamental problem
in this theory is to determine whether a contractive functional
calculus associated with a commuting tuple admits a commuting
normal dilation supported on an appropriate boundary of the
underlying domain. In the one-variable setting, the classical
dilation theorem of Sz.-Nagy and von Neumann's inequality
provide an affirmative answer for contractions \cite{sz}.
And\^o's theorem extends this phenomenon to pairs of commuting
contractions \cite{Ando}. However, the corresponding assertion
fails in higher dimensions, as demonstrated by Parrott's
example \cite{Parrott}. Arveson's dilation theorem \cite{Arv}
places these questions in the framework of completely
contractive representations by establishing the equivalence
between complete spectral sets and normal boundary dilations.
An important class of domains arising naturally in this
context is associated with the structured singular value,
a notion introduced in connection with problems in robust
control and $\mu$-synthesis. For positive integers
$r_1,\ldots,r_s$ satisfying $\sum_{j=1}^{s}r_j=m$, consider
the matrix subspace
\[
E(m;s;r_1,\ldots,r_s)
=
\left\{
\operatorname{diag}(z_1I_{r_1},\ldots,z_sI_{r_s}):
z_1,\ldots,z_s\in\C
\right\}.
\]
The structured singular value of a matrix
$A\in\mathcal M_m(\C)$ with respect to
$E=E(m;s;r_1,\ldots,r_s)$ is defined by
\[
\mu_E(A)
=
\left(
\inf\left\{
\|Z\|:Z\in E,\ \det(I-AZ)=0
\right\}
\right)^{-1},
\]
where $\mu_E(A)=0$ if the set appearing in the infimum
is empty. The study of the associated structured
singular-value balls leads naturally to coefficient domains
determined by the nonvanishing of certain multivariable
polynomials.
In this article, we are concerned with the structure
\[
E(n+1;2;1,n)
=
\left\{
\operatorname{diag}(z,wI_n):z,w\in\C
\right\},
\]
where $n$ is a positive integer. To explain the coefficient
structure associated with this matrix subspace, let
\[
A=
\begin{pmatrix}
a&b\\
c&D
\end{pmatrix}
\in\mathcal M_{n+1}(\C),
\]
where the block decomposition corresponds to the partition
$1+n$. By the multilinearity of the determinant, the
polynomial
\[
\det\bigl(I_{n+1}-A\operatorname{diag}(z,wI_n)\bigr)
\]
has degree at most one in $z$ and at most $n$ in $w$.
Consequently, there exist coefficient vectors
\[
\textbf{x}=(x_1,\ldots,x_{n+1})\in\C^{n+1},
\qquad
\textbf{y}=(y_1,\ldots,y_n)\in\C^n
\]
such that
\begin{equation}\label{eq:intro-determinant}
\det\bigl(I_{n+1}-A\operatorname{diag}(z,wI_n)\bigr)
=
Q_{\textbf{y}}(w)-zP_{\textbf{x}}(w),
\end{equation}
where
\[
Q_{\textbf{y}}(w)
=
1+\sum_{j=1}^{n}(-1)^jy_jw^j
\quad\text{
and}\quad
P_{\textbf{x}}(w)
=
\sum_{j=1}^{n+1}(-1)^{j-1}x_jw^{j-1}.
\]
Evaluating \eqref{eq:intro-determinant} at $z=0$ and
$w=0$, respectively, gives
\[
Q_{\textbf{y}}(w)=\det(I_n-wD),
\quad
x_1=a.
\]
Moreover, comparison of the coefficients of $zw^n$
yields
\(
x_{n+1}=\det A.
\)
Since
\[
\|\operatorname{diag}(z,wI_n)\|
=
\max\{|z|,|w|\},
\]
the condition $\mu_E(A)<1$ is equivalent to the
nonvanishing of the polynomial in
\eqref{eq:intro-determinant} on $\overline{\D}^{\,2}$.
Motivated by this observation, we consider the coefficient
domain
\begin{equation}\label{eq:intro-domain}
G_{1,n}
=
\left\{
(\textbf{x},\textbf{y})\in\C^{n+1}\times\C^n:
R_{\textbf{x},\textbf{y}}(z,w)\neq0
\text{ for all }(z,w)\in\overline{\D}^{\,2}
\right\},
\end{equation}
where
\(
R_{\textbf{x},\textbf{y}}(z,w)
=
Q_{\textbf{y}}(w)-zP_{\textbf{x}}(w).
\)
Throughout this article, we write
\(
\Gamma_{1,n}=\overline{G_{1,n}}.
\)
For $n=1$, the domain $G_{1,n}$ coincides, up to a
permutation of coordinates, with the tetrablock. Thus,
the family $\{G_{1,n}\}_{n\geq1}$ provides a natural
setting in which to investigate extensions of several
operator-theoretic phenomena associated with the tetrablock.
The geometry and function theory of $G_{1,n}$ have been
investigated in the companion paper \cite{GMPP}. Of
particular importance to the present work is the description
of its distinguished boundary:
\begin{equation}\label{eq:intro-boundary}
bG_{1,n}
=
\left\{
(\textbf{x},\textbf{y})\in\Gamma_{1,n}:
|x_{n+1}|=1
\right\}.
\end{equation}
Every point $(\textbf{x},\textbf{y})\in bG_{1,n}$
satisfies the reflection identities
\begin{equation}\label{eq:intro-reflection}
x_j=x_{n+1}\overline{y_{n+1-j}},
\qquad
y_j=x_{n+1}\overline{x_{n+1-j}},
\qquad 1\leq j\leq n.
\end{equation}
These identities distinguish the coordinate $x_{n+1}$
from the remaining coordinates and provide the geometric
foundation for the operator theory developed in this
article.

The operator theory of domains associated with structured
singular values has received considerable attention,
particularly in the cases of the symmetrized bidisc and
the tetrablock. The spectral-set and model theory of the
symmetrized bidisc was developed by Agler and Young
\cite{AY,AY2}. Subsequently, Bhattacharyya, Pal and
Shyam Roy \cite{BPR} introduced the fundamental operator
associated with a $\Gamma_2$-contraction $(S,P)$ through
the equation
\[
S-S^*P=D_PFD_P,
\qquad
D_P=(I-P^*P)^{1/2}.
\]
This equation expresses the discrepancy between a
$\Gamma_2$-contraction and the corresponding boundary
reflection relation in terms of an operator acting on
the defect space of $P$. In the case of the tetrablock,
the analogous construction involves a pair of fundamental
operators \cite{BT}. These developments demonstrate the
importance of fundamental operators in the study of
canonical decompositions, functional models and dilation
theory.

The reflection identities in \eqref{eq:intro-reflection}
suggest a corresponding fundamental-operator framework
for $\Gamma_{1,n}$. Let
\(
\mathbf T
=
(T_1,\ldots,T_{n+1},S_1,\ldots,S_n)
\)
be a commuting $(2n+1)$-tuple of bounded operators on a
Hilbert space $\mathcal H$ having $\Gamma_{1,n}$ as a
spectral set. We refer to such a tuple as a
$\Gamma_{1,n}$-contraction. Writing $P=T_{n+1}$ and
\(
\mathcal D_P=\overline{\operatorname{Ran}}D_P,
\)
we establish the existence and uniqueness of operators
\(
F_1,\ldots,F_n,E_1,\ldots,E_n
\in\mathcal B(\mathcal D_P)
\)
satisfying the fundamental equations
\begin{equation}\label{eq:intro-fundamental}
\begin{aligned}
T_j-S_{n+1-j}^*P=D_PF_jD_P,
S_j-T_{n+1-j}^*P=D_PE_jD_P,
\end{aligned}
\quad 1\leq j\leq n.
\end{equation}
The existence of these operators is obtained solely from
the scalar spectral-set hypothesis, without assuming
complete contractivity or the existence of a dilation.
The fundamental equations play a central role in the
subsequent structural and dilation-theoretic investigations.
One of the principal objectives of this article is to
understand the extent to which the structure of a
$\Gamma_{1,n}$-contraction is determined by its
distinguished contraction $P$. We show that the canonical
unitary--completely nonunitary decomposition of $P$
induces a common reducing decomposition of the entire
tuple. We also obtain several characterizations of
$\Gamma_{1,n}$-unitaries and $\Gamma_{1,n}$-isometries.
In particular, the classical Wold decomposition of an
isometry extends to a decomposition of a
$\Gamma_{1,n}$-isometry into a $\Gamma_{1,n}$-unitary
and a pure $\Gamma_{1,n}$-isometry.

The pure part admits a concrete functional model on a
vector-valued Hardy space. More precisely, we show that
every pure $\Gamma_{1,n}$-isometry is unitarily equivalent
to a tuple of the form
\[
(M_{\Phi_1},\ldots,M_{\Phi_n},M_z,
 M_{\Psi_1},\ldots,M_{\Psi_n})
\]
on $H^2(\mathcal E)$, where $\mathcal E$ is the defect
space of the adjoint of the distinguished isometry and
the operator-valued symbols are given by
\[
\Phi_j(z)=C_j+zD_{n+1-j}^*,
\qquad
\Psi_j(z)=D_j+zC_{n+1-j}^*,
\qquad 1\leq j\leq n,
\]
for suitable operators
$C_1,\ldots,C_n,D_1,\ldots,D_n\in\mathcal B(\mathcal E)$.
The paired affine structure of these symbols reflects
the boundary identities in \eqref{eq:intro-reflection},
whereas their commutativity and the associated
$\Gamma_n$ spectral condition encode the remaining
geometric constraints.
The functional model also provides a framework for
investigating the invariant-subspace structure of
$\Gamma_{1,n}$-isometries. By combining the classical
Beurling--Lax--Halmos theorem with the affine structure
of the model symbols, we obtain a characterization of
common invariant subspaces in terms of operator-valued
inner functions satisfying suitable intertwining
relations. We further describe common co-invariant
and reducing subspaces and investigate the corresponding
quotient models.
Another objective of this article is to investigate
isometric dilations of $\Gamma_{1,n}$-contractions.
Using the fundamental operators associated with the
adjoint tuple, we construct candidate affine multiplier
symbols and establish sufficient conditions under which
these symbols give rise to a $\Gamma_{1,n}$-isometric
dilation. Our construction applies not only when the
distinguished contraction is pure but also, through
an additional residual-space construction, to arbitrary
distinguished contractions. We also examine necessary
conditions for the existence of dilations on a prescribed
minimal isometric dilation space.
The distinction between the existence of a dilation and
the existence of a dilation on a particular minimal
space is especially significant in the operator theory
of the tetrablock. The obstruction obtained by Pal
\cite{PT} was subsequently revisited by Ball and Sau
\cite{BS}, who further developed the dilation and
functional-model theory of tetrablock contractions
\cite{BSmodel}. More recently, Mandal and Ray \cite{MR}
reported the failure of rational dilation on the
tetrablock through the construction of contractive
homomorphisms that are not completely contractive,
using Parrott-type homomorphisms and cotangent
operator-space techniques.
In the final part of this article, we investigate the
failure of rational dilation on $\Gamma_{1,n}$ by
developing a transfer principle for spectral and
complete spectral sets under polynomial retractions.
In particular, we show that the closed tetrablock is
a linear retract of $\Gamma_{1,n}$ for every positive
integer $n$. Invoking the result of Mandal and Ray
\cite{MR}, we consequently obtain the failure of
rational dilation on every member of the family
$\{\Gamma_{1,n}\}_{n\geq1}$. This approach also yields
a completely complemented embedding of the cotangent
operator space of the tetrablock into that of
$\Gamma_{1,n}$ and provides a mechanism for transferring
Parrott-type homomorphisms between the corresponding
function algebras.

The paper is organized as follows. In
Section~\ref{sec:prelim}, we recall the relevant geometric
properties of $\Gamma_{1,n}$ from \cite{GMPP} and establish
connections between $\Gamma_{1,n}$-contractions and
contractions associated with the symmetrized polydiscs
$\Gamma_n$ and $\Gamma_{n+1}$. In
Section~\ref{sec:fund}, we establish the existence and
uniqueness of fundamental operators, obtain the canonical
decomposition of $\Gamma_{1,n}$-contractions, and
characterize $\Gamma_{1,n}$-unitaries.
Section~\ref{sec:wold} is devoted to
$\Gamma_{1,n}$-isometries and their Wold-type decomposition.
In Section~\ref{sec:model}, we construct functional
models for pure $\Gamma_{1,n}$-isometries and investigate
their unitary invariants and minimal unitary extensions.
In Section~\ref{sec:blh}, we establish a
Beurling--Lax--Halmos-type theorem and describe common
co-invariant and reducing subspaces.
Section~\ref{sec:dil} deals with conditional isometric
dilations in terms of the fundamental operators of the
adjoint tuple. Finally, in Section~\ref{sec:fail}, we
develop the polynomial-retraction approach to the failure
of rational dilation and investigate its consequences
for cotangent operator spaces and Parrott-type
homomorphisms.

\section{Spectral sets and geometric preliminaries}
\label{sec:prelim}

In this section, we collect the geometric and
operator-theoretic preliminaries required in the sequel.
The geometric properties of $G_{1,n}$, including the
polynomial convexity of its closure and the description
of its Shilov boundary, have been established in the
companion paper \cite{GMPP}. We recall these results
without reproducing their proofs and investigate their
consequences for commuting tuples of operators having
$\Gamma_{1,n}$ as a spectral set. In particular, we
establish a connection between $\Gamma_{1,n}$-contractions
and contractions associated with the symmetrized polydiscs
$\Gamma_n$ and $\Gamma_{n+1}$.
\subsection{Geometric preliminaries}
For a positive integer $m$, let
\[
\mathbf{s}=(s_1,\ldots,s_m):
\mathbb C^m\longrightarrow\mathbb C^m
\]
denote the elementary symmetric map, where
\[
s_j(z_1,\ldots,z_m)
=
\sum_{1\leq i_1<\cdots<i_j\leq m}
z_{i_1}\cdots z_{i_j},
\quad 1\leq j\leq m.
\]
The symmetrized $m$-disc and its closure are denoted by
\[
G_m=\mathbf{s}(\mathbb D^m)
\quad\text{and}\quad
\Gamma_m=\mathbf{s}(\overline{\mathbb D}^{\,m}),
\]
respectively.
Recall that a point
$\mathbf{s}=(s_1,\ldots,s_m)\in\mathbb C^m$
belongs to $\Gamma_m$ if and only if the polynomial
\(
1+\sum_{j=1}^{m}(-1)^js_jw^j
\)
has no zeros in $\mathbb D$. Indeed, this follows
immediately from the factorization
\[
1+\sum_{j=1}^{m}(-1)^js_jw^j
=
\prod_{j=1}^{m}(1-\lambda_jw),
\]
where $\lambda_1,\ldots,\lambda_m$ are the roots of
the monic polynomial
\[
t^m-s_1t^{m-1}+\cdots+(-1)^ms_m.
\]
We shall also use the well-known fact that $\Gamma_m$
is polynomially convex.
For
\(
\textbf{x}=(x_1,\ldots,x_{n+1})\in\mathbb C^{n+1}
~\text{and}~
\textbf{y}=(y_1,\ldots,y_n)\in\mathbb C^n,
\)
put
\begin{align*}
Q_{\textbf{y}}(w)
=1+\sum_{j=1}^{n}(-1)^jy_jw^j,~
P_{\textbf{x}}(w)
=\sum_{j=1}^{n+1}(-1)^{j-1}x_jw^{j-1},~
R_{\textbf{x},\textbf{y}}(z,w)
=Q_{\textbf{y}}(w)-zP_{\textbf{x}}(w).
\end{align*}
As introduced in Section~1, the domain $G_{1,n}$ is
defined by
\[
G_{1,n}
=
\left\{
(\textbf{x},\textbf{y})\in\mathbb C^{2n+1}:
R_{\textbf{x},\textbf{y}}(z,w)\neq0
\text{ for all }(z,w)\in\overline{\mathbb D}^{\,2}
\right\}.
\]
We denote its closure by
$\Gamma_{1,n}=\overline{G_{1,n}}$.
By the geometric characterization established in
\cite{GMPP}, we have
\begin{equation}\label{eq:closed-zero-free}
\Gamma_{1,n}
=
\left\{
(\textbf{x},\textbf{y})\in\mathbb C^{2n+1}:
R_{\textbf{x},\textbf{y}}(z,w)\neq0
\text{ for all }(z,w)\in\mathbb D^2
\right\}.
\end{equation}
Moreover, $\Gamma_{1,n}$ is polynomially convex and
its Shilov boundary is given by
\begin{equation}\label{boundary-formula}
bG_{1,n}
=
\left\{
(\textbf{x},\textbf{y})\in\Gamma_{1,n}:
|x_{n+1}|=1
\right\}.
\end{equation}
More explicitly,
\[
bG_{1,n}
=
\left\{
\begin{array}{ll}
(\textbf{x},\textbf{y})\in\mathbb C^{2n+1}:&
\textbf{y}\in\Gamma_n,\quad |x_{n+1}|=1,\\[2pt]
&x_j=x_{n+1}\overline{y_{n+1-j}},
\quad 1\leq j\leq n
\end{array}
\right\}.
\]
Equivalently, every point of $bG_{1,n}$ satisfies
the reflection identities
\begin{equation}\label{eq:boundary-reflection}
x_j=x_{n+1}\overline{y_{n+1-j}},
\quad
y_j=x_{n+1}\overline{x_{n+1-j}},
\quad 1\leq j\leq n.
\end{equation}
Here $bG_{1,n}$ denotes the Shilov boundary of the
uniform algebra
\[
A(G_{1,n})
=
C(\Gamma_{1,n})\cap\operatorname{Hol}(G_{1,n}).
\]
It is further established in \cite{GMPP} that every
point of $bG_{1,n}$ is a polynomial peak point.
In particular, $bG_{1,n}$ is also the Shilov boundary
of the uniform algebra generated by the coordinate
functions on $\Gamma_{1,n}$.
The reflection identities in
\eqref{eq:boundary-reflection} distinguish the last
numerator coordinate $x_{n+1}$ from the remaining
coordinates. These identities will play a central role
in the characterization of $\Gamma_{1,n}$-unitaries
and $\Gamma_{1,n}$-isometries, as well as in the
construction of the fundamental operators associated
with a $\Gamma_{1,n}$-contraction.
\subsection{Spectral sets and functional calculus}

Throughout this article, all Hilbert spaces are assumed
to be complex, and their inner products are taken to
be linear in the first variable. For Hilbert spaces
$\mathcal H$ and $\mathcal K$, we denote by
$\mathcal B(\mathcal H,\mathcal K)$ the space of bounded
linear operators from $\mathcal H$ into $\mathcal K$.
As usual, we write $\mathcal B(\mathcal H)$ for
$\mathcal B(\mathcal H,\mathcal H)$.
For a contraction $P\in\mathcal B(\mathcal H)$, let
\[
D_P=(I-P^*P)^{1/2},
\quad
\mathcal D_P=\overline{\operatorname{Ran}}D_P
\]
denote its defect operator and defect space, respectively.
For a compact set $K\subseteq\mathbb C^d$, let $P(K)$
and $R(K)$ denote the uniform closures in $C(K)$ of
the polynomials and the rational functions having no
poles on $K$, respectively. For a commuting $d$-tuple
$\mathbf A=(A_1,\ldots,A_d)$ of bounded operators,
we denote its Taylor joint spectrum by
$\sigma_T(\mathbf A)$.
The distinction between spectral sets and complete
spectral sets is fundamental to the dilation problem.
We recall the corresponding definitions.
\begin{defn}
Let $K$ be a compact subset of $\mathbb C^d$ and let
$\mathbf A=(A_1,\ldots,A_d)$ be a commuting tuple of
bounded operators on a Hilbert space $\mathcal H$.
\begin{enumerate}
\item[(i)] The set $K$ is said to be a \emph{spectral
set} for $\mathbf A$ if
\[
\sigma_{\mathbf A}(\mathbf A)\subseteq K
\quad\text{and}
\quad
\|r(\mathbf A)\|
\leq
\|r\|_{\infty,K}
:=
\sup_{\mathbf z\in K}|r(\mathbf z)|
\]
for every rational function $r$ having no poles on $K$.

\item[(ii)] The set $K$ is said to be a
\emph{complete spectral set} for $\mathbf A$ if
$\sigma_T(\mathbf A)\subseteq K$ and
\[
\|F(\mathbf A)\|
\leq
\|F\|_{\infty,K}
:=
\sup_{\mathbf z\in K}\|F(\mathbf z)\|
\]
for every positive integer $k$ and every
$k\times k$ matrix-valued rational function
$F=[f_{ij}]_{i,j=1}^{k}$ whose entries have no poles
on $K$, where
\[
F(\mathbf A)=[f_{ij}(\mathbf A)]_{i,j=1}^{k}
\in\mathcal B(\mathcal H^{\oplus k}).
\]
\end{enumerate}
\end{defn}
If $K$ is a spectral set for $\mathbf A$, then the
rational functional calculus extends uniquely to a
unital contractive homomorphism
\[
\rho_{\mathbf A}:R(K)\longrightarrow
\mathcal B(\mathcal H).
\]
Furthermore, $K$ is a complete spectral set for
$\mathbf A$ if and only if $\rho_{\mathbf A}$ is
completely contractive.
In several constructions in the sequel, particularly
those involving multiplication operators on vector-valued
Hardy spaces, polynomial inequalities arise more naturally
than rational inequalities. The following standard
approximation result allows us to pass from the former
to the latter whenever the underlying compact set is
polynomially convex.

\begin{lem}\label{poly}
Let $K\subseteq\mathbb C^d$ be a polynomially convex
compact set and let
$\mathbf A=(A_1,\ldots,A_d)$ be a commuting tuple of
bounded operators on a Hilbert space $\mathcal H$.
Then the following statements hold.

\begin{enumerate}
\item[(i)] The set $K$ is a spectral set for
$\mathbf A$ if and only if
\(
\|p(\mathbf A)\|
\leq
\|p\|_{\infty,K}
\)
for every polynomial
$p\in\mathbb C[z_1,\ldots,z_d]$.

\item[(ii)] The set $K$ is a complete spectral set
for $\mathbf A$ if and only if
\(
\|F(\mathbf A)\|
\leq
\|F\|_{\infty,K}
\)
for every positive integer $k$ and every
\[
F\in M_k(\mathbb C[z_1,\ldots,z_d]).
\]
\end{enumerate}
\end{lem}

\begin{proof}
The necessity of the conditions in both statements
follows immediately from the definitions.
Suppose that
\(
\|p(\mathbf A)\|
\leq\|p\|_{\infty,K}
\)
for every polynomial $p$ in $d$ variables. We first
establish the spectral inclusion
\(
\sigma_{\mathbf A}(\mathbf A)\subseteq K.
\)
Indeed, let $\mathbf a\in\sigma_{\mathbf A}(\mathbf A)$.
By the spectral mapping theorem for the Taylor joint
spectrum \cite{taylor}, we have
\(
p(\mathbf a)\in\sigma(p(\mathbf A))
\)
for every polynomial $p$. Consequently,
\[
|p(\mathbf a)|
\leq r(p(\mathbf A))
\leq\|p(\mathbf A)\|
\leq\|p\|_{\infty,K},
\]
where $r(B)$ denotes the spectral radius of an
operator $B$. It follows that $\mathbf a$ belongs
to the polynomial hull $\widehat K$ of $K$.
Since $K$ is polynomially convex, we obtain
\[
\sigma_T(\mathbf A)\subseteq\widehat K=K.
\]
Now let $f$ be a rational function having no poles
on $K$. Write $f=q/h$, where $q$ and $h$ are
polynomials and $h$ has no zeros on $K$.
By the spectral inclusion established above and
the spectral mapping theorem, $h(\mathbf A)$ is
invertible.
Since $f$ is holomorphic on a neighbourhood of $K$,
the Oka--Weil approximation theorem provides a
sequence of polynomials $\{p_\ell\}_{\ell\geq1}$
such that
\[
\|p_\ell-f\|_{\infty,K}\longrightarrow0.
\]
The assumed polynomial inequality gives
\[
\|p_\ell(\mathbf A)-p_m(\mathbf A)\|
\leq
\|p_\ell-p_m\|_{\infty,K}.
\]
Thus $\{p_\ell(\mathbf A)\}_{\ell\geq1}$ is a
Cauchy sequence in $\mathcal B(\mathcal H)$.
Let
\[
B=\lim_{\ell\to\infty}p_\ell(\mathbf A).
\]
Since $hp_\ell\to q$ uniformly on $K$, we have
\[
h(\mathbf A)B
=
\lim_{\ell\to\infty}(hp_\ell)(\mathbf A)
=
q(\mathbf A).
\]
Therefore,
\(
B=h(\mathbf A)^{-1}q(\mathbf A)
=f(\mathbf A).
\)
Consequently,
\begin{align*}
\|f(\mathbf A)\|
&=\lim_{\ell\to\infty}\|p_\ell(\mathbf A)\|\\
&\leq\lim_{\ell\to\infty}\|p_\ell\|_{\infty,K}\\
&=\|f\|_{\infty,K}.
\end{align*}
This proves (i).

To prove (ii), suppose that the stated matrix
polynomial inequalities hold. The case $k=1$
and part (i) show that $K$ is a spectral set for
$\mathbf A$.
Fix a positive integer $k$ and let
$F=[f_{ij}]_{i,j=1}^{k}$ be a matrix-valued rational
function whose entries have no poles on $K$.
By applying the Oka--Weil theorem to each entry,
we obtain a sequence of matrix-valued polynomials
$\{F_\ell\}_{\ell\geq1}$ satisfying
\[
\|F_\ell-F\|_{\infty,K}\longrightarrow0.
\]
By the argument in part (i), applied entrywise,
\[
F_\ell(\mathbf A)\longrightarrow F(\mathbf A)
\]
in the operator norm of
$\mathcal B(\mathcal H^{\oplus k})$.
Hence,
\begin{align*}
\|F(\mathbf A)\|
&=\lim_{\ell\to\infty}\|F_\ell(\mathbf A)\|\\
&\leq\lim_{\ell\to\infty}\|F_\ell\|_{\infty,K}\\
&=\|F\|_{\infty,K}.
\end{align*}
Since $k$ was arbitrary, $K$ is a complete spectral
set for $\mathbf A$.
\end{proof}
Invariant restrictions and co-invariant compressions
occur naturally in the study of functional models
and dilation theory. The following proposition
records the permanence of spectral sets under these
operations.

\begin{prop}\label{spectral-restriction-compression}
Let $K\subseteq\mathbb C^d$ be a polynomially convex
compact set and let
$\mathbf A=(A_1,\ldots,A_d)$ be a commuting tuple
of bounded operators on a Hilbert space $\mathcal H$
having $K$ as a spectral set. Then the following
statements hold.

\begin{enumerate}
\item[(i)] If $\mathcal M$ is a common invariant
closed subspace for $\mathbf A$, then $K$ is a
spectral set for the restriction tuple
\(
\mathbf A|_{\mathcal M}
=
(A_1|_{\mathcal M},\ldots,A_d|_{\mathcal M}).
\)

\item[(ii)] If $\mathcal M$ is a common co-invariant
closed subspace for $\mathbf A$, then $K$ is a
spectral set for the compression tuple
\(
\mathbf A_{\mathcal M}
=
(P_{\mathcal M}A_1|_{\mathcal M},\ldots,
 P_{\mathcal M}A_d|_{\mathcal M}).
\)
\end{enumerate}
Moreover, if $K$ is a complete spectral set for
$\mathbf A$, then it is a complete spectral set
for the corresponding restriction and compression
tuples.
\end{prop}

\begin{proof}
Suppose first that $\mathcal M$ is a common invariant
subspace for $\mathbf A$. Then
$\mathbf A|_{\mathcal M}$ is a commuting tuple and
\[
p(\mathbf A|_{\mathcal M})
=
p(\mathbf A)|_{\mathcal M}
\]
for every polynomial $p$ in $d$ variables.
Consequently,
\[
\|p(\mathbf A|_{\mathcal M})\|
\leq\|p(\mathbf A)\|
\leq\|p\|_{\infty,K}.
\]
Part (i) now follows from Lemma~\ref{poly}.

Next, suppose that $\mathcal M$ is a common
co-invariant subspace for $\mathbf A$. Equivalently,
$\mathcal M^\perp$ is a common invariant subspace
for $\mathbf A$. Thus, with respect to the
orthogonal decomposition
$\mathcal H=\mathcal M\oplus\mathcal M^\perp$,
each $A_j$ has a representation of the form
\[
A_j=
\begin{pmatrix}
B_j&0\\
C_j&D_j
\end{pmatrix},
\quad 1\leq j\leq d,
\]
where
\(
B_j=P_{\mathcal M}A_j|_{\mathcal M}.
\)
Since the operators $A_1,\ldots,A_d$ commute,
so do $B_1,\ldots,B_d$. Moreover, polynomial
substitution gives
\[
p(B_1,\ldots,B_d)
=
P_{\mathcal M}p(\mathbf A)|_{\mathcal M}.
\]
It follows that
\[
\|p(B_1,\ldots,B_d)\|
\leq\|p(\mathbf A)\|
\leq\|p\|_{\infty,K}.
\]
Another application of Lemma~\ref{poly} establishes
(ii).

Finally, if $K$ is a complete spectral set for
$\mathbf A$, the preceding arguments apply to
matrix-valued polynomials by replacing $\mathcal M$
with $\mathcal M^{\oplus k}$ for each positive
integer $k$. The assertion concerning complete
spectral sets therefore follows from the matrix
version of Lemma~\ref{poly}.
\end{proof}
Polynomial maps between compact sets induce
corresponding transformations of commuting operator
tuples. The following observation will be used
repeatedly in the sequel, particularly in relating
$\Gamma_{1,n}$-contractions to contractions associated
with the symmetrized polydiscs.

\begin{lem}\label{polynomial-map-spectral-set}
Let $K\subseteq\mathbb C^d$ and
$L\subseteq\mathbb C^m$ be compact sets, and let
\[
\varphi=(\varphi_1,\ldots,\varphi_m):
\mathbb C^d\longrightarrow\mathbb C^m
\]
be a polynomial map satisfying $\varphi(K)\subseteq L$.
If $K$ is a spectral set for a commuting tuple
$\mathbf A=(A_1,\ldots,A_d)$, then $L$ is a
spectral set for the commuting tuple
\[
\varphi(\mathbf A)
=
(\varphi_1(\mathbf A),\ldots,\varphi_m(\mathbf A)).
\]
Moreover, if $K$ is a complete spectral set for
$\mathbf A$, then $L$ is a complete spectral set
for $\varphi(\mathbf A)$.
\end{lem}

\begin{proof}
Since the components of $\mathbf A$ commute,
the tuple $\varphi(\mathbf A)$ is commuting.
By the spectral mapping theorem,
\[
\sigma_T(\varphi(\mathbf A))
=
\varphi(\sigma_T(\mathbf A))
\subseteq\varphi(K)
\subseteq L.
\]
Let $f$ be a rational function having no poles
on $L$. Since $\varphi(K)\subseteq L$, the rational
function $f\circ\varphi$ has no poles on $K$.
The compatibility of the rational functional
calculus with composition yields
\[
f(\varphi(\mathbf A))
=
(f\circ\varphi)(\mathbf A).
\]
Consequently,
\begin{align*}
\|f(\varphi(\mathbf A))\|
&=\|(f\circ\varphi)(\mathbf A)\|\\
&\leq\|f\circ\varphi\|_{\infty,K}\\
&=\|f\|_{\infty,\varphi(K)}\\
&\leq\|f\|_{\infty,L}.
\end{align*}
Thus $L$ is a spectral set for $\varphi(\mathbf A)$.
If $K$ is a complete spectral set for $\mathbf A$,
the same argument, applied to matrix-valued rational
functions, gives
\[
\|F(\varphi(\mathbf A))\|
\leq\|F\|_{\infty,L}
\]
at every matrix size. This completes the proof.
\end{proof}
\subsection{$\Gamma_{1,n}$-contractions, unitaries
and isometries}
In analogy with the operator theory of the symmetrized
bidisc and the tetrablock \cite{AY2,BT}, we introduce
the following classes of commuting operator tuples
associated with $\Gamma_{1,n}$.
\begin{defn}
Let
\(
\mathbf T=(T_1,\ldots,T_{n+1},S_1,\ldots,S_n)
\)
be a commuting $(2n+1)$-tuple of bounded operators
on a Hilbert space $\mathcal H$.

\begin{enumerate}
\item[(i)] The tuple $\mathbf T$ is called a
\emph{$\Gamma_{1,n}$-contraction} if $\Gamma_{1,n}$
is a spectral set for $\mathbf T$.

\item[(ii)] The tuple $\mathbf T$ is called a
\emph{$\Gamma_{1,n}$-unitary} if each of its
components is normal and
\[
\sigma_{\mathbf T}(\mathbf T)\subseteq bG_{1,n}.
\]

\item[(iii)] The tuple $\mathbf T$ is called a
\emph{$\Gamma_{1,n}$-isometry} if there exist a
Hilbert space $\mathcal K$ containing $\mathcal H$
as a closed subspace and a $\Gamma_{1,n}$-unitary
\(
\mathbf U=(U_1,\ldots,U_{n+1},
\widetilde U_1,\ldots,\widetilde U_n)
\)
on $\mathcal K$ such that $\mathcal H$ is a common
invariant subspace for $\mathbf U$ and
\[
T_i=U_i|_{\mathcal H},
\quad
S_j=\widetilde U_j|_{\mathcal H},
\]
for $1\leq i\leq n+1$ and $1\leq j\leq n$.

\item[(iv)] A $\Gamma_{1,n}$-contraction
$\mathbf T$ is said to be \emph{pure} if
\[
\operatorname{SOT}\!-\!\lim_{k\to\infty}
T_{n+1}^{*k}=0.
\]
In particular, a $\Gamma_{1,n}$-isometry is said
to be pure if its distinguished isometry
$T_{n+1}$ is pure.
\end{enumerate}
\end{defn}
The distinguished coordinate $T_{n+1}$ plays a
central role in the structural theory of
$\Gamma_{1,n}$-contractions. Before investigating
its defect operators and the associated fundamental
equations, we establish some elementary consequences
of the spectral-set hypothesis.
The zero-free characterization of $\Gamma_{1,n}$
gives rise to a family of polynomial maps into
the symmetrized $(n+1)$-disc. Together with the
coordinate projection onto $\Gamma_n$, these maps
provide a useful connection between the corresponding
classes of operator tuples.

\begin{prop}\label{images}
Let
\(
\mathbf T=(T_1,\ldots,T_{n+1},S_1,\ldots,S_n)
\)
be a $\Gamma_{1,n}$-contraction on a Hilbert space
$\mathcal H$. Then the following statements hold.

\begin{enumerate}
\item[(i)] $T_{n+1}$ is a contraction.

\item[(ii)] $(S_1,\ldots,S_n)$ is a
$\Gamma_n$-contraction.

\item[(iii)] For every
$\lambda\in\overline{\mathbb D}$, the tuple
\(
\mathbf T_\lambda
=
(S_1+\lambda T_1,\ldots,S_n+\lambda T_n,
\lambda T_{n+1})
\)
is a $\Gamma_{n+1}$-contraction.
\end{enumerate}
\end{prop}

\begin{proof}
Consider the polynomial projection
\[
\pi:\mathbb C^{2n+1}\longrightarrow\mathbb C^n,
\qquad
\pi(\textbf{x},\textbf{y})=\textbf{y}.
\]
For every
$(\textbf{x},\textbf{y})\in\Gamma_{1,n}$,
it follows from \eqref{eq:closed-zero-free} that
\[
Q_{\textbf{y}}(w)
=
R_{\textbf{x},\textbf{y}}(0,w)
\neq0
\qquad(w\in\mathbb D).
\]
By the zero-free characterization of $\Gamma_n$,
we obtain
\(
\pi(\Gamma_{1,n})\subseteq\Gamma_n.
\)
Consequently, Lemma~\ref{polynomial-map-spectral-set}
shows that
\(
\pi(\mathbf T)=(S_1,\ldots,S_n)
\)
is a $\Gamma_n$-contraction. This proves (ii).

Next, fix $\lambda\in\overline{\mathbb D}$ and
consider the polynomial map
\[
\rho_\lambda:
\mathbb C^{2n+1}\longrightarrow\mathbb C^{n+1}
\]
defined by
\[
\rho_\lambda(\textbf{x},\textbf{y})
=
(y_1+\lambda x_1,\ldots,y_n+\lambda x_n,
\lambda x_{n+1}).
\]
We claim that
\begin{equation}\label{eq:rho-lambda-inclusion}
\rho_\lambda(\Gamma_{1,n})\subseteq\Gamma_{n+1}.
\end{equation}
Indeed, for
$(\textbf{x},\textbf{y})\in\Gamma_{1,n}$,
the zero-free characterization
\eqref{eq:closed-zero-free} implies that
\[
R_{\textbf{x},\textbf{y}}(\lambda w,w)\neq0
\quad w\in\mathbb D,
\]
since $|\lambda|\leq1$. On the other hand,
\begin{align*}
R_{\textbf{x},\textbf{y}}(\lambda w,w)
&=Q_{\textbf{y}}(w)-\lambda wP_{\textbf{x}}(w)\\
&=1+\sum_{j=1}^{n}(-1)^j
(y_j+\lambda x_j)w^j\\
&\quad+(-1)^{n+1}\lambda x_{n+1}w^{n+1}.
\end{align*}
It follows from the zero-free characterization
of $\Gamma_{n+1}$ that
\(
\rho_\lambda(\textbf{x},\textbf{y})
\in\Gamma_{n+1},
\)
which establishes \eqref{eq:rho-lambda-inclusion}.
Applying Lemma~\ref{polynomial-map-spectral-set}
to $\rho_\lambda$, we conclude that
\[
\rho_\lambda(\mathbf T)
=
(S_1+\lambda T_1,\ldots,S_n+\lambda T_n,
\lambda T_{n+1})
\]
is a $\Gamma_{n+1}$-contraction. This proves (iii).

Finally, taking $\lambda=1$ in (iii), we see that
\[
(S_1+T_1,\ldots,S_n+T_n,T_{n+1})
\]
is a $\Gamma_{n+1}$-contraction. Since the last
coordinate of every point of $\Gamma_{n+1}$ has
modulus at most one, the spectral-set inequality
applied to the last coordinate function gives
\[
\|T_{n+1}\|
\leq
\sup\{|s_{n+1}|:
(s_1,\ldots,s_{n+1})\in\Gamma_{n+1}\}
=1.
\]
Hence $T_{n+1}$ is a contraction, completing
the proof of (i).
\end{proof}
The preceding proposition also admits a matricial
version. This observation will be useful in the
subsequent discussion of complete contractivity
and rational dilation.

\begin{cor}\label{complete-images}
Let
\(
\mathbf T=(T_1,\ldots,T_{n+1},S_1,\ldots,S_n)
\)
be a commuting tuple of bounded operators on a
Hilbert space $\mathcal H$ such that $\Gamma_{1,n}$
is a complete spectral set for $\mathbf T$. Then
the following statements hold.

\begin{enumerate}
\item[(i)] $\Gamma_n$ is a complete spectral set
for $(S_1,\ldots,S_n)$.

\item[(ii)] For every
$\lambda\in\overline{\mathbb D}$,
$\Gamma_{n+1}$ is a complete spectral set for
\[
(S_1+\lambda T_1,\ldots,S_n+\lambda T_n,
\lambda T_{n+1}).
\]
\end{enumerate}
\end{cor}

\begin{proof}
The result follows immediately from the matricial
assertion of Lemma~\ref{polynomial-map-spectral-set},
applied to the polynomial maps $\pi$ and
$\rho_\lambda$ introduced in the proof of
Proposition~\ref{images}.
\end{proof}
The invariance of $\Gamma_{1,n}$ under complex
conjugation provides a natural symmetry between
a $\Gamma_{1,n}$-contraction and its adjoint tuple.
This symmetry allows us to associate fundamental
operators with both tuples.

\begin{prop}\label{adjoint-contraction}
Let
\(
\mathbf T=(T_1,\ldots,T_{n+1},S_1,\ldots,S_n)
\)
be a commuting tuple of bounded operators on a
Hilbert space $\mathcal H$. Then $\mathbf T$ is
a $\Gamma_{1,n}$-contraction if and only if
\[
\mathbf T^*
=
(T_1^*,\ldots,T_{n+1}^*,S_1^*,\ldots,S_n^*)
\]
is a $\Gamma_{1,n}$-contraction.
Moreover, $\Gamma_{1,n}$ is a complete spectral
set for $\mathbf T$ if and only if it is a complete
spectral set for $\mathbf T^*$.
\end{prop}

\begin{proof}
Observe that
\(
R_{\overline{\textbf{x}},\overline{\textbf{y}}}(z,w)
=
\overline{
R_{\textbf{x},\textbf{y}}(\overline z,\overline w)
}.
\)
It therefore follows from the zero-free characterization
of $\Gamma_{1,n}$ that
\[
(\textbf{x},\textbf{y})\in\Gamma_{1,n}
\quad\Longleftrightarrow\quad
(\overline{\textbf{x}},\overline{\textbf{y}})
\in\Gamma_{1,n}.
\]
Suppose that $\mathbf T$ is a $\Gamma_{1,n}$-contraction.
For a polynomial $p$ in $2n+1$ variables, define
\[
p^\sharp(\mathbf z)
=
\overline{p(\overline{\mathbf z})}.
\]
Then $p^\sharp$ is a polynomial and
\(
p(\mathbf T^*)=p^\sharp(\mathbf T)^*.
\)
Consequently,
\begin{align*}
\|p(\mathbf T^*)\|
&=\|p^\sharp(\mathbf T)\|\\
&\leq\|p^\sharp\|_{\infty,\Gamma_{1,n}}\\
&=\|p\|_{\infty,\Gamma_{1,n}}.
\end{align*}
Since $\Gamma_{1,n}$ is polynomially convex,
Lemma~\ref{poly} implies that $\mathbf T^*$ is a
$\Gamma_{1,n}$-contraction. The converse follows
by applying the same argument to $\mathbf T^*$.
For a matrix-valued polynomial $F$, define
\(
F^\sharp(\mathbf z)
=
F(\overline{\mathbf z})^*.
\)
Then $F^\sharp$ is a matrix-valued polynomial and
\[
F(\mathbf T^*)=F^\sharp(\mathbf T)^*.
\]
The same argument at every matrix size establishes
the assertion concerning complete spectral sets.
\end{proof}
By the spectral theorem for commuting normal
operators, a $\Gamma_{1,n}$-unitary has
$\Gamma_{1,n}$ as a complete spectral set.
The following proposition shows that the same
property holds for every $\Gamma_{1,n}$-isometry.
\begin{prop}\label{isometry-complete-spectral}
Every $\Gamma_{1,n}$-isometry is a
$\Gamma_{1,n}$-contraction. More precisely,
$\Gamma_{1,n}$ is a complete spectral set for
every $\Gamma_{1,n}$-isometry.
\end{prop}

\begin{proof}
Let $\mathbf V$ be a $\Gamma_{1,n}$-isometry
on a Hilbert space $\mathcal H$. By definition,
there exist a Hilbert space $\mathcal K$ containing
$\mathcal H$ and a $\Gamma_{1,n}$-unitary
$\mathbf U$ on $\mathcal K$ such that $\mathcal H$
is a common invariant subspace for $\mathbf U$
and
\(
\mathbf V=\mathbf U|_{\mathcal H}.
\)
Since $\mathbf U$ is a commuting tuple of normal
operators with
\[
\sigma_T(\mathbf U)\subseteq bG_{1,n}
\subseteq\Gamma_{1,n},
\]
the joint spectral theorem yields
\[
\|F(\mathbf U)\|
=
\sup_{\boldsymbol{\xi}\in\sigma_{\mathbf U}(\mathbf U)}
\|F(\boldsymbol{\xi})\|
\leq
\|F\|_{\infty,\Gamma_{1,n}}
\]
for every matrix-valued rational function $F$
whose entries have no poles on $\Gamma_{1,n}$.
Thus $\Gamma_{1,n}$ is a complete spectral set
for $\mathbf U$. Since $\mathcal H$ is a common
invariant subspace for $\mathbf U$,
Proposition~\ref{spectral-restriction-compression}
implies that $\Gamma_{1,n}$ is a complete spectral
set for $\mathbf V$.
\end{proof}
The results of this section establish the basic
functional-calculus framework for the operator theory
of $\Gamma_{1,n}$. In particular,
Proposition~\ref{images} identifies $T_{n+1}$ as a
contraction and hence permits the introduction of
its defect operators. In the next section, we use
the boundary reflection identities
\eqref{eq:boundary-reflection} to establish the
existence and uniqueness of the fundamental
operators associated with a $\Gamma_{1,n}$-contraction
and investigate their role in the canonical
decomposition of the tuple.
		
\section{Fundamental equations and canonical decomposition}

The fundamental equations associated with a commuting
operator tuple provide an important link between the
geometry of its spectral set and the operator-theoretic
structure of the tuple. In the case of the symmetrized
bidisc, the fundamental equation introduced in \cite{BPR}
expresses the deviation from the distinguished-boundary
identity in terms of the defect operator of the second
component. Similarly, in the case of the tetrablock,
the corresponding pair of fundamental equations
introduced in \cite{BT} encodes the two reflection
identities satisfied by the coordinate functions on
its distinguished boundary.
The geometry of $\Gamma_{1,n}$ gives rise to a more
general system of fundamental equations. Indeed, the
distinguished boundary of $G_{1,n}$ is characterized
by the relations
\[
|x_{n+1}|=1,\quad
x_j=\overline{y_{n+1-j}}x_{n+1},
\quad 1\leq j\leq n.
\]
Equivalently,
\(
y_j=\overline{x_{n+1-j}}x_{n+1},
\quad 1\leq j\leq n.
\)
Thus the geometry of the distinguished boundary
naturally determines $n$ pairs of reflection identities.
Let
\(
\mathbf{T}
=
(T_1,\ldots,T_{n+1},S_1,\ldots,S_n)
\)
be a $\Gamma_{1,n}$-contraction on a Hilbert space
$\mathcal{H}$. Throughout this section, we write
\[
P=T_{n+1},\quad
D_P=(I-P^*P)^{1/2},
\quad
\mathcal{D}_P=\overline{\operatorname{Ran}D_P}.
\]
Since $|x_{n+1}|\leq 1$ on $\Gamma_{1,n}$,
the spectral-set inequality implies that $\|P\|\leq 1$.
Consequently, the defect operator $D_P$ is well defined.
The distinguished-boundary identities suggest that the
operators
\(
T_j-S_{n+1-j}^*P~\text{and}~
S_j-T_{n+1-j}^*P
\)
should be regarded as measures of the deviation of
$\mathbf{T}$ from a normal boundary tuple.
Our first objective is to establish that each of these
operators admits a two-sided factorization through the
defect operator $D_P$. More precisely, we seek operators
$F_j,E_j\in\mathcal{B}(\mathcal{D}_P)$ satisfying
\begin{equation}\label{Fundamental}
\begin{aligned}
T_j-S_{n+1-j}^*P
=D_PF_jD_P,\quad
S_j-T_{n+1-j}^*P
=D_PE_jD_P,
\qquad 1\leq j\leq n.
\end{aligned}
\end{equation}
An important feature of the approach developed below
is that the existence of these operators is established
directly from scalar spectral inequalities. In particular,
neither complete contractivity of the functional calculus
nor the existence of a $\Gamma_{1,n}$-isometric dilation
is required.
This distinction is especially relevant in view of the
failure of rational dilation on $\Gamma_{1,n}$, which
will be investigated in a subsequent section.
\subsection{Rational test functions and operator positivity}

The construction of the fundamental operators is based
on a family of rational functions whose moduli are
identically equal to one on the distinguished boundary.
These functions arise naturally from the reflection
identities and may be regarded as scalar test functions
for the spectral-set property of $\Gamma_{1,n}$.
Fix $j\in\{1,\ldots,n\}$ and set
\[
M_j=
\max_{\boldsymbol{\zeta}\in\Gamma_{1,n}}
\max\{|x_j|,|y_{n+1-j}|\}.
\]
For $\omega\in\mathbb{T}$ and $0<t<M_j^{-1}$,
consider the rational functions
\[
f_{j,t,\omega}(\mathbf{x},\mathbf{y})
=
\frac{x_{n+1}-t\omega x_j}
     {1-t\overline{\omega}y_{n+1-j}}\quad\text{
and}\quad
g_{j,t,\omega}(\mathbf{x},\mathbf{y})
=
\frac{x_{n+1}-t\omega y_{n+1-j}}
     {1-t\overline{\omega}x_j}.
\]
When $M_j=0$, the restriction on $t$ is understood
to be vacuous.
The choice of $t$ ensures that neither denominator
vanishes on $\Gamma_{1,n}$. Furthermore, the
distinguished-boundary identities imply that both
functions have modulus one on $bG_{1,n}$.
The following lemma translates these scalar identities
into operator inequalities. These inequalities constitute
the essential positivity estimates underlying the
fundamental equations.

\begin{lem}\label{fundamental-positivity}
Let $\mathbf{T}$ be a $\Gamma_{1,n}$-contraction.
Fix $j\in\{1,\ldots,n\}$ and write
\[
A=T_j,\quad B=S_{n+1-j},\quad P=T_{n+1}.
\]
Then, for every $\omega\in\mathbb{T}$ and every
$0<t<M_j^{-1}$, the following inequalities hold:
\begin{align}
D_P^2+t^2(B^*B-A^*A)
+2t\operatorname{Re}
\bigl(\omega(P^*A-B^*)\bigr)
&\geq 0,
\label{fundamental-positivity-one}\\
D_P^2+t^2(A^*A-B^*B)
+2t\operatorname{Re}
\bigl(\omega(P^*B-A^*)\bigr)
&\geq 0.
\label{fundamental-positivity-two}
\end{align}
Consequently,
\begin{align}
D_P^2+
t\operatorname{Re}\bigl(\omega(A-B^*P)\bigr)
&\geq 0,
\label{fundamental-linear-one}\\
D_P^2+
t\operatorname{Re}\bigl(\omega(B-A^*P)\bigr)
&\geq 0.
\label{fundamental-linear-two}
\end{align}
\end{lem}

\begin{proof}
Let $\boldsymbol{\zeta}=(\mathbf{x},\mathbf{y})
\in bG_{1,n}$. By the distinguished-boundary
characterization,
\(
x_j=x_{n+1}\overline{y_{n+1-j}},\)\\\(
 |x_{n+1}|=1.
\)
Consequently,
\[
\begin{aligned}
x_{n+1}-t\omega x_j
&=
x_{n+1}
(1-t\omega\overline{y_{n+1-j}})\\
&=
x_{n+1}
\overline{(1-t\overline{\omega}y_{n+1-j})}.
\end{aligned}
\]
It follows that
\(
|f_{j,t,\omega}(\boldsymbol{\zeta})|=1.
\)
Similarly, using the identity
\(
y_{n+1-j}=x_{n+1}\overline{x_j},
\)
we obtain
\(
|g_{j,t,\omega}(\boldsymbol{\zeta})|=1.
\)
Since $bG_{1,n}$ is a boundary for the rational
uniform algebra $R(\Gamma_{1,n})$, we conclude that
\[
\|f_{j,t,\omega}\|_{\infty,\Gamma_{1,n}}
=
\|g_{j,t,\omega}\|_{\infty,\Gamma_{1,n}}
=1.
\]
By the spectral-set property of $\mathbf{T}$,
\[
\left\|
(P-t\omega A)
(I-t\overline{\omega}B)^{-1}
\right\|\leq 1.
\]
Equivalently,
\[
\begin{aligned}
(I-t\overline{\omega}B)^{-*}
(P-t\omega A)^*(P-t\omega A)
(I-t\overline{\omega}B)^{-1}
\leq I.
\end{aligned}
\]
Multiplying on the left by
$(I-t\overline{\omega}B)^*$ and on the right by
$I-t\overline{\omega}B$, we obtain
\[
(P-t\omega A)^*(P-t\omega A)
\leq
(I-t\overline{\omega}B)^*
(I-t\overline{\omega}B).
\]
Expanding both sides gives
\[
\begin{aligned}
P^*P-t\omega P^*A
-t\overline{\omega}A^*P+t^2A^*A\leq
I-t\overline{\omega}B-t\omega B^*
+t^2B^*B.
\end{aligned}
\]
Therefore,
\[
\begin{aligned}
I-P^*P+t^2(B^*B-A^*A)
+
t\omega(P^*A-B^*)
+
t\overline{\omega}(A^*P-B)
\geq 0.
\end{aligned}
\]
Since $D_P^2=I-P^*P$, this is precisely
\eqref{fundamental-positivity-one}.
Interchanging $A$ and $B$ and applying the same
argument to $g_{j,t,\omega}$ yields
\eqref{fundamental-positivity-two}.

We next eliminate the quadratic terms.
Taking $\omega=1$ and $\omega=-1$ in
\eqref{fundamental-positivity-two} and averaging
the resulting inequalities, we obtain
\begin{equation}\label{averaged-positivity-two}
D_P^2+t^2(A^*A-B^*B)\geq 0.
\end{equation}
Adding \eqref{averaged-positivity-two} to
\eqref{fundamental-positivity-one} gives
\[
2D_P^2+
2t\operatorname{Re}
\bigl(\omega(P^*A-B^*)\bigr)
\geq 0.
\]
Hence
\[
D_P^2+
t\operatorname{Re}
\bigl(\omega(P^*A-B^*)\bigr)
\geq 0.
\]
Since
\[
P^*A-B^*=-(B-A^*P)^*,
\]
and since $\omega$ ranges over the entire unit circle,
we obtain
\[
D_P^2+
t\operatorname{Re}
\bigl(\omega(B-A^*P)\bigr)
\geq 0.
\]
Similarly, averaging
\eqref{fundamental-positivity-one} for the phases
$1$ and $-1$, and adding the resulting inequality
to \eqref{fundamental-positivity-two}, gives
\[
D_P^2+
t\operatorname{Re}
\bigl(\omega(P^*B-A^*)\bigr)
\geq 0.
\]
Using
\[
P^*B-A^*=-(A-B^*P)^*,
\]
we conclude that
\[
D_P^2+
t\operatorname{Re}
\bigl(\omega(A-B^*P)\bigr)
\geq 0.
\]
This proves both \eqref{fundamental-linear-one}
and \eqref{fundamental-linear-two}.
\end{proof}
The positivity inequalities established in
Lemma \ref{fundamental-positivity} provide estimates
for the diagonal matrix coefficients of the operators
appearing in the fundamental equations.
To pass from these scalar estimates to operator
factorizations, we require a general defect-space
factorization principle. The following lemma isolates
the functional-analytic argument involved in this
passage.
In addition to establishing existence and uniqueness
of the factorizing operator, it provides a quantitative
estimate for its numerical radius.
\begin{lem}\label{abstract-defect-factorization}
Let $D$ be a bounded positive operator on a Hilbert
space $\mathcal{H}$, and let
\(
\mathcal{D}=\overline{\operatorname{Ran}D}.
\)
Suppose that $L\in\mathcal{B}(\mathcal{H})$ satisfies
\begin{equation}\label{abstract-diagonal-estimate}
|\langle Lh,h\rangle|
\leq c\|Dh\|^2,
\quad h\in\mathcal{H},
\end{equation}
for some constant $c\geq 0$.
Then there exists a unique operator
$F\in\mathcal{B}(\mathcal{D})$ such that
\(
L=DFD.
\)
Moreover,
\(
w(F)\leq c~\text{and}~
\|F\|\leq 2c,
\)
where $w(F)$ denotes the numerical radius of $F$.
\end{lem}

\begin{proof}
We take the inner product to be linear in its first
variable.
By the complex polarization identity,
\[
4\langle Lh,k\rangle
=
\sum_{\ell=0}^{3}
i^\ell
\langle L(h+i^\ell k),h+i^\ell k\rangle.
\]
Consequently, using
\eqref{abstract-diagonal-estimate}, we obtain
\[
\begin{aligned}
4|\langle Lh,k\rangle|
&\leq
\sum_{\ell=0}^{3}
|\langle L(h+i^\ell k),h+i^\ell k\rangle|\\
&\leq
c\sum_{\ell=0}^{3}
\|Dh+i^\ell Dk\|^2\\
&=
4c(\|Dh\|^2+\|Dk\|^2).
\end{aligned}
\]
Thus
\begin{equation}\label{polarization-defect-bound}
|\langle Lh,k\rangle|
\leq
c(\|Dh\|^2+\|Dk\|^2).
\end{equation}
Replacing $h$ and $k$ in
\eqref{polarization-defect-bound} by $sh$ and
$s^{-1}k$, respectively, where $s>0$, gives
\[
|\langle Lh,k\rangle|
\leq
c\left(s^2\|Dh\|^2+s^{-2}\|Dk\|^2\right).
\]
If $Dh\neq 0$ and $Dk\neq 0$, choosing
\[
s=\left(\frac{\|Dk\|}{\|Dh\|}\right)^{1/2}
\]
yields
\begin{equation}\label{product-defect-bound}
|\langle Lh,k\rangle|
\leq
2c\|Dh\|\|Dk\|.
\end{equation}
If $Dh=0$ or $Dk=0$, the same conclusion follows
by letting $s$ tend to infinity or zero,
respectively, in the preceding estimate.
Hence \eqref{product-defect-bound} holds for all
$h,k\in\mathcal{H}$.
Define a sesquilinear form on $\operatorname{Ran}D$
by
\[
\mathfrak{b}(Dh,Dk)=\langle Lh,k\rangle.
\]
The estimate \eqref{product-defect-bound} shows
that this definition is independent of the choice
of representatives $h$ and $k$. Moreover,
\[
|\mathfrak{b}(Dh,Dk)|
\leq
2c\|Dh\|\|Dk\|.
\]
Therefore, $\mathfrak{b}$ extends uniquely to a
bounded sesquilinear form on $\mathcal{D}$.
By the representation theorem for bounded
sesquilinear forms, there exists a unique bounded
operator $F$ on $\mathcal{D}$ such that
\[
\mathfrak{b}(u,v)=\langle Fu,v\rangle,
\quad u,v\in\mathcal{D}.
\]
In particular,
\(
\langle FDh,Dk\rangle
=
\langle Lh,k\rangle,
 h,k\in\mathcal{H}.
\)
Since $D$ is self-adjoint, it follows that
\[
\langle DFDh,k\rangle
=
\langle Lh,k\rangle.
\]
Consequently,
\(
L=DFD.
\)
Furthermore, by \eqref{abstract-diagonal-estimate},
\[
|\langle FDh,Dh\rangle|
=
|\langle Lh,h\rangle|
\leq c\|Dh\|^2.
\]
Since $\operatorname{Ran}D$ is dense in
$\mathcal{D}$, continuity yields
\[
|\langle Fu,u\rangle|
\leq c\|u\|^2,
\quad u\in\mathcal{D}.
\]
Therefore,
\(
w(F)\leq c.
\)
The standard numerical radius inequality
\(
w(F)\leq\|F\|\leq 2w(F)
\)
now gives
\(
\|F\|\leq 2c.
\)
Finally, suppose that $F_1,F_2\in\mathcal{B}(\mathcal{D})$
satisfy
\[
DF_1D=DF_2D.
\]
Then
\[
\langle(F_1-F_2)Dh,Dk\rangle=0,
\quad h,k\in\mathcal{H}.
\]
The density of $\operatorname{Ran}D$ in
$\mathcal{D}$ implies that $F_1=F_2$.
This completes the proof.
\end{proof}
\subsection{Existence and uniqueness of fundamental operators}
We are now in a position to establish the existence
and uniqueness of the operators appearing in the
fundamental equations \eqref{Fundamental}.
The significance of the following theorem is twofold.
First, it shows that the reflection defects of a
$\Gamma_{1,n}$-contraction are completely determined
by operators acting on the defect space of its
distinguished component. Secondly, the theorem is
obtained solely from the scalar spectral-set property
of the tuple.
Thus the fundamental operators are available for every
$\Gamma_{1,n}$-contraction, irrespective of whether
the tuple admits a $\Gamma_{1,n}$-isometric or unitary
dilation. This makes them suitable invariants for
investigating the structure and dilation theory of
arbitrary $\Gamma_{1,n}$-contractions.
\begin{thm}\label{fund}
Let
\(
\mathbf{T}
=
(T_1,\ldots,T_{n+1},S_1,\ldots,S_n)
\)
be a $\Gamma_{1,n}$-contraction on a Hilbert space
$\mathcal{H}$, and let $P=T_{n+1}$.
Then there exist unique operators
\(
F_1,\ldots,F_n,E_1,\ldots,E_n
\in\mathcal{B}(\mathcal{D}_P)
\)
satisfying the fundamental equations
\begin{equation}\label{fundamental-equations-main}
\begin{aligned}
T_j-S_{n+1-j}^*P
=D_PF_jD_P,
S_j-T_{n+1-j}^*P
=D_PE_jD_P,
\quad 1\leq j\leq n.
\end{aligned}
\end{equation}
\end{thm}

\begin{proof}
Fix $j\in\{1,\ldots,n\}$ and set
\(
A=T_j,\qquad B=S_{n+1-j}.
\)
By Lemma \ref{fundamental-positivity}, for every
$\omega\in\mathbb{T}$ and every sufficiently small
$t>0$, we have
\[
D_P^2+
t\operatorname{Re}\bigl(\omega(A-B^*P)\bigr)
\geq 0.
\]
Taking inner products with an arbitrary vector
$h\in\mathcal{H}$, we obtain
\[
\|D_Ph\|^2+
t\operatorname{Re}
\left(\omega\langle(A-B^*P)h,h\rangle\right)
\geq 0.
\]
If $\langle(A-B^*P)h,h\rangle\neq 0$, choose
\[
\omega
=
-\frac{
\overline{\langle(A-B^*P)h,h\rangle}
}{
|\langle(A-B^*P)h,h\rangle|
}.
\]
It follows that
\[
\|D_Ph\|^2
-
t|\langle(A-B^*P)h,h\rangle|
\geq 0.
\]
The same inequality is immediate when the diagonal
matrix coefficient vanishes. Consequently,
\[
|\langle(A-B^*P)h,h\rangle|
\leq t^{-1}\|D_Ph\|^2,
\qquad h\in\mathcal{H}.
\]
Applying Lemma \ref{abstract-defect-factorization}
with
\[
D=D_P,\qquad L=A-B^*P,
\]
we obtain a unique operator
$F_j\in\mathcal{B}(\mathcal{D}_P)$ satisfying
\(
A-B^*P=D_PF_jD_P.
\)
Equivalently,
\(
T_j-S_{n+1-j}^*P=D_PF_jD_P.
\)
Similarly, the second positivity inequality in
Lemma \ref{fundamental-positivity} gives
\[
|\langle(B-A^*P)h,h\rangle|
\leq t^{-1}\|D_Ph\|^2.
\]
A further application of
Lemma \ref{abstract-defect-factorization}
produces a unique operator
$E_{n+1-j}\in\mathcal{B}(\mathcal{D}_P)$ such that
\[
B-A^*P=D_PE_{n+1-j}D_P.
\]
That is,
\(
S_{n+1-j}-T_j^*P
=
D_PE_{n+1-j}D_P.
\)
Since $j$ was arbitrary, replacing $j$ by $n+1-j$
in the latter identity yields
\(
S_j-T_{n+1-j}^*P=D_PE_jD_P, 1\leq j\leq n.
\)
The uniqueness of each of the operators follows
from Lemma \ref{abstract-defect-factorization}.
\end{proof}

\begin{defn}
The operators
\(
F_1,\ldots,F_n,E_1,\ldots,E_n
\)
appearing in \eqref{fundamental-equations-main}
are called the fundamental operators of the
$\Gamma_{1,n}$-contraction $\mathbf{T}$.
The ordered tuple
\(
(F_1,\ldots,F_n,E_1,\ldots,E_n)
\)
will be referred to as the fundamental operator
tuple of $\mathbf{T}$.
\end{defn}

\begin{rem}
The fundamental equations describe precisely the
deviation of $\mathbf{T}$ from the reflection
identities satisfied by a $\Gamma_{1,n}$-unitary.
In particular, when $P$ is unitary, $D_P=0$, and
the fundamental equations reduce to
\[
T_j=S_{n+1-j}^*P,\quad
S_j=T_{n+1-j}^*P,
\quad 1\leq j\leq n.
\]
These identities, together with the spectral-set
condition on the denominator coordinates, imply
that $\mathbf{T}$ is a $\Gamma_{1,n}$-unitary by
Theorem \ref{Main Unitary Thm}.
\end{rem}
\subsection{Fundamental operators of the adjoint tuple}

The fundamental equations associated with $\mathbf{T}$
describe its reflection defects in terms of $D_P$.
For the study of simultaneous reducing subspaces,
isometric dilations and functional models, it is
equally important to consider the corresponding
equations involving the defect operator
\(
D_{P^*}=(I-PP^*)^{1/2}.
\)
The coefficient domain $\Gamma_{1,n}$ is invariant
under coordinatewise complex conjugation. This
geometric symmetry implies that the adjoint tuple
of a $\Gamma_{1,n}$-contraction is again a
$\Gamma_{1,n}$-contraction.
Consequently, the fundamental operator theory
developed above applies to the adjoint tuple as
well. The resulting operators will play a central
role in the subsequent construction of
$\Gamma_{1,n}$-isometric dilations.
\begin{prop}\label{adjoint-fundamental-operators}
Let
\(
\mathbf{T}
=
(T_1,\ldots,T_{n+1},S_1,\ldots,S_n)
\)
be a $\Gamma_{1,n}$-contraction. Then the adjoint
tuple
\(
\mathbf{T}^*
=
(T_1^*,\ldots,T_{n+1}^*,S_1^*,\ldots,S_n^*)
\)
is also a $\Gamma_{1,n}$-contraction.
In particular, there exist unique operators
\[
\widehat F_1,\ldots,\widehat F_n,
\widehat E_1,\ldots,\widehat E_n
\in\mathcal{B}(\mathcal{D}_{P^*})
\]
satisfying
\begin{equation}\label{adjoint-fundamental-equations}
\begin{aligned}
T_j^*-S_{n+1-j}P^*
=D_{P^*}\widehat F_jD_{P^*},
S_j^*-T_{n+1-j}P^*
=D_{P^*}\widehat E_jD_{P^*},
\qquad 1\leq j\leq n.
\end{aligned}
\end{equation}
\end{prop}

\begin{proof}
Recall that the defining polynomial satisfies
\[
R_{\overline{\mathbf{x}},
\overline{\mathbf{y}}}(z,w)
=
\overline{
R_{\mathbf{x},\mathbf{y}}
(\overline z,\overline w)
}.
\]
Since $\mathbb{D}^2$ is invariant under
coordinatewise complex conjugation, the zero-free
characterization of $\Gamma_{1,n}$ implies that
\[
(\mathbf{x},\mathbf{y})\in\Gamma_{1,n}
\quad\Longleftrightarrow\quad
(\overline{\mathbf{x}},\overline{\mathbf{y}})
\in\Gamma_{1,n}.
\]
For a polynomial $p$ in $2n+1$ variables, define
\[
p^\sharp(\boldsymbol{\zeta})
=
\overline{p(\overline{\boldsymbol{\zeta}})}.
\]
Then $p^\sharp$ is a polynomial and
\[
p(\mathbf{T}^*)=p^\sharp(\mathbf{T})^*.
\]
Consequently,
\[
\begin{aligned}
\|p(\mathbf{T}^*)\|
&=\|p^\sharp(\mathbf{T})\|\\
&\leq
\sup_{\boldsymbol{\zeta}\in\Gamma_{1,n}}
|p^\sharp(\boldsymbol{\zeta})|\\
&=
\sup_{\boldsymbol{\zeta}\in\Gamma_{1,n}}
|p(\overline{\boldsymbol{\zeta}})|\\
&=
\sup_{\boldsymbol{\zeta}\in\Gamma_{1,n}}
|p(\boldsymbol{\zeta})|.
\end{aligned}
\]
By Theorem \ref{polynomial-rational-spectral-set},
it follows that $\mathbf{T}^*$ is a
$\Gamma_{1,n}$-contraction.
Applying Theorem \ref{fund} to $\mathbf{T}^*$,
whose distinguished component is $P^*$, yields
the existence and uniqueness of the operators
$\widehat F_j$ and $\widehat E_j$ satisfying
\eqref{adjoint-fundamental-equations}.
\end{proof}
\subsection{Canonical decomposition}
The classical canonical decomposition theorem for a
contraction separates its maximal unitary reducing
part from its completely non-unitary part. In the
case of a commuting tuple, however, the canonical
decomposition of one component need not automatically
give a simultaneous reducing decomposition of the
entire tuple.
For a $\Gamma_{1,n}$-contraction, the fundamental
equations for the tuple and its adjoint provide
additional relations between the individual
components. These relations force the off-diagonal
blocks, relative to the canonical decomposition of
the distinguished component, to vanish.
Before establishing the canonical decomposition
theorem, we record an elementary intertwining
principle. This result will be used to show that
the off-diagonal blocks cannot connect a unitary
operator with a completely non-unitary contraction
while simultaneously intertwining their adjoints.

\begin{lem}\label{unitary-cnu-intertwining}
Let $U$ be a unitary operator on a Hilbert space
$\mathcal{H}_u$, and let $C$ be a completely
non-unitary contraction on a Hilbert space
$\mathcal{H}_c$.
Suppose that
$L\in\mathcal{B}(\mathcal{H}_u,\mathcal{H}_c)$
satisfies
\[
CL=LU
\quad\text{and}\quad
C^*L=LU^*.
\]
Then $L=0$.
\end{lem}

\begin{proof}
Let
\(
\mathcal{M}=\overline{\operatorname{Ran}L}.
\)
The relation $CL=LU$ implies that
\(
C(\operatorname{Ran}L)\subseteq\operatorname{Ran}L.
\)
Similarly, $C^*L=LU^*$ implies that
\(
C^*(\operatorname{Ran}L)\subseteq\operatorname{Ran}L.
\)
By continuity, $\mathcal{M}$ is invariant under
both $C$ and $C^*$. Thus $\mathcal{M}$ reduces $C$.
Furthermore,
\[
\begin{aligned}
C^*CL
&=C^*LU\\
&=LU^*U\\
&=L,
\end{aligned}
\]
and
\[
\begin{aligned}
CC^*L
&=CLU^*\\
&=LUU^*\\
&=L.
\end{aligned}
\]
It follows that
\[
C^*C|_{\mathcal{M}}=I_{\mathcal{M}}
\quad\text{and}\quad
CC^*|_{\mathcal{M}}=I_{\mathcal{M}}.
\]
Hence $C|_{\mathcal{M}}$ is unitary.
Since $C$ is completely non-unitary, it has no
nonzero reducing subspace on which its restriction
is unitary. Consequently,
\(
\mathcal{M}=\{0\}.
\)
Therefore $L=0$.
\end{proof}
We now establish that the canonical decomposition of
the distinguished component of a $\Gamma_{1,n}$-contraction
induces a simultaneous canonical decomposition of the
entire commuting tuple.
More precisely, the maximal unitary reducing subspace
of $P=T_{n+1}$ reduces every component of $\mathbf{T}$.
Moreover, the restriction of $\mathbf{T}$ to this
subspace is a $\Gamma_{1,n}$-unitary, whereas its
restriction to the orthogonal complement is a
$\Gamma_{1,n}$-contraction whose distinguished component
is completely non-unitary.
Thus the study of arbitrary $\Gamma_{1,n}$-contractions
can be reduced to the study of $\Gamma_{1,n}$-unitaries
and completely non-unitary $\Gamma_{1,n}$-contractions.
This decomposition is particularly useful in dilation
theory, since the unitary summand already possesses
the desired normal boundary structure. Consequently,
the essential dilation-theoretic difficulties are
concentrated in the completely non-unitary summand.
\begin{thm}\label{Decomposition of T}
Let
\(
\mathbf{T}
=
(T_1,\ldots,T_{n+1},S_1,\ldots,S_n)
\)
be a $\Gamma_{1,n}$-contraction on a Hilbert space
$\mathcal{H}$, and let $P=T_{n+1}$.
Let $\mathcal{H}_u$ be the maximal reducing subspace
of $P$ on which $P$ is unitary, and let
\[
\mathcal{H}_c=\mathcal{H}\ominus\mathcal{H}_u.
\]
Then the following statements hold:
\begin{enumerate}
    \item Both $\mathcal{H}_u$ and $\mathcal{H}_c$
    reduce every component of $\mathbf{T}$.

    \item The restricted tuple
    \(
    \mathbf{T}_u
    =
    (T_1|_{\mathcal{H}_u},\ldots,
    T_{n+1}|_{\mathcal{H}_u},
    S_1|_{\mathcal{H}_u},\ldots,
    S_n|_{\mathcal{H}_u})
    \)
    is a $\Gamma_{1,n}$-unitary.

    \item The restricted tuple
    \(
    \mathbf{T}_c
    =
    (T_1|_{\mathcal{H}_c},\ldots,
    T_{n+1}|_{\mathcal{H}_c},
    S_1|_{\mathcal{H}_c},\ldots,
    S_n|_{\mathcal{H}_c})
    \)
    is a completely non-unitary
    $\Gamma_{1,n}$-contraction, in the sense that
    $P|_{\mathcal{H}_c}$ is completely non-unitary.

    \item The decomposition
    \(
    \mathbf{T}=\mathbf{T}_u\oplus\mathbf{T}_c
    \)
    is unique, and $\mathcal{H}_u$ is the maximal
    common reducing subspace of $\mathbf{T}$ on
    which the restricted tuple is a
    $\Gamma_{1,n}$-unitary.
\end{enumerate}
Either summand is allowed to be trivial.
\end{thm}

\begin{proof}
By the classical canonical decomposition theorem
for contractions, there exists a unique orthogonal
decomposition
\(
\mathcal{H}=\mathcal{H}_u\oplus\mathcal{H}_c
\)
such that
\[
P=
\begin{bmatrix}
U&0\\
0&C
\end{bmatrix},
\]
where $U=P|_{\mathcal{H}_u}$ is unitary and
$C=P|_{\mathcal{H}_c}$ is completely non-unitary.
Since $U$ is unitary, we have
\begin{equation}\label{canonical-defect-blocks}
D_P=
\begin{bmatrix}
0&0\\
0&D_C
\end{bmatrix},
\quad
D_{P^*}=
\begin{bmatrix}
0&0\\
0&D_{C^*}
\end{bmatrix}.
\end{equation}
Fix $j\in\{1,\ldots,n\}$ and set
\(
A=T_j, B=S_{n+1-j}.
\)
Relative to the decomposition
$\mathcal{H}=\mathcal{H}_u\oplus\mathcal{H}_c$,
write
\[
A=
\begin{bmatrix}
A_{11}&A_{12}\\
A_{21}&A_{22}
\end{bmatrix},
\qquad
B=
\begin{bmatrix}
B_{11}&B_{12}\\
B_{21}&B_{22}
\end{bmatrix}.
\]
We shall prove that
\(
A_{12}=A_{21}=B_{12}=B_{21}=0.
\)
Since $AP=PA$, we have
\[
\begin{bmatrix}
A_{11}U&A_{12}C\\
A_{21}U&A_{22}C
\end{bmatrix}
=
\begin{bmatrix}
UA_{11}&UA_{12}\\
CA_{21}&CA_{22}
\end{bmatrix}.
\]
Comparing the off-diagonal blocks yields
\begin{equation}\label{canonical-A-commutation}
A_{12}C=UA_{12},
\qquad
CA_{21}=A_{21}U.
\end{equation}
Similarly, the identity $BP=PB$ gives
\begin{equation}\label{canonical-B-commutation}
B_{12}C=UB_{12},
\qquad
CB_{21}=B_{21}U.
\end{equation}
By Theorem \ref{fund}, there exist operators
$F_j,E_{n+1-j}\in\mathcal{B}(\mathcal{D}_P)$
such that
\[
A-B^*P=D_PF_jD_P
\quad \text{
and}\quad
B-A^*P=D_PE_{n+1-j}D_P.
\]
By \eqref{canonical-defect-blocks}, the right-hand
sides of these equations have zero $(1,1)$,
$(1,2)$ and $(2,1)$ blocks.
On the other hand,
\[
A-B^*P
=
\begin{bmatrix}
A_{11}-B_{11}^*U&
A_{12}-B_{21}^*C\\
A_{21}-B_{12}^*U&
A_{22}-B_{22}^*C
\end{bmatrix}.
\]
Consequently,
\begin{equation}\label{canonical-first-reflection}
\begin{aligned}
A_{11}=B_{11}^*U,\quad
A_{12}=B_{21}^*C,\quad
A_{21}=B_{12}^*U.
\end{aligned}
\end{equation}
Similarly,
\[
B-A^*P
=
\begin{bmatrix}
B_{11}-A_{11}^*U&
B_{12}-A_{21}^*C\\
B_{21}-A_{12}^*U&
B_{22}-A_{22}^*C
\end{bmatrix},
\]
and therefore
\begin{equation}\label{canonical-second-reflection}
\begin{aligned}
B_{11}&=A_{11}^*U,\quad
B_{12}&=A_{21}^*C,\quad
B_{21}&=A_{12}^*U.
\end{aligned}
\end{equation}
By Proposition \ref{adjoint-fundamental-operators},
the adjoint tuple satisfies
\[
A^*-BP^*
=
D_{P^*}\widehat F_jD_{P^*}\quad\text{
and}\quad
B^*-AP^*
=
D_{P^*}\widehat E_{n+1-j}D_{P^*}.
\]
Again, by \eqref{canonical-defect-blocks}, the
off-diagonal blocks of the right-hand sides vanish.
Expanding the first equation gives
\[
A^*-BP^*
=
\begin{bmatrix}
A_{11}^*-B_{11}U^*&
A_{21}^*-B_{12}C^*\\
A_{12}^*-B_{21}U^*&
A_{22}^*-B_{22}C^*
\end{bmatrix}.
\]
Hence
\begin{equation}\label{canonical-adjoint-first}
A_{21}^*=B_{12}C^*,\quad
A_{12}^*=B_{21}U^*.
\end{equation}
Similarly, expanding the second equation yields
\begin{equation}\label{canonical-adjoint-second}
B_{21}^*=A_{12}C^*,
\quad
B_{12}^*=A_{21}U^*.
\end{equation}
By \eqref{canonical-second-reflection},
\(
B_{21}=A_{12}^*U.
\)
Taking adjoints, we obtain
\(
B_{21}^*=U^*A_{12}.
\)
Combining this identity with the first equation in
\eqref{canonical-adjoint-second}, we conclude that
\(
A_{12}C^*=U^*A_{12}.
\)
Together with \eqref{canonical-A-commutation},
this gives
\(
A_{12}C=UA_{12},
A_{12}C^*=U^*A_{12}.
\)
Taking adjoints of these identities, we obtain
\(
C^*A_{12}^*=A_{12}^*U^*,
CA_{12}^*=A_{12}^*U.
\)
Since $A_{12}^*$ maps $\mathcal{H}_u$ into
$\mathcal{H}_c$, Lemma
\ref{unitary-cnu-intertwining} implies that
\(
A_{12}^*=0.
\)
Consequently, $A_{12}=0$.
Next, by \eqref{canonical-second-reflection},
\(
B_{12}=A_{21}^*C.
\)
Taking adjoints yields
\(
B_{12}^*=C^*A_{21}.
\)
Combining this with the second identity in
\eqref{canonical-adjoint-second}, we obtain
\(
C^*A_{21}=A_{21}U^*.
\)
On the other hand, by
\eqref{canonical-A-commutation},
\(
CA_{21}=A_{21}U.
\)
Since $A_{21}$ maps $\mathcal{H}_u$ into
$\mathcal{H}_c$, another application of
Lemma \ref{unitary-cnu-intertwining} yields
\(
A_{21}=0.
\)
Finally, using
\eqref{canonical-second-reflection}, we obtain
\(
B_{21}=A_{12}^*U=0
\)
and
\(
B_{12}=A_{21}^*C=0.
\)
Thus
\[
A=
\begin{bmatrix}
A_{11}&0\\
0&A_{22}
\end{bmatrix},
\quad
B=
\begin{bmatrix}
B_{11}&0\\
0&B_{22}
\end{bmatrix}.
\]
Since $j$ was arbitrary, both $\mathcal{H}_u$
and $\mathcal{H}_c$ reduce every component of
$\mathbf{T}$. This proves assertion $(1)$.
Since $\mathcal{H}_u$ reduces every component of
$\mathbf{T}$, for every polynomial $p$ we have
\[
p(\mathbf{T}_u)
=
p(\mathbf{T})|_{\mathcal{H}_u}.
\]
Consequently,
\[
\begin{aligned}
\|p(\mathbf{T}_u)\|
&\leq\|p(\mathbf{T})\|\\
&\leq
\sup_{\boldsymbol{\zeta}\in\Gamma_{1,n}}
|p(\boldsymbol{\zeta})|.
\end{aligned}
\]
By Theorem \ref{polynomial-rational-spectral-set},
$\mathbf{T}_u$ is a $\Gamma_{1,n}$-contraction.
Moreover, its distinguished component
\(
P|_{\mathcal{H}_u}=U
\)
is unitary. Hence Theorem \ref{Main Unitary Thm}
implies that $\mathbf{T}_u$ is a
$\Gamma_{1,n}$-unitary. This proves assertion $(2)$.
Since $\mathcal{H}_c$ also reduces every component
of $\mathbf{T}$, the same argument shows that
$\mathbf{T}_c$ is a $\Gamma_{1,n}$-contraction.
Its distinguished component is
\(
P|_{\mathcal{H}_c}=C,
\)
which is completely non-unitary by construction.
Thus $\mathbf{T}_c$ is a completely non-unitary
$\Gamma_{1,n}$-contraction. This proves assertion $(3)$.
Let $\mathcal{M}$ be a common reducing subspace
of $\mathbf{T}$ such that
$\mathbf{T}|_{\mathcal{M}}$ is a
$\Gamma_{1,n}$-unitary.
By Theorem \ref{Main Unitary Thm},
$P|_{\mathcal{M}}$ is unitary. Since $\mathcal{M}$
reduces $P$, the maximality of $\mathcal{H}_u$
implies that
\(
\mathcal{M}\subseteq\mathcal{H}_u.
\)
Thus $\mathcal{H}_u$ is the maximal common reducing
subspace on which the restricted tuple is a
$\Gamma_{1,n}$-unitary.
The uniqueness of the decomposition follows from
the uniqueness of the classical canonical
decomposition of $P$.
This completes the proof.
\end{proof}
The preceding theorem identifies the canonical
decomposition of $\mathbf{T}$ through the distinguished
component $P$. It is therefore natural to seek an
explicit description of the maximal unitary reducing
subspace in terms of $P$ and $P^*$.
The following corollary provides such a description.
In particular, it shows that the maximal
$\Gamma_{1,n}$-unitary summand is determined entirely
by the norm-preserving behaviour of the positive
powers of $P$ and $P^*$.
\begin{cor}\label{explicit-canonical-decomposition}
Let $\mathbf{T}$ be a $\Gamma_{1,n}$-contraction and
let $P=T_{n+1}$. Then its maximal unitary reducing
subspace is given by
\[
\mathcal{H}_u
=
\bigcap_{k=1}^{\infty}
\left(
\ker(I-P^{*k}P^k)
\cap
\ker(I-P^kP^{*k})
\right).
\]
Equivalently,
\[
\mathcal{H}_u
=
\left\{
h\in\mathcal{H}:
\|P^kh\|=\|h\|=\|P^{*k}h\|,
\quad k\geq 1
\right\}.
\]
Moreover, this subspace reduces every component of
$\mathbf{T}$.
\end{cor}

\begin{proof}
The displayed descriptions of $\mathcal{H}_u$
follow from the classical canonical decomposition
of a contraction.
Indeed, since $P$ is a contraction,
\[
I-P^{*k}P^k\geq 0,
\qquad
I-P^kP^{*k}\geq 0.
\]
Therefore,
\[
\begin{aligned}
h\in\ker {I-P^{*k}P^k}
&\Longleftrightarrow
\langle(I-P^{*k}P^k)h,h\rangle=0\\
&\Longleftrightarrow
\|P^kh\|=\|h\|.
\end{aligned}
\]
Similarly,
\[
h\in\ker {I-P^kP^{*k}}
\Longleftrightarrow
\|P^{*k}h\|=\|h\|.
\]
The intersection of these subspaces over all
positive integers $k$ is precisely the maximal
reducing subspace on which $P$ is unitary.
The simultaneous reducing property follows from
Theorem \ref{Decomposition of T}.
\end{proof}
\subsection{Quantitative bounds for fundamental operators}
The existence and uniqueness theorem establishes
that the reflection defects of a
$\Gamma_{1,n}$-contraction factor through the defect
space of its distinguished component.
For subsequent applications to functional models
and isometric dilations, it is important to obtain
quantitative estimates for the fundamental operators.
Such estimates provide uniform control of the
operator-valued symbols constructed from these
operators.
The scalar positivity argument developed in
Lemma \ref{fundamental-positivity} yields estimates
in terms of the coordinate bounds of $\Gamma_{1,n}$.
In particular, the numerical radii of the fundamental
operators can be controlled solely by the geometry
of the underlying domain.
\begin{prop}\label{fundamental-operator-bounds}
Let $\mathbf{T}$ be a $\Gamma_{1,n}$-contraction
with fundamental operators
\(
F_1,\ldots,F_n,E_1,\ldots,E_n.
\)
For each $1\leq j\leq n$, define
\[
M_j
=
\max_{\boldsymbol{\zeta}\in\Gamma_{1,n}}
\max\{|x_j|,|y_{n+1-j}|\}.
\]
Then
\(
w(F_j)\leq M_j,
w(E_{n+1-j})\leq M_j.
\)
Consequently,
\(
\|F_j\|\leq 2M_j,
\|E_{n+1-j}\|\leq 2M_j.
\)
The same estimates hold for the corresponding
fundamental operators of the adjoint tuple.
\end{prop}

\begin{proof}
Fix $j\in\{1,\ldots,n\}$ and write
\(
A=T_j, B=S_{n+1-j}.
\)
Suppose first that $M_j>0$.
By Lemma \ref{fundamental-positivity}, for every
$0<t<M_j^{-1}$, we have
\[
|\langle(A-B^*P)h,h\rangle|
\leq t^{-1}\|D_Ph\|^2
\quad \text{
and}\quad
|\langle(B-A^*P)h,h\rangle|
\leq t^{-1}\|D_Ph\|^2,
\quad h\in\mathcal{H}.
\]
Using the fundamental equations, we obtain
\[
|\langle F_jD_Ph,D_Ph\rangle|
\leq t^{-1}\|D_Ph\|^2
\quad \text{
and}
\quad
|\langle E_{n+1-j}D_Ph,D_Ph\rangle|
\leq t^{-1}\|D_Ph\|^2.
\]
Since $\operatorname{Ran}D_P$ is dense in
$\mathcal{D}_P$, it follows that
\[
w(F_j)\leq t^{-1},
\quad
w(E_{n+1-j})\leq t^{-1}.
\]
Letting $t\uparrow M_j^{-1}$ gives
\[
w(F_j)\leq M_j,
\quad
w(E_{n+1-j})\leq M_j.
\]
The standard numerical radius inequality
\(
\|L\|\leq 2w(L)
\)
now yields
\[
\|F_j\|\leq 2M_j,
\quad
\|E_{n+1-j}\|\leq 2M_j.
\]
If $M_j=0$, the spectral-set inequality implies
that $A=B=0$. The fundamental equations and their
uniqueness then give
\(
F_j=E_{n+1-j}=0.
\)
Thus the asserted inequalities also hold in this case.
Finally, by Proposition
\ref{adjoint-fundamental-operators}, $\mathbf{T}^*$
is a $\Gamma_{1,n}$-contraction. Applying the
preceding argument to $\mathbf{T}^*$ proves the
corresponding estimates for
$\widehat F_j$ and $\widehat E_{n+1-j}$.
\end{proof}
The constants appearing in Proposition
\ref{fundamental-operator-bounds} depend only on the
coordinate geometry of $\Gamma_{1,n}$.
Using the elementary coefficient estimates
\[
|x_j|+|y_j|
\leq \binom{n+1}{j},
\quad
|y_j|\leq\binom{n}{j},
\quad 1\leq j\leq n,
\]
we obtain explicit upper bounds for the numerical
radii and operator norms of the fundamental operators.
\begin{cor}\label{explicit-fundamental-bounds}
Let $\mathbf{T}$ be a $\Gamma_{1,n}$-contraction.
Then, for every $1\leq j\leq n$,
\[
w(F_j)\leq\binom{n+1}{j},
\quad
w(E_j)\leq\binom{n+1}{j}.
\]
Consequently,
\[
\|F_j\|\leq 2\binom{n+1}{j},
\quad
\|E_j\|\leq 2\binom{n+1}{j}.
\]
The corresponding estimates also hold for the
fundamental operators of $\mathbf{T}^*$.
\end{cor}

\begin{proof}
By the coordinate estimates for $\Gamma_{1,n}$,
\[
|x_j|\leq\binom{n+1}{j}
\quad \text{
and}
\quad
|y_{n+1-j}|
\leq
\binom{n}{n+1-j}
=
\binom{n}{j-1}
\leq
\binom{n+1}{j}.
\]
Consequently,
\(
M_j\leq\binom{n+1}{j}.
\)
Proposition \ref{fundamental-operator-bounds}
therefore gives
\(
w(F_j)\leq\binom{n+1}{j}.
\)
Similarly,
\[
w(E_j)\leq M_{n+1-j}
\leq
\binom{n+1}{n+1-j}
=
\binom{n+1}{j}.
\]
The operator norm estimates follow from
$\|L\|\leq 2w(L)$.
The estimates for the adjoint fundamental operators
follow in the same manner.
\end{proof}
\subsection{Covariance of fundamental operators}

The fundamental operators are intrinsic to the
$\Gamma_{1,n}$-contraction from which they arise.
It is therefore natural to investigate their
behaviour under transformations preserving the
operator-theoretic structure of the tuple.

We first show that unitary equivalence of two
$\Gamma_{1,n}$-contractions induces simultaneous
unitary equivalence of their fundamental operator
tuples.

This result provides a necessary condition for
unitary equivalence of $\Gamma_{1,n}$-contractions
and will be useful in comparing the functional
models developed in subsequent sections.

\begin{prop}\label{fundamental-unitary-equivalence}
Let
\(
\mathbf{T}
=
(T_1,\ldots,T_{n+1},S_1,\ldots,S_n)
\)
and
\(
\mathbf{T}'
=
(T_1',\ldots,T_{n+1}',S_1',\ldots,S_n')
\)
be $\Gamma_{1,n}$-contractions on Hilbert spaces
$\mathcal{H}$ and $\mathcal{H}'$, respectively.
Suppose that there exists a unitary operator
$J:\mathcal{H}\longrightarrow\mathcal{H}'$
such that
\[
JT_j=T_j'J,\quad
JS_k=S_k'J,
\]
for $1\leq j\leq n+1$ and $1\leq k\leq n$.
Let
\(
P=T_{n+1},P'=T_{n+1}'.
\)
Then $J$ induces a unitary operator
\(
J_D:\mathcal{D}_P\longrightarrow\mathcal{D}_{P'}
\)
such that
\[
J_DF_j=F_j'J_D,
\quad
J_DE_j=E_j'J_D,
\quad 1\leq j\leq n.
\]
An analogous assertion holds for the fundamental
operators of the adjoint tuples.
\end{prop}

\begin{proof}
Since $JP=P'J$ and $J$ is unitary, we have
\(
JP^*=P'^*J.
\)
Consequently,
\(
J(I-P^*P)=(I-P'^*P')J.
\)
By the continuous functional calculus for positive
operators,
\(
JD_P=D_{P'}J.
\)
It follows that
\[
J(\operatorname{Ran}D_P)
=
\operatorname{Ran}D_{P'}.
\]
Taking closures, we obtain
\(
J(\mathcal{D}_P)=\mathcal{D}_{P'}.
\)
Hence
\[
J_D=J|_{\mathcal{D}_P}
\]
is a unitary operator from $\mathcal{D}_P$ onto
$\mathcal{D}_{P'}$.
By the fundamental equations,
\[
T_j-S_{n+1-j}^*P=D_PF_jD_P.
\]
Conjugating this identity by $J$, we obtain
\[
\begin{aligned}
T_j'-S_{n+1-j}'{}^*P'
&=
J(T_j-S_{n+1-j}^*P)J^*\\
&=
JD_PF_jD_PJ^*\\
&=
D_{P'}(J_DF_jJ_D^*)D_{P'}.
\end{aligned}
\]
By the uniqueness of the fundamental operators
of $\mathbf{T}'$, we conclude that
\(
F_j'=J_DF_jJ_D^*.
\)
Equivalently,
\(
J_DF_j=F_j'J_D.
\)
Applying the same argument to
\[
S_j-T_{n+1-j}^*P=D_PE_jD_P
\]
gives
\(
J_DE_j=E_j'J_D.
\)
The assertion concerning the adjoint fundamental
operators follows by applying the preceding argument
to $\mathbf{T}^*$ and $\mathbf{T}'{}^*$.
\end{proof}
In addition to unitary equivalence, orthogonal direct
sums constitute a natural operation on the class of
$\Gamma_{1,n}$-contractions.
The following proposition shows that the formation
of fundamental operators is compatible with this
operation. In particular, the fundamental operators
of a direct sum can be recovered directly from the
fundamental operators of its summands.
\begin{prop}\label{fundamental-direct-sum}
Let $\mathbf{T}^{(1)}$ and $\mathbf{T}^{(2)}$
be $\Gamma_{1,n}$-contractions on Hilbert spaces
$\mathcal{H}_1$ and $\mathcal{H}_2$, respectively,
with distinguished components $P_1$ and $P_2$.
Let
\(
\mathbf{T}
=
\mathbf{T}^{(1)}\oplus\mathbf{T}^{(2)}
\)
and let $P=P_1\oplus P_2$.
Then $\mathbf{T}$ is a $\Gamma_{1,n}$-contraction,
\[
\mathcal{D}_P
=
\mathcal{D}_{P_1}\oplus\mathcal{D}_{P_2},
\]
and its fundamental operators are given by
\[
F_j=F_j^{(1)}\oplus F_j^{(2)},
\quad
E_j=E_j^{(1)}\oplus E_j^{(2)},
\quad 1\leq j\leq n.
\]
The analogous assertion holds for the adjoint
fundamental operators.
\end{prop}
\begin{proof}
For every polynomial $p$, we have
\(
p(\mathbf{T})
=
p(\mathbf{T}^{(1)})
\oplus
p(\mathbf{T}^{(2)}).
\)
Consequently,
\[
\begin{aligned}
\|p(\mathbf{T})\|
&=
\max\left\{
\|p(\mathbf{T}^{(1)})\|,
\|p(\mathbf{T}^{(2)})\|
\right\}\\
&\leq
\|p\|_{\infty,\Gamma_{1,n}}.
\end{aligned}
\]
Hence $\mathbf{T}$ is a $\Gamma_{1,n}$-contraction.
Since
\[
I-P^*P
=
(I-P_1^*P_1)\oplus(I-P_2^*P_2),
\]
we obtain
\(
D_P=D_{P_1}\oplus D_{P_2}.
\)
Thus
\(
\mathcal{D}_P
=
\mathcal{D}_{P_1}\oplus\mathcal{D}_{P_2}.
\)
For each $j$, the fundamental equations for the
two summands yield
\[
\begin{aligned}
T_j-S_{n+1-j}^*P
&=
\left(
T_j^{(1)}
-S_{n+1-j}^{(1)*}P_1
\right)\\
&\qquad\oplus
\left(
T_j^{(2)}
-S_{n+1-j}^{(2)*}P_2
\right)\\
&=
D_{P_1}F_j^{(1)}D_{P_1}
\oplus
D_{P_2}F_j^{(2)}D_{P_2}\\
&=
D_P(F_j^{(1)}\oplus F_j^{(2)})D_P.
\end{aligned}
\]
By uniqueness,
\(
F_j=F_j^{(1)}\oplus F_j^{(2)}.
\)
Similarly,
\(
E_j=E_j^{(1)}\oplus E_j^{(2)}.
\)
Applying the same argument to the adjoint tuples
completes the proof.
\end{proof}
The weighted torus action on $\Gamma_{1,n}$ induces
a natural action on the class of
$\Gamma_{1,n}$-contractions.
Since the fundamental equations are derived from
the reflection identities of the distinguished
boundary, one expects the fundamental operators
to transform covariantly under this action.
The following proposition establishes the precise
transformation laws. In particular, unimodular
weighted rotations preserve the numerical radii
and operator norms of the fundamental operators.
\begin{prop}\label{fundamental-weighted-covariance}
Let $\mathbf{T}$ be a $\Gamma_{1,n}$-contraction
with fundamental operators
\(
F_1,\ldots,F_n,E_1,\ldots,E_n.
\)
For $\alpha,\beta\in\mathbb{T}$, let
\(
\widetilde{\mathbf{T}}
=
d_{\alpha,\beta}(\mathbf{T}),
\)
that is,
\[
\widetilde T_j
=
\alpha\beta^{j-1}T_j,
\quad 1\leq j\leq n+1,
\quad \text{
and}
\quad
\widetilde S_j
=
\beta^jS_j,
\quad 1\leq j\leq n.
\]
Then $\widetilde{\mathbf{T}}$ is a
$\Gamma_{1,n}$-contraction and
\(
\mathcal{D}_{\widetilde P}=\mathcal{D}_P,
\)
where
\(
\widetilde P=\alpha\beta^nP.
\)
Moreover, its fundamental operators are given by
\[
\widetilde F_j
=
\alpha\beta^{j-1}F_j,
\quad
\widetilde E_j
=
\beta^jE_j,
\quad 1\leq j\leq n.
\]
The fundamental operators of its adjoint tuple
satisfy
\[
\widetilde{\widehat F}_j
=
\overline{\alpha}\,
\overline{\beta}^{\,j-1}\widehat F_j,
\quad
\widetilde{\widehat E}_j
=
\overline{\beta}^{\,j}\widehat E_j.
\]
\end{prop}

\begin{proof}
By the invariance of $\Gamma_{1,n}$ under weighted
rotations, $\widetilde{\mathbf{T}}$ is a
$\Gamma_{1,n}$-contraction.
Since $\alpha,\beta\in\mathbb{T}$, we have
\(
\widetilde P^*\widetilde P=P^*P.
\)
Consequently,
\(
D_{\widetilde P}=D_P,
\mathcal{D}_{\widetilde P}=\mathcal{D}_P.
\)
For every $1\leq j\leq n$, we obtain
\[
\begin{aligned}
\widetilde T_j
-\widetilde S_{n+1-j}^*\widetilde P
&=
\alpha\beta^{j-1}T_j
-
\overline{\beta}^{\,n+1-j}
S_{n+1-j}^*\alpha\beta^nP\\
&=
\alpha\beta^{j-1}
(T_j-S_{n+1-j}^*P)\\
&=
D_P(\alpha\beta^{j-1}F_j)D_P.
\end{aligned}
\]
Since $D_{\widetilde P}=D_P$, uniqueness of the
fundamental operators yields
\(
\widetilde F_j
=
\alpha\beta^{j-1}F_j.
\)
Similarly,
\[
\begin{aligned}
\widetilde S_j
-\widetilde T_{n+1-j}^*\widetilde P
&=
\beta^jS_j
-
\overline{\alpha}\,
\overline{\beta}^{\,n-j}
T_{n+1-j}^*\alpha\beta^nP\\
&=
\beta^j(S_j-T_{n+1-j}^*P)\\
&=
D_P(\beta^jE_j)D_P.
\end{aligned}
\]
Therefore,
\(
\widetilde E_j=\beta^jE_j.
\)
Finally, observe that
\(
\widetilde{\mathbf{T}}^*
=
d_{\overline{\alpha},\overline{\beta}}
(\mathbf{T}^*).
\)
Applying the preceding transformation formulas
to the adjoint tuple gives
\[
\widetilde{\widehat F}_j
=
\overline{\alpha}\,
\overline{\beta}^{\,j-1}\widehat F_j
\quad\text{
and}
\quad
\widetilde{\widehat E}_j
=
\overline{\beta}^{\,j}\widehat E_j.
\]
This completes the proof.
\end{proof}
The canonical decomposition theorem and the
compatibility of fundamental operators with orthogonal
direct sums show that the fundamental operator tuple
of a $\Gamma_{1,n}$-contraction is entirely determined
by its completely non-unitary summand.
Indeed, the unitary summand has zero defect space
and therefore contributes no nontrivial fundamental
operators.
This observation is particularly useful in dilation
theory, where the unitary summand may be treated
separately and the fundamental operator tuple may
be regarded as an invariant of the completely
non-unitary part.

\begin{cor}\label{fundamental-canonical-part}
Let $\mathbf{T}$ be a $\Gamma_{1,n}$-contraction
with canonical decomposition
\(
\mathbf{T}=\mathbf{T}_u\oplus\mathbf{T}_c.
\)
Write
\(
P=U\oplus C,
\)
where $U$ is unitary and $C$ is completely
non-unitary.
Then, under the natural identifications
\[
\mathcal{D}_P\simeq\mathcal{D}_C,
\qquad
\mathcal{D}_{P^*}\simeq\mathcal{D}_{C^*},
\]
the fundamental operators of $\mathbf{T}$ coincide
with those of $\mathbf{T}_c$.
Similarly, the fundamental operators of
$\mathbf{T}^*$ coincide with those of
$\mathbf{T}_c^*$.
\end{cor}

\begin{proof}
Since $U$ is unitary,
\(
D_U=D_{U^*}=0.
\)
Consequently,
\[
D_P=0\oplus D_C,
\quad
D_{P^*}=0\oplus D_{C^*}.
\]
Hence
\[
\mathcal{D}_P
=
\{0\}\oplus\mathcal{D}_C
\simeq\mathcal{D}_C
\quad\text{
and}
\quad
\mathcal{D}_{P^*}
=
\{0\}\oplus\mathcal{D}_{C^*}
\simeq\mathcal{D}_{C^*}.
\]
By Proposition \ref{fundamental-direct-sum},
the fundamental operators of $\mathbf{T}$ are the
orthogonal direct sums of the fundamental operators
of $\mathbf{T}_u$ and $\mathbf{T}_c$.
Since the defect space of the distinguished component
of $\mathbf{T}_u$ is trivial, its fundamental
operators are zero operators on the zero-dimensional
space. Therefore, under the natural identification
of $\mathcal{D}_P$ with $\mathcal{D}_C$, the
fundamental operators of $\mathbf{T}$ coincide with
those of $\mathbf{T}_c$.
The assertion for the adjoint fundamental operators
follows by applying the same argument to the
adjoint decomposition.
\end{proof}
The results of this section establish the fundamental
operator theory of $\Gamma_{1,n}$-contractions and
provide a canonical reduction of arbitrary
$\Gamma_{1,n}$-contractions to their unitary and
completely non-unitary summands.
In the subsequent sections, we shall use the
fundamental operators, particularly those associated
with the adjoint tuple, to investigate the structure
of $\Gamma_{1,n}$-isometries, construct operator-valued
functional models and obtain sufficient conditions
for the existence of $\Gamma_{1,n}$-isometric
dilations.

\section{Characterization of $\Gamma_{1,n}$-unitary}
	The boundary identities become operator identities under the joint spectral calculus. These identities are the starting point of the subsequent structural analysis. It is useful to distinguish the algebraic reflection relations from the spectral restriction on the denominator tuple. The former enforce normality when the distinguished coordinate is unitary, whereas the latter places the joint spectrum in the appropriate compact boundary. The next characterization combines these two requirements and provides a criterion that can be applied without first constructing a joint spectral measure.
	The distinguished-boundary characterization of $G_{1,n}$
provides a natural framework for studying the operator tuples
whose joint spectra are supported on $bG_{1,n}$. In particular,
the reflection identities satisfied by the coordinate functions
on $bG_{1,n}$ suggest that the unitarity of the last numerator
coordinate, together with appropriate spectral restrictions
on the denominator coordinates, should determine the entire
operator tuple. The following theorem establishes several equivalent
characterizations of a $\Gamma_{1,n}$-unitary. An important
feature of the theorem is that the normality of the individual
components need not be assumed a priori. Indeed, it follows
from the commutativity of the tuple, the unitarity of its
distinguished component and the operator identities induced
by the distinguished-boundary relations.
Furthermore, the theorem shows that a $\Gamma_{1,n}$-contraction
whose distinguished component is unitary is necessarily a
$\Gamma_{1,n}$-unitary. This observation will play a fundamental
role in establishing the canonical decomposition and the
Wold-type decomposition of operator tuples associated with
$\Gamma_{1,n}$.

\begin{thm}\label{Main Unitary Thm}
Let
\(
\mathbf{U}=(U_1,\ldots,U_{n+1},\tilde{U}_1,\ldots,\tilde{U}_n)
\)
be a commuting $(2n+1)$-tuple of bounded operators on a
Hilbert space $\mathcal{H}$. Then the following statements
are equivalent:
\begin{enumerate}
    \item $\mathbf{U}$ is a $\Gamma_{1,n}$-unitary.

    \item $U_{n+1}$ is unitary, $(\tilde{U}_1,\ldots,\tilde{U}_n)$ is a
    $\Gamma_n$-contraction, and
    \[
    U_i=\tilde{U}_{n+1-i}^{*}U_{n+1},\quad
    \tilde{U}_i=U_{n+1-i}^{*}U_{n+1},
    \quad 1\leq i\leq n.
    \]

    \item $\mathbf{U}$ is a $\Gamma_{1,n}$-contraction
    and $U_{n+1}$ is unitary.

    \item $(\tilde{U}_1,\ldots,\tilde{U}_n)$  is a commuting normal
    $\Gamma_n$-contraction, $U_{n+1}$ is unitary, and
    \[
    U_i=\tilde{U}_{n+1-i}^{*}U_{n+1},
    \quad 1\leq i\leq n.
    \]
\end{enumerate}
\end{thm}

\begin{proof}
Throughout the proof, we write $U=U_{n+1}$ and
\(
K=bG_{1,n}.
\)
Recall that the distinguished boundary of $G_{1,n}$ admits
the following characterization:
\[
K=
\left\{
(\mathbf{x},\mathbf{y})\in\mathbb{C}^{2n+1}:
\begin{array}{l}
\mathbf{y}\in\Gamma_n,\quad |x_{n+1}|=1,\\
x_i=x_{n+1}\overline{y_{n+1-i}},
\quad 1\leq i\leq n
\end{array}
\right\}.
\]
Equivalently, every point $(\mathbf{x},\mathbf{y})\in K$
satisfies
\begin{equation}\label{unitary-boundary-relations}
x_i=x_{n+1}\overline{y_{n+1-i}},
\qquad
y_i=x_{n+1}\overline{x_{n+1-i}},
\quad 1\leq i\leq n.
\end{equation}

\medskip
\noindent
$(1)\Rightarrow(2)$:
Suppose that $\mathbf{U}$ is a $\Gamma_{1,n}$-unitary.
By definition, $\mathbf{U}$ is a commuting tuple of normal
operators and its Taylor joint spectrum satisfies
\(
\sigma_{\mathbf{U}}(\mathbf{U})\subseteq K.
\)
Let
\[
\mathcal{A}
=C^*(I,U_1,\ldots,U_{n+1},\tilde{U}_1,\ldots,\tilde{U}_n).
\]
Since the components of $\mathbf{U}$ are commuting normal
operators, Fuglede's theorem implies that they commute
with one another's adjoints. Consequently, $\mathcal{A}$
is a unital commutative $C^*$-algebra.
By the continuous joint functional calculus, there exists
an isometric $*$-isomorphism
\[
\mathcal{G}:\mathcal{A}
\longrightarrow C(\sigma_T(\mathbf{U}))
\]
such that
\[
\mathcal{G}(I)=1,\qquad
\mathcal{G}(U_i)=x_i,\qquad
\mathcal{G}(\tilde{U}_j)=y_j.
\]
Since $\sigma_{\mathbf{U}}(\mathbf{U})\subseteq K$, we have
\(
|x_{n+1}|^2=1
\)
on $\sigma_{\mathbf{U}}(\mathbf{U})$. Therefore,
\[
\mathcal{G}(U^*U)
=\overline{x_{n+1}}x_{n+1}
=1
\]
and, similarly,
\(
\mathcal{G}(UU^*)=1.
\)
The injectivity of $\mathcal{G}$ now yields
\(
U^*U=UU^*=I.
\)
Hence $U$ is unitary.
Furthermore, by \eqref{unitary-boundary-relations},
\[
\mathcal{G}(U_i)
=x_i
=\overline{y_{n+1-i}}x_{n+1}
=\mathcal{G}(\tilde{U}_{n+1-i}^*U),
\]
and
\[
\mathcal{G}(\tilde{U}_i)
=y_i
=\overline{x_{n+1-i}}x_{n+1}
=\mathcal{G}(U_{n+1-i}^*U).
\]
It follows that
\begin{equation}\label{unitary-operator-reflection}
U_i=\tilde{U}_{n+1-i}^*U,\qquad
\tilde{U}_i=U_{n+1-i}^*U,
\quad 1\leq i\leq n.
\end{equation}
It remains to prove that $(\tilde{U}_1,\ldots,\tilde{U}_n)$  is a
$\Gamma_n$-contraction. Consider the coordinate projection
\[
\pi:\mathbb{C}^{2n+1}\longrightarrow\mathbb{C}^n,
\qquad
\pi(\mathbf{x},\mathbf{y})=\mathbf{y}.
\]
By the spectral mapping theorem for the Taylor joint
spectrum,
\[
\sigma_{\mathbf{U}}(\tilde{U}_1,\ldots,\tilde{U}_n )
=\pi(\sigma_{\mathbf{U}}(\mathbf{U}))
\subseteq\pi(K)
\subseteq\Gamma_n.
\]
Since $(\tilde{U}_1,\ldots,\tilde{U}_n)$  is a commuting normal tuple,
the continuous joint functional calculus gives
\[
\|q(\tilde{U}_1,\ldots,\tilde{U}_n) \|
=
\max_{\mathbf{y}\in\sigma_{\mathbf{U}}(\tilde{U}_1,\ldots,\tilde{U}_n) }
|q(\mathbf{y})|
\leq
\max_{\mathbf{y}\in\Gamma_n}|q(\mathbf{y})|
\]
for every polynomial $q\in\mathbb{C}[z_1,\ldots,z_n]$.
Thus $(\tilde{U}_1,\ldots,\tilde{U}_n)$  is a $\Gamma_n$-contraction.
This proves $(2)$.

\medskip
\noindent
$(2)\Rightarrow(4)$:
Suppose that $(2)$ holds. We first establish the normality
of the operators $T_i$ and $S_i$, $1\leq i\leq n$.
Fix $i\in\{1,\ldots,n\}$. By hypothesis,
\[
U_i=\tilde{U}_{n+1-i}^*U,\quad
\tilde{U}_{n+1-i}=U_i^*U.
\]
Since the components of $\mathbf{T}$ commute, we have
\[
U_i\tilde{U}_{n+1-i}=\tilde{U}_{n+1-i}U_i.
\]
Substituting the second of the above identities, we obtain
\[
U_iU_i^*U=U_i^*UU_i.
\]
As $UU_i=U_iU$, this yields
\[
U_iU_i^*U=U_i^*U_iU.
\]
Multiplying on the right by $U^*$ and using $UU^*=I$,
we conclude that
\[
U_iU_i^*=U_i^*U_i.
\]
Hence $U_i$ is normal.
Similarly, using
\(
U_{n+1-i}=\tilde{U}_i^*U
\)
and the commutativity of $\tilde{U}_i$ and $U_{n+1-i}$, we obtain
\[
\tilde{U}_i\tilde{U}_i^*U
=\tilde{U}_iU_{n+1-i}
=U_{n+1-i}\tilde{U}_i
=\tilde{U}_i^*U\tilde{U}_i
=\tilde{U}_i^*\tilde{U}_iU.
\]
Multiplication on the right by $U^*$ gives
\(
\tilde{U}_i\tilde{U}_i^*=\tilde{U}_i^*\tilde{U}_i.
\)
Therefore, each $S_i$ is normal.
Consequently, $(\tilde{U}_1,\ldots,\tilde{U}_n)$ is a commuting normal
$\Gamma_n$-contraction. Together with the unitarity of $U$
and the identities
\[
U_i=\tilde{U}_{n+1-i}^*U,\quad 1\leq i\leq n,
\]
this establishes $(4)$.

\medskip
\noindent
$(4)\Rightarrow(1)$:
Suppose that $(4)$ holds. Since $U$ is unitary and
$(S_1,\ldots,S_n)$ is a commuting normal tuple, the
commutativity of $\mathbf{T}$ and Fuglede's theorem imply
that the operators
\[
U,\tilde{U}_1,\ldots,\tilde{U}_n,U^*,\tilde{U}_1^*,\ldots,\tilde{U}_n^*
\]
commute pairwise.
In particular, for every $1\leq i\leq n$, we have
\(
U_i=\tilde{U}_{n+1-i}^*U.
\)
Thus
\[
U_iU_i^*
=\tilde{U}_{n+1-i}^*UU^*\tilde{U}_{n+1-i}
=\tilde{U}_{n+1-i}^*\tilde{U}_{n+1-i},
\]
whereas
\[
\begin{aligned}
U_i^*U_i
&=U^*\tilde{U}_{n+1-i}\tilde{U}_{n+1-i}^*U\\
&=\tilde{U}_{n+1-i}\tilde{U}_{n+1-i}^*\\
&=\tilde{U}_{n+1-i}^*\tilde{U}_{n+1-i}.
\end{aligned}
\]
Hence every $U_i$ is normal. It follows that
$\mathbf{U}$ is a commuting normal tuple.
Consider the unital commutative $C^*$-algebra
\[
\mathcal{B}
=C^*(I,U,\tilde{U}_1,\ldots,\tilde{U}_n).
\]
Since $U_i=\tilde{U}_{n+1-i}^*U$, we have
\[
\mathcal{B}
=C^*(I,U_1,\ldots,U_{n+1},\tilde{U}_1,\ldots,\tilde{U}_n).
\]
Let $\chi$ be a character of $\mathcal{B}$ and set
\[
x_i=\chi(U_i),\qquad
y_j=\chi(\tilde{U}_j),\qquad
\eta=\chi(U).
\]
As $\chi$ is a unital $*$-homomorphism and $U$ is unitary,
\[
|\eta|^2
=\chi(U^*U)
=\chi(I)
=1.
\]
Moreover,
\[
x_i
=\chi(\tilde{U}_{n+1-i}^*U)
=\overline{y_{n+1-i}}\eta,
\quad 1\leq i\leq n.
\]
Since $(\tilde{U}_1,\ldots,\tilde{U}_n)$ is a $\Gamma_n$-contraction,
its Taylor joint spectrum is contained in $\Gamma_n$.
Consequently,
\(
(y_1,\ldots,y_n)\in\Gamma_n.
\)
The distinguished-boundary characterization now implies
that
\(
(x_1,\ldots,x_n,\eta,y_1,\ldots,y_n)\in K.
\)
Since the Taylor joint spectrum of a commuting normal
tuple coincides with its joint spectrum obtained from
the characters of the generated unital $C^*$-algebra,
we conclude that
\(
\sigma_U(\mathbf{U})\subseteq K.
\)
Therefore, $\mathbf{U}$ is a $\Gamma_{1,n}$-unitary.

\medskip
\noindent
$(1)\Rightarrow(3)$:
Suppose that $\mathbf{U}$ is a $\Gamma_{1,n}$-unitary.
By the implication $(1)\Rightarrow(2)$, the operator
$U=U_{n+1}$ is unitary.
Since $\mathbf{T}$ is a commuting normal tuple,
the continuous joint functional calculus gives
\[
\begin{aligned}
\|p(\mathbf{U})\|
&=
\max_{\boldsymbol{\zeta}\in\sigma_U(\mathbf{U})}
|p(\boldsymbol{\zeta})|\\
&\leq
\max_{\boldsymbol{\zeta}\in K}
|p(\boldsymbol{\zeta})|\\
&\leq
\max_{\boldsymbol{\zeta}\in\Gamma_{1,n}}
|p(\boldsymbol{\zeta})|
\end{aligned}
\]
for every polynomial
$p\in\mathbb{C}[z_1,\ldots,z_{2n+1}]$.
Together with the spectral inclusion
\[
\sigma_U(\mathbf{U})\subseteq K\subseteq\Gamma_{1,n},
\]
this shows that $\mathbf{U}$ is a
$\Gamma_{1,n}$-contraction.

\medskip
\noindent
$(3)\Rightarrow(2)$:
Suppose that $\mathbf{U}$ is a $\Gamma_{1,n}$-contraction
and that $U=U_{n+1}$ is unitary.
We first observe that $(\tilde{U}_1,\ldots,\tilde{U}_n)$ is a
$\Gamma_n$-contraction. Indeed, the coordinate projection
\[
\pi(\mathbf{x},\mathbf{y})=\mathbf{y}
\]
maps $\Gamma_{1,n}$ into $\Gamma_n$. Therefore,
\[
\sigma_{(\tilde{U}_1,\ldots,\tilde{U}_n)}(\tilde{U}_1,\ldots,\tilde{U}_n)
=\pi(\sigma_T(\mathbf{U}))
\subseteq\Gamma_n.
\]
Moreover, for every polynomial
$q\in\mathbb{C}[z_1,\ldots,z_n]$,
\[
\begin{aligned}
\|q(\tilde{U}_1,\ldots,\tilde{U}_n)\|
&\leq
\max_{(\mathbf{x},\mathbf{y})\in\Gamma_{1,n}}
|q(\mathbf{y})|\\
&\leq
\max_{\mathbf{y}\in\Gamma_n}|q(\mathbf{y})|.
\end{aligned}
\]
Hence $(\tilde{U}_1,\ldots,\tilde{U}_n)$ is a $\Gamma_n$-contraction.
We next establish the operator reflection identities.
Let $P(K)$ denote the uniform closure in $C(K)$ of the
restrictions to $K$ of polynomials in the coordinate
functions.
Since $K$ is the distinguished boundary of $G_{1,n}$,
we have
\[
\|p\|_{\infty,\Gamma_{1,n}}
=\|p\|_{\infty,K}
\]
for every polynomial $p$. The spectral-set inequality
therefore implies that the polynomial functional calculus
extends uniquely to a unital contractive homomorphism
\[
\rho:P(K)\longrightarrow\mathcal{B}(\mathcal{H}),
\qquad
\rho(p)=p(\mathbf{T}).
\]
Fix a unit vector $h\in\mathcal{H}$ and define
\[
\varphi_h(f)=\langle\rho(f)h,h\rangle,
\qquad f\in P(K).
\]
Here the inner product is taken to be linear in its
first variable.
Since $\rho$ is unital and contractive,
\[
\|\varphi_h\|=\varphi_h(1)=1.
\]
By the Hahn--Banach theorem, $\varphi_h$ admits a
norm-preserving extension to $C(K)$. Every unital
norm-one linear functional on a unital $C^*$-algebra
is positive. Consequently, by the Riesz representation
theorem, there exists a probability measure $\mu_h$
on $K$ such that
\begin{equation}\label{unitary-representing-measure}
\langle\rho(f)h,h\rangle
=\int_K f\,d\mu_h,
\qquad f\in P(K).
\end{equation}
Let $t=x_{n+1}|_K$. Since $|t|=1$ on $K$ and $U$ is
unitary, we shall show that the homomorphism $\rho$
extends contractively to the algebra generated by
$P(K)$ and $\overline{t}$.
Set
\[
\mathcal{L}
=\bigcup_{m\geq0}\overline{t}^{\,m}P(K).
\]
The sets in this union are increasing, since
\[
\overline{t}^{\,m}f
=\overline{t}^{\,m+1}(tf),
\qquad f\in P(K).
\]
Define
\[
\widetilde{\rho}(\overline{t}^{\,m}f)
=U^{*m}\rho(f),
\qquad f\in P(K),\quad m\geq0.
\]
To see that this definition is independent of the
representation, suppose that
\[
\overline{t}^{\,m}f
=\overline{t}^{\,k}g
\]
on $K$, where $k\geq m$. Multiplication by $t^k$ gives
\[
t^{k-m}f=g.
\]
Since $\rho$ is a homomorphism and $\rho(t)=U$,
\[
\rho(g)=U^{k-m}\rho(f).
\]
Thus
\[
U^{*k}\rho(g)=U^{*m}\rho(f),
\]
as required.
Furthermore, the unitarity of $U$ gives
\[
\begin{aligned}
\|\widetilde{\rho}(\overline{t}^{\,m}f)\|
&=\|U^{*m}\rho(f)\|\\
&=\|\rho(f)\|\\
&\leq\|f\|_{\infty,K}\\
&=\|\overline{t}^{\,m}f\|_{\infty,K}.
\end{aligned}
\]
It follows that $\widetilde{\rho}$ is a unital
contractive homomorphism on $\mathcal{L}$.
By the boundary reflection identities,
\[
\overline{y_i}
=\overline{t}\,x_{n+1-i},
\quad
\overline{x_i}
=\overline{t}\,y_{n+1-i},
\quad 1\leq i\leq n,
\]
and $\overline{t}\in\mathcal{L}$. Hence $\mathcal{L}$
contains all the coordinate functions and their complex
conjugates.
The Stone--Weierstrass theorem therefore implies that
\(
\overline{\mathcal{L}}^{\|\cdot\|_{\infty,K}}=C(K).
\)
Consequently, $\widetilde{\rho}$ extends uniquely to a
unital contractive homomorphism
\(
\widehat{\rho}:C(K)\longrightarrow
\mathcal{B}(\mathcal{H}).
\)
A unital contractive homomorphism between $C^*$-algebras
is necessarily a $*$-homomorphism. For completeness,
if $a\in C(K)$ is real-valued, then
\[
\|\exp(is\widehat{\rho}(a))\|
=\|\widehat{\rho}(\exp(isa))\|
\leq1,\qquad s\in\mathbb{R}.
\]
Applying the same inequality with $-s$ shows that
$\exp(is\widehat{\rho}(a))$ is unitary for every
$s\in\mathbb{R}$. Differentiating the identity
\[
\exp(is\widehat{\rho}(a))^*
\exp(is\widehat{\rho}(a))=I
\]
at $s=0$, we obtain
\(
\widehat{\rho}(a)^*=\widehat{\rho}(a).
\)
By decomposing an arbitrary function into its real
and imaginary parts, we conclude that
\[
\widehat{\rho}(\overline{f})
=\widehat{\rho}(f)^*,
\quad f\in C(K).
\]
Applying $\widehat{\rho}$ to the boundary identities
\[
x_i=\overline{y_{n+1-i}}t,\quad
y_i=\overline{x_{n+1-i}}t,
\]
we obtain
\[
\begin{aligned}
U_i
&=\widehat{\rho}(x_i)\\
&=\widehat{\rho}(\overline{y_{n+1-i}})
  \widehat{\rho}(t)\\
&=\tilde{U}_{n+1-i}^*U,
\end{aligned}
\]
and similarly,
\(
\tilde{U}_i=U_{n+1-i}^*U,
1\leq i\leq n.
\)
Thus $(2)$ holds.
Combining the implications
\[
(1)\Rightarrow(2)\Rightarrow(4)\Rightarrow(1)\quad \text{
and}\quad
(1)\Rightarrow(3)\Rightarrow(2),
\]
we conclude that all four statements are equivalent.
\end{proof}
One of the fundamental problems in multivariable operator
theory is to determine whether the spectral-set property
of a commuting tuple of operators implies the existence
of a commuting normal dilation whose joint spectrum is
contained in a prescribed boundary of the underlying
domain. This problem, commonly referred to as the rational
dilation problem, establishes a natural connection between
the function theory of the domain and the operator-theoretic
structure of the associated tuples. The following theorem  provides the fundamental link between the complete
spectral-set property and the existence of a
$\Gamma_{1,n}$-unitary dilation, and will subsequently
be used in our investigation of the rational dilation
problem on $\Gamma_{1,n}$.	
\begin{thm}\label{arv}
Let
\(
\mathbf{T}
=(T_1,\ldots,T_{n+1},S_1,\ldots,S_n)
\)
be a $\Gamma_{1,n}$-contraction on a Hilbert space
$\mathcal{H}$. Then the following statements are equivalent:
\begin{enumerate}
    \item $\Gamma_{1,n}$ is a complete spectral set
    for $\mathbf{T}$.

    \item The rational functional calculus
    \[
    \rho_{\mathbf{T}}:
    R(\Gamma_{1,n})\longrightarrow\mathcal{B}(\mathcal{H}),
    \qquad
    \rho_{\mathbf{T}}(f)=f(\mathbf{T}),
    \]
    is completely contractive.

    \item There exist a Hilbert space $\mathcal{K}$
    containing $\mathcal{H}$ as a closed subspace and
    a $\Gamma_{1,n}$-unitary
    \[
    \mathbf{U}
    =(U_1,\ldots,U_{n+1},\tilde{U}_1,\ldots,\tilde{U}_n)
    \]
    on $\mathcal{K}$ such that
    \begin{equation}\label{rational-dilation-identity}
    f(\mathbf{T})
    =
    P_{\mathcal{H}}f(\mathbf{U})|_{\mathcal{H}}
    \end{equation}
    for every rational function $f$ having no poles
    on $\Gamma_{1,n}$.
\end{enumerate}
\end{thm}

\begin{proof}
The equivalence of $(1)$ and $(2)$ follows directly
from the definition of a complete spectral set.
Indeed, the assertion that $\Gamma_{1,n}$ is a complete
spectral set for $\mathbf{T}$ means precisely that
\[
\|[f_{ij}(\mathbf{T})]\|
\leq
\sup_{\boldsymbol{\zeta}\in\Gamma_{1,n}}
\|[f_{ij}(\boldsymbol{\zeta})]\|
\]
for every positive integer $m$ and every $m\times m$
matrix $[f_{ij}]$ of rational functions having no poles
on $\Gamma_{1,n}$.
Since rational functions without poles on $\Gamma_{1,n}$
are uniformly dense in $R(\Gamma_{1,n})$, the preceding
inequality extends by continuity to every element of
$M_m(R(\Gamma_{1,n}))$. Thus
\(
\|\rho_{\mathbf{T}}^{(m)}\|\leq 1
\)
for every $m\geq 1$, which is equivalent to the complete
contractivity of $\rho_{\mathbf{T}}$.

\medskip
\noindent
$(2)\Rightarrow(3)$:
Suppose that the rational functional calculus
$\rho_{\mathbf{T}}$ is completely contractive.
We first establish that the Shilov boundary of
$R(\Gamma_{1,n})$ is precisely $bG_{1,n}$.
Let
\[
A(G_{1,n})
=
\{f\in C(\Gamma_{1,n}):
f|_{G_{1,n}}\text{ is holomorphic}\}.
\]
Since every rational function having no poles on
$\Gamma_{1,n}$ belongs to $A(G_{1,n})$, and since
$A(G_{1,n})$ is uniformly closed, we have
\(
R(\Gamma_{1,n})\subseteq A(G_{1,n}).
\)
By the distinguished-boundary characterization,
\[
\max_{\boldsymbol{\zeta}\in\Gamma_{1,n}}
|f(\boldsymbol{\zeta})|
=
\max_{\boldsymbol{\zeta}\in bG_{1,n}}
|f(\boldsymbol{\zeta})|
\]
for every $f\in A(G_{1,n})$. In particular, the same
identity holds for every $f\in R(\Gamma_{1,n})$.
Consequently, $bG_{1,n}$ is a closed boundary for
$R(\Gamma_{1,n})$.

Conversely, fix $\boldsymbol{\xi}\in bG_{1,n}$.
By the polynomial peak-point property, there exists
a polynomial $p_{\boldsymbol{\xi}}$ such that
\[
p_{\boldsymbol{\xi}}(\boldsymbol{\xi})=1\quad \text{
and}\quad
|p_{\boldsymbol{\xi}}(\boldsymbol{\zeta})|<1
\]
for every
$\boldsymbol{\zeta}\in
\Gamma_{1,n}\setminus\{\boldsymbol{\xi}\}$.
Since polynomials belong to $R(\Gamma_{1,n})$,
the point $\boldsymbol{\xi}$ must belong to every
closed boundary for $R(\Gamma_{1,n})$. Otherwise,
if $F$ were a closed boundary not containing
$\boldsymbol{\xi}$, compactness of $F$ would imply
\[
\max_{\boldsymbol{\zeta}\in F}
|p_{\boldsymbol{\xi}}(\boldsymbol{\zeta})|
<1
=
\|p_{\boldsymbol{\xi}}\|_{\infty,\Gamma_{1,n}},
\]
contradicting the boundary property of $F$.
As $\boldsymbol{\xi}$ was arbitrary, we conclude that
\begin{equation}\label{rational-shilov-boundary}
\partial_S R(\Gamma_{1,n})=bG_{1,n},
\end{equation}
where $\partial_S R(\Gamma_{1,n})$ denotes the
Shilov boundary of the uniform algebra
$R(\Gamma_{1,n})$.
Set $K=bG_{1,n}$ and consider the restriction map
\[
\iota:R(\Gamma_{1,n})\longrightarrow C(K),
\quad
\iota(f)=f|_K.
\]
The boundary property implies that $\iota$ is an
isometric unital algebra homomorphism.
In fact, $\iota$ is completely isometric. To see this,
let $F=[f_{ij}]\in M_m(R(\Gamma_{1,n}))$. For any
unit vectors $u,v\in\mathbb{C}^m$, the scalar-valued
function
\[
\boldsymbol{\zeta}\longmapsto
\langle F(\boldsymbol{\zeta})u,v\rangle
\]
belongs to $R(\Gamma_{1,n})$. Hence
\[
\begin{aligned}
\|F\|_{\infty,\Gamma_{1,n}}
&=
\sup_{\boldsymbol{\zeta}\in\Gamma_{1,n}}
\sup_{\|u\|=\|v\|=1}
|\langle F(\boldsymbol{\zeta})u,v\rangle|\\
&=
\sup_{\|u\|=\|v\|=1}
\sup_{\boldsymbol{\zeta}\in K}
|\langle F(\boldsymbol{\zeta})u,v\rangle|\\
&=
\sup_{\boldsymbol{\zeta}\in K}
\|F(\boldsymbol{\zeta})\|\\
&=
\|\iota^{(m)}(F)\|_{M_m(C(K))}.
\end{aligned}
\]
Thus the restriction map preserves the matrix norms
at every level.
Let
\[
\mathcal{A}=\iota(R(\Gamma_{1,n}))\subseteq C(K).
\]
The map
\[
\widetilde{\rho}_{\mathbf{T}}:
\mathcal{A}\longrightarrow\mathcal{B}(\mathcal{H}),
\qquad
\widetilde{\rho}_{\mathbf{T}}(f|_K)
=\rho_{\mathbf{T}}(f),
\]
is therefore a well-defined unital completely
contractive homomorphism. Moreover, $\mathcal{A}$ contains the constant functions
and separates the points of $K$, since it contains
the restrictions of all coordinate functions.
Consequently, the Stone--Weierstrass theorem gives
\[
C^*(\mathcal{A})=C(K).
\]
By Arveson's extension and dilation theorem
\cite{Arv}, there exist a Hilbert space $\mathcal{K}$
containing $\mathcal{H}$ and a unital
$*$-representation
\(
\pi:C(K)\longrightarrow\mathcal{B}(\mathcal{K})
\)
such that
\begin{equation}\label{arveson-compression}
\widetilde{\rho}_{\mathbf{T}}(g)
=
P_{\mathcal{H}}\pi(g)|_{\mathcal{H}},
\quad g\in\mathcal{A}.
\end{equation}
Equivalently, one may obtain this representation by
first extending $\widetilde{\rho}_{\mathbf{T}}$ to
a unital completely positive map on $C(K)$ and then
applying Stinespring's dilation theorem.
Let
\(
x_1,\ldots,x_{n+1},\)\\\(y_1,\ldots,y_n
\)
denote the coordinate functions restricted to $K$.
Define
\[
U_i=\pi(x_i),\quad 1\leq i\leq n+1,\quad\text{
and}\quad
\tilde{U}_j=\pi(y_j),\quad 1\leq j\leq n.
\]
Since $C(K)$ is a commutative $C^*$-algebra and
$\pi$ is a $*$-representation, the operators
\(
U_1,\ldots,U_{n+1},\) \(\tilde{U}_1,\ldots,\tilde{U}_n
\)
are normal and commute pairwise.
Furthermore, the joint spectral theorem implies that
\[
\sigma_T(U_1,\ldots,U_{n+1},\tilde{U}_1,\ldots,\tilde{U}_n)
\subseteq K=bG_{1,n}.
\]
Indeed, the joint spectrum of these coordinate
operators is contained in the support of the
spectral measure associated with $\pi$, which is
a closed subset of $K$.
Therefore,
\(
\mathbf{U}
=(U_1,\ldots,U_{n+1},\tilde{U}_1,\ldots,\tilde{U}_n)
\)
is a $\Gamma_{1,n}$-unitary.
In particular, the distinguished-boundary identities
yield
\[
U_{n+1}^*U_{n+1}
=\pi(|x_{n+1}|^2)
=I_{\mathcal{K}},
\]
and similarly
\(
U_{n+1}U_{n+1}^*=I_{\mathcal{K}}.
\)
Thus $U_{n+1}$ is unitary. Moreover,
\[
U_i=\tilde{U}_{n+1-i}^*U_{n+1},
\quad
\tilde{U}_i=U_{n+1-i}^*U_{n+1},
\quad 1\leq i\leq n.
\]
These identities are consistent with the
characterization of $\Gamma_{1,n}$-unitaries
established earlier.
For every rational function $f$ having no poles
on $\Gamma_{1,n}$, the compatibility of the
continuous joint functional calculus with $\pi$
gives
\(
\pi(f|_K)=f(\mathbf{U}).
\)
Consequently, by \eqref{arveson-compression},
\[
\begin{aligned}
f(\mathbf{T})
&=\rho_{\mathbf{T}}(f)\\
&=\widetilde{\rho}_{\mathbf{T}}(f|_K)\\
&=P_{\mathcal{H}}\pi(f|_K)|_{\mathcal{H}}\\
&=P_{\mathcal{H}}f(\mathbf{U})|_{\mathcal{H}}.
\end{aligned}
\]
Hence $\mathbf{U}$ is a $\Gamma_{1,n}$-unitary
dilation of $\mathbf{T}$.

\medskip
\noindent
$(3)\Rightarrow(1)$:
Suppose that $\mathbf{T}$ admits a
$\Gamma_{1,n}$-unitary dilation
\(
\mathbf{U}
=(U_1,\ldots,U_{n+1},\tilde{U}_1,\ldots,\tilde{U}_n)
\)
on a Hilbert space $\mathcal{K}\supseteq\mathcal{H}$.
Let $m$ be a positive integer and let
\(
F=[f_{ij}]_{i,j=1}^m
\)
be an $m\times m$ matrix of rational functions
having no poles on $\Gamma_{1,n}$.
Applying the dilation identity to each entry of
$F$, we obtain
\[
F(\mathbf{T})
=
P_{\mathcal{H}^{\oplus m}}
F(\mathbf{U})|_{\mathcal{H}^{\oplus m}}.
\]
Since compression does not increase the operator
norm, it follows that
\[
\|F(\mathbf{T})\|
\leq
\|F(\mathbf{U})\|.
\]
As $\mathbf{U}$ is a commuting normal tuple,
the matrix-valued joint spectral theorem gives
\[
\|F(\mathbf{U})\|
=
\max_{\boldsymbol{\zeta}\in\sigma_T(\mathbf{U})}
\|F(\boldsymbol{\zeta})\|_{M_m(\mathbb{C})}.
\]
Since
\[
\sigma_{\mathbf{U}}(\mathbf{U})
\subseteq bG_{1,n}
\subseteq\Gamma_{1,n},
\]
we obtain
\[
\begin{aligned}
\|F(\mathbf{T})\|
&\leq
\max_{\boldsymbol{\zeta}\in\sigma_T(\mathbf{U})}
\|F(\boldsymbol{\zeta})\|\\
&\leq
\max_{\boldsymbol{\zeta}\in bG_{1,n}}
\|F(\boldsymbol{\zeta})\|\\
&\leq
\max_{\boldsymbol{\zeta}\in\Gamma_{1,n}}
\|F(\boldsymbol{\zeta})\|.
\end{aligned}
\]
Since $m$ and $F$ were arbitrary, $\Gamma_{1,n}$
is a complete spectral set for $\mathbf{T}$.
This completes the proof.
\end{proof}
Theorem \ref{arv} demonstrates that the rational dilation
problem on $\Gamma_{1,n}$ is equivalent to determining
whether every unital contractive representation arising
from the rational functional calculus is necessarily
completely contractive.
In particular, the existence of a $\Gamma_{1,n}$-unitary
dilation cannot be inferred merely from the scalar
spectral-set inequality. Rather, it is necessary to
establish the corresponding inequalities for rational
functions taking values in matrices of arbitrary size.
Consequently, to establish the failure of rational
dilation on $\Gamma_{1,n}$, it suffices to construct
a $\Gamma_{1,n}$-contraction $\mathbf{T}$, a positive
integer $m\geq 2$, and an $m\times m$ matrix-valued
rational function $F$ having no poles on
$\Gamma_{1,n}$ such that
\[
\|F(\mathbf{T})\|
>
\sup_{\boldsymbol{\zeta}\in\Gamma_{1,n}}
\|F(\boldsymbol{\zeta})\|.
\]
The existence of such a matrix-valued rational function
constitutes an obstruction to the existence of a
$\Gamma_{1,n}$-unitary dilation. This observation will be particularly useful in the
subsequent sections, where we investigate the transfer
of obstructions to rational dilation through polynomial
retractions of the coefficient domain.
\subsection{Weighted rotations and radial transformations}
The defining polynomial of $G_{1,n}$ possesses a natural
covariance under independent rotations and contractions
of its two scalar variables. This covariance induces a
family of weighted transformations on the coefficient
space $\mathbb{C}^{2n+1}$.
Unlike the ordinary circular action on a balanced domain,
the transformations arising in the present setting assign
different weights to the individual coefficient variables.
These weights reflect the degrees of the corresponding
monomials in the defining polynomial.
Recall that, for
\(
(\mathbf{x},\mathbf{y})
=(x_1,\ldots,x_{n+1},y_1,\ldots,y_n)
\in\mathbb{C}^{2n+1},
\)
we associate the polynomials
\[
Q_{\mathbf{y}}(w)
=
1+\sum_{j=1}^{n}(-1)^jy_jw^j\quad \text{
and}
\quad
P_{\mathbf{x}}(w)
=
\sum_{j=1}^{n+1}(-1)^{j-1}x_jw^{j-1}.
\]
The defining polynomial is given by
\[
R_{\mathbf{x},\mathbf{y}}(z,w)
=
Q_{\mathbf{y}}(w)-zP_{\mathbf{x}}(w).
\]
For $\alpha,\beta\in\overline{\mathbb{D}}$, define
\(
d_{\alpha,\beta}:
\mathbb{C}^{2n+1}\longrightarrow\mathbb{C}^{2n+1}
\)
by
\begin{equation}\label{weighted-transformation}
\begin{aligned}
d_{\alpha,\beta}(\mathbf{x},\mathbf{y})
=\big(
\alpha x_1,\alpha\beta x_2,\ldots,
\alpha\beta^nx_{n+1},\beta y_1,\beta^2y_2,\ldots,\beta^ny_n
\big).
\end{aligned}
\end{equation}
Here the factor $\beta^0$ is understood to be $1$,
including when $\beta=0$.
The following proposition describes the basic geometric
properties of these transformations. In particular,
it establishes a two-parameter semigroup of holomorphic
self-maps, a natural torus action by automorphisms,
and a weighted radial exhaustion of $G_{1,n}$.
These properties will subsequently be used to study
the associated functional calculi and the stability
of spectral-set inequalities.	
\begin{prop}\label{weighted-rotations}
For $\alpha,\beta\in\overline{\mathbb{D}}$, let
$d_{\alpha,\beta}$ be the transformation defined
in \eqref{weighted-transformation}. Then the following
statements hold:
\begin{enumerate}
    \item For every
    $(\mathbf{x},\mathbf{y})\in\mathbb{C}^{2n+1}$,
    \begin{equation}\label{weighted-covariance}
    R_{d_{\alpha,\beta}(\mathbf{x},\mathbf{y})}(z,w)
    =
    R_{\mathbf{x},\mathbf{y}}(\alpha z,\beta w).
    \end{equation}

    \item The transformations satisfy
    \[
    d_{\alpha,\beta}(\Gamma_{1,n})
    \subseteq\Gamma_{1,n}
    \quad\text{
    and}
    \quad
    d_{\alpha,\beta}(G_{1,n})
    \subseteq G_{1,n}.
    \]

    \item For every
    $\alpha,\beta,\gamma,\delta
    \in\overline{\mathbb{D}}$,
    \(
    d_{\alpha,\beta}\circ d_{\gamma,\delta}
    =
    d_{\alpha\gamma,\beta\delta}.
    \)

    \item If $\alpha,\beta\in\mathbb{T}$, then
    $d_{\alpha,\beta}$ is a biholomorphic automorphism
    of $G_{1,n}$ and
    \(
    d_{\alpha,\beta}(bG_{1,n})=bG_{1,n}.
    \)

    \item If $\alpha,\beta\in\mathbb{D}$, then
    \(
    d_{\alpha,\beta}(\Gamma_{1,n})
    \subseteq G_{1,n}.
    \)
    In particular, for every $0\leq r<1$,
    \(
    d_{r,r}(\Gamma_{1,n})\Subset G_{1,n}.
    \)

    \item For every
    $(\mathbf{x},\mathbf{y})\in\Gamma_{1,n}$,
    \(
    \lim_{r\uparrow 1}
    d_{r,r}(\mathbf{x},\mathbf{y})
    =
    (\mathbf{x},\mathbf{y}),
    \)
    where the convergence is uniform on $\Gamma_{1,n}$.
\end{enumerate}
\end{prop}

\begin{proof}
Let
\(
(\widetilde{\mathbf{x}},\widetilde{\mathbf{y}})
=
d_{\alpha,\beta}(\mathbf{x},\mathbf{y}).
\)
By definition,
\[
\widetilde{x}_j=\alpha\beta^{j-1}x_j,
\quad 1\leq j\leq n+1,
\quad \text{
and}\quad
\widetilde{y}_j=\beta^jy_j,
\quad 1\leq j\leq n.
\]
Consequently,
\[
\begin{aligned}
Q_{\widetilde{\mathbf{y}}}(w)
&=
1+\sum_{j=1}^{n}(-1)^j\beta^jy_jw^j\\
&=
1+\sum_{j=1}^{n}(-1)^jy_j(\beta w)^j\\
&=
Q_{\mathbf{y}}(\beta w).
\end{aligned}
\]
Similarly,
\[
\begin{aligned}
P_{\widetilde{\mathbf{x}}}(w)
&=
\sum_{j=1}^{n+1}
(-1)^{j-1}\alpha\beta^{j-1}x_jw^{j-1}\\
&=
\alpha
\sum_{j=1}^{n+1}
(-1)^{j-1}x_j(\beta w)^{j-1}\\
&=
\alpha P_{\mathbf{x}}(\beta w).
\end{aligned}
\]
Therefore,
\[
\begin{aligned}
R_{\widetilde{\mathbf{x}},\widetilde{\mathbf{y}}}(z,w)
&=
Q_{\widetilde{\mathbf{y}}}(w)
-zP_{\widetilde{\mathbf{x}}}(w)\\
&=
Q_{\mathbf{y}}(\beta w)
-\alpha zP_{\mathbf{x}}(\beta w)\\
&=
R_{\mathbf{x},\mathbf{y}}(\alpha z,\beta w).
\end{aligned}
\]
This proves $(1)$.

\medskip
\noindent
To establish $(2)$, suppose first that
$(\mathbf{x},\mathbf{y})\in\Gamma_{1,n}$.
By the zero-free characterization of $\Gamma_{1,n}$,
\[
R_{\mathbf{x},\mathbf{y}}(z,w)\neq 0,
\quad (z,w)\in\mathbb{D}^2.
\]
Since $\alpha,\beta\in\overline{\mathbb{D}}$,
\(
(\alpha z,\beta w)\in\mathbb{D}^2
\)
whenever $(z,w)\in\mathbb{D}^2$. Hence
\[
R_{d_{\alpha,\beta}(\mathbf{x},\mathbf{y})}(z,w)
=
R_{\mathbf{x},\mathbf{y}}(\alpha z,\beta w)
\neq 0.
\]
It follows that
\(
d_{\alpha,\beta}(\mathbf{x},\mathbf{y})
\in\Gamma_{1,n}.
\)
Similarly, if
$(\mathbf{x},\mathbf{y})\in G_{1,n}$, then
\(
R_{\mathbf{x},\mathbf{y}}(z,w)\neq 0
\)
for every $(z,w)\in\overline{\mathbb{D}}^2$.
Since
\(
(\alpha z,\beta w)\in\overline{\mathbb{D}}^2
\)
for every $(z,w)\in\overline{\mathbb{D}}^2$,
the covariance identity yields
\(
d_{\alpha,\beta}(\mathbf{x},\mathbf{y})
\in G_{1,n}.
\)
Thus $(2)$ holds.

\medskip
\noindent
The semigroup identity in $(3)$ follows directly
from the definition. Indeed, the $j$th numerator
coordinate of
$d_{\alpha,\beta}\circ d_{\gamma,\delta}$
is
\[
\alpha\beta^{j-1}\gamma\delta^{j-1}x_j
=
(\alpha\gamma)(\beta\delta)^{j-1}x_j,
\]
whereas the $j$th denominator coordinate is
\(
\beta^j\delta^jy_j=(\beta\delta)^jy_j.
\)
Consequently,
\(
d_{\alpha,\beta}\circ d_{\gamma,\delta}
=
d_{\alpha\gamma,\beta\delta}.
\)

\medskip
\noindent
Suppose now that $\alpha,\beta\in\mathbb{T}$.
By $(3)$,
\[
d_{\alpha,\beta}\circ
d_{\overline{\alpha},\overline{\beta}}
=
d_{1,1}
=
\operatorname{id}_{\mathbb{C}^{2n+1}}.
\]
Since both transformations preserve $G_{1,n}$,
we conclude that
\(
d_{\alpha,\beta}^{-1}
=
d_{\overline{\alpha},\overline{\beta}}
\)
on $G_{1,n}$. Thus $d_{\alpha,\beta}$ is a
biholomorphic automorphism of $G_{1,n}$.
To verify the invariance of the distinguished boundary,
let $(\mathbf{x},\mathbf{y})\in bG_{1,n}$.
Then
\(
\mathbf{y}\in\Gamma_n,|x_{n+1}|=1,
\)
and
\(
x_i=x_{n+1}\overline{y_{n+1-i}},
 1\leq i\leq n.
\)
Since $\Gamma_n$ is invariant under the weighted
rotation
\[
(y_1,\ldots,y_n)
\longmapsto
(\beta y_1,\ldots,\beta^ny_n),
\]
we have $\widetilde{\mathbf{y}}\in\Gamma_n$.
Moreover,
\[
|\widetilde{x}_{n+1}|
=
|\alpha\beta^nx_{n+1}|=1.
\]
For every $1\leq i\leq n$,
\[
\begin{aligned}
\widetilde{x}_{n+1}
\overline{\widetilde{y}_{n+1-i}}
&=
\alpha\beta^nx_{n+1}
\overline{\beta^{n+1-i}y_{n+1-i}}\\
&=
\alpha\beta^{i-1}
x_{n+1}\overline{y_{n+1-i}}\\
&=
\alpha\beta^{i-1}x_i\\
&=
\widetilde{x}_i.
\end{aligned}
\]
The distinguished-boundary characterization therefore
implies that
\(
d_{\alpha,\beta}(\mathbf{x},\mathbf{y})
\in bG_{1,n}.
\)
Applying the same argument to the inverse transformation
gives
\(
d_{\alpha,\beta}(bG_{1,n})=bG_{1,n}.
\)
This proves $(4)$.

\medskip
\noindent
To prove $(5)$, let $\alpha,\beta\in\mathbb{D}$ and
$(\mathbf{x},\mathbf{y})\in\Gamma_{1,n}$.
For every $(z,w)\in\overline{\mathbb{D}}^2$, we have
\[
|\alpha z|\leq|\alpha|<1,
\quad
|\beta w|\leq|\beta|<1.
\]
Thus $(\alpha z,\beta w)\in\mathbb{D}^2$.
By the covariance identity,
\[
R_{d_{\alpha,\beta}(\mathbf{x},\mathbf{y})}(z,w)
=
R_{\mathbf{x},\mathbf{y}}(\alpha z,\beta w)
\neq 0.
\]
Therefore,
\(
d_{\alpha,\beta}(\Gamma_{1,n})
\subseteq G_{1,n}.
\)
Since $\Gamma_{1,n}$ is compact and
$d_{\alpha,\beta}$ is continuous, its image is a
compact subset of $G_{1,n}$. In particular,
\[
d_{r,r}(\Gamma_{1,n})\Subset G_{1,n},
\quad 0\leq r<1.
\]
Finally, observe that
\[
d_{r,r}(\mathbf{x},\mathbf{y})
=
(rx_1,r^2x_2,\ldots,r^{n+1}x_{n+1},
ry_1,r^2y_2,\ldots,r^ny_n).
\]
Hence
\[
\begin{aligned}
&\|d_{r,r}(\mathbf{x},\mathbf{y})
-(\mathbf{x},\mathbf{y})\|^2\\
&\quad=
\sum_{j=1}^{n+1}|1-r^j|^2|x_j|^2
+
\sum_{j=1}^{n}|1-r^j|^2|y_j|^2.
\end{aligned}
\]
Since $\Gamma_{1,n}$ is bounded and
\(
\lim_{r\uparrow 1}(1-r^j)=0
\)
for every $j$, the convergence is uniform on
$\Gamma_{1,n}$. This proves $(6)$ and completes
the proof.
\end{proof}	
The preceding proposition provides a natural method
for approximating functions in the domain algebra
by functions holomorphic on neighbourhoods of the
closed coefficient domain. Such an approximation is
particularly useful when applying polynomial approximation
theorems and extending spectral-set inequalities.

\begin{cor}\label{weighted-radial-approximation}
Let $f\in A(G_{1,n})$. For $0<r<1$, define
\[
f_r=f\circ d_{r,r}.
\]
Then $f_r$ is holomorphic on an open neighbourhood
of $\Gamma_{1,n}$ and
\[
\lim_{r\uparrow 1}
\|f_r-f\|_{\infty,\Gamma_{1,n}}=0.
\]
\end{cor}

\begin{proof}
By Proposition \ref{weighted-rotations},
\(
d_{r,r}(\Gamma_{1,n})\Subset G_{1,n}.
\)
Consider the open set
\(
\Omega_r=d_{r,r}^{-1}(G_{1,n}).
\)
Since $d_{r,r}$ is continuous,
$\Omega_r$ is open. Moreover,
\(
\Gamma_{1,n}\subseteq\Omega_r.
\)
As $d_{r,r}$ is holomorphic and $f$ is holomorphic
on $G_{1,n}$, the composition
\[
f_r=f\circ d_{r,r}
\]
is holomorphic on $\Omega_r$.
Since $f$ is continuous on the compact set
$\Gamma_{1,n}$, it is uniformly continuous.
Furthermore, Proposition \ref{weighted-rotations}
gives
\[
\lim_{r\uparrow 1}
\sup_{\boldsymbol{\zeta}\in\Gamma_{1,n}}
\|d_{r,r}(\boldsymbol{\zeta})
-\boldsymbol{\zeta}\|=0.
\]
It follows from uniform continuity that
\[
\lim_{r\uparrow 1}
\sup_{\boldsymbol{\zeta}\in\Gamma_{1,n}}
|f(d_{r,r}(\boldsymbol{\zeta}))
-f(\boldsymbol{\zeta})|=0.
\]
Therefore,
\[
\lim_{r\uparrow 1}
\|f_r-f\|_{\infty,\Gamma_{1,n}}=0,
\]
as desired.
\end{proof}
The weighted transformations of the coefficient domain
also induce natural transformations on the class of
$\Gamma_{1,n}$-contractions. More precisely, the spectral-set
property is preserved under the weighted contractions,
whereas the unitary structure is preserved under the
associated torus action.
This observation allows us to normalize certain operator
tuples by unimodular changes of coordinates without
altering their spectral-set or dilation properties.

\begin{prop}\label{operator-weighted-rotations}
Let
\(
\mathbf{T}
=(T_1,\ldots,T_{n+1},S_1,\ldots,S_n)
\)
be a commuting tuple of bounded operators on a Hilbert
space $\mathcal{H}$. For
$\alpha,\beta\in\overline{\mathbb{D}}$, define
\[
\begin{aligned}
d_{\alpha,\beta}(\mathbf{T})
=\big(
\alpha T_1,\alpha\beta T_2,\ldots,
\alpha\beta^nT_{n+1},\beta S_1,\beta^2S_2,\ldots,\beta^nS_n
\big)
\end{aligned}
\] and \[
\begin{aligned}
d_{\alpha,\beta}(\mathbf{U})
=\big(
\alpha U_1,\alpha\beta U_2,\ldots,
\alpha\beta^nU_{n+1},\beta \tilde{U}_1,\beta^2\tilde{U}_2,\ldots,\beta^n\tilde{U}_n
\big)
\end{aligned}
\]
Then the following assertions hold:
\begin{enumerate}
    \item If $\mathbf{T}$ is a $\Gamma_{1,n}$-contraction,
    then $d_{\alpha,\beta}(\mathbf{T})$ is also a
    $\Gamma_{1,n}$-contraction.

    \item If $\Gamma_{1,n}$ is a complete spectral set
    for $\mathbf{T}$, then it is also a complete spectral
    set for $d_{\alpha,\beta}(\mathbf{T})$.

    \item If $\alpha,\beta\in\mathbb{U}$ and $\mathbf{U}$
    is a $\Gamma_{1,n}$-unitary, then
    $d_{\alpha,\beta}(\mathbf{U})$ is a
    $\Gamma_{1,n}$-unitary.

    \item If $\alpha,\beta\in\mathbb{T}$, then
    $\mathbf{T}$ admits a $\Gamma_{1,n}$-unitary dilation
    if and only if $d_{\alpha,\beta}(\mathbf{T})$
    admits a $\Gamma_{1,n}$-unitary dilation.
\end{enumerate}
\end{prop}

\begin{proof}
Suppose that $\mathbf{T}$ is a $\Gamma_{1,n}$-contraction.
By the spectral mapping theorem,
\[
\begin{aligned}
\sigma_T(d_{\alpha,\beta}(\mathbf{T}))
&=
d_{\alpha,\beta}(\sigma_T(\mathbf{T}))\\
&\subseteq
d_{\alpha,\beta}(\Gamma_{1,n})\\
&\subseteq\Gamma_{1,n}.
\end{aligned}
\]
Let $f$ be a rational function having no poles on
$\Gamma_{1,n}$. Since
\(
d_{\alpha,\beta}(\Gamma_{1,n})
\subseteq\Gamma_{1,n},
\)
the rational function $f\circ d_{\alpha,\beta}$
has no poles on $\Gamma_{1,n}$. By the composition
property of the rational functional calculus,
\[
f(d_{\alpha,\beta}(\mathbf{T}))
=
(f\circ d_{\alpha,\beta})(\mathbf{T}).
\]
Consequently,
\[
\begin{aligned}
\|f(d_{\alpha,\beta}(\mathbf{T}))\|
&=
\|(f\circ d_{\alpha,\beta})(\mathbf{T})\|\\
&\leq
\sup_{\boldsymbol{\zeta}\in\Gamma_{1,n}}
|f(d_{\alpha,\beta}(\boldsymbol{\zeta}))|\\
&\leq
\sup_{\boldsymbol{\zeta}\in\Gamma_{1,n}}
|f(\boldsymbol{\zeta})|.
\end{aligned}
\]
Thus $d_{\alpha,\beta}(\mathbf{T})$ is a
$\Gamma_{1,n}$-contraction, proving $(1)$.

If $\Gamma_{1,n}$ is a complete spectral set for
$\mathbf{T}$, then the same argument applies at
every matrix level. Indeed, for every matrix-valued
rational function $F$ having no poles on
$\Gamma_{1,n}$,
\[
\begin{aligned}
\|F(d_{\alpha,\beta}(\mathbf{T}))\|
&=
\|(F\circ d_{\alpha,\beta})(\mathbf{T})\|\\
&\leq
\sup_{\boldsymbol{\zeta}\in\Gamma_{1,n}}
\|F(d_{\alpha,\beta}(\boldsymbol{\zeta}))\|\\
&\leq
\sup_{\boldsymbol{\zeta}\in\Gamma_{1,n}}
\|F(\boldsymbol{\zeta})\|.
\end{aligned}
\]
This proves $(2)$.

To prove $(3)$, suppose that
$\alpha,\beta\in\mathbb{T}$ and that $\mathbf{U}$
is a $\Gamma_{1,n}$-unitary. Clearly,
$d_{\alpha,\beta}(\mathbf{U})$ is a commuting
normal tuple. Moreover,
\[
\begin{aligned}
\sigma_T(d_{\alpha,\beta}(\mathbf{U}))
&=
d_{\alpha,\beta}(\sigma_T(\mathbf{U}))\\
&\subseteq
d_{\alpha,\beta}(bG_{1,n})\\
&=
bG_{1,n}.
\end{aligned}
\]
Therefore, $d_{\alpha,\beta}(\mathbf{U})$ is a
$\Gamma_{1,n}$-unitary.

Finally, suppose that $\mathbf{T}$ admits a
$\Gamma_{1,n}$-unitary dilation $\mathbf{U}$
on a Hilbert space $\mathcal{K}\supseteq\mathcal{H}$.
By $(3)$, $d_{\alpha,\beta}(\mathbf{U})$ is a
$\Gamma_{1,n}$-unitary. Furthermore,
\[
\begin{aligned}
f(d_{\alpha,\beta}(\mathbf{T}))
&=
(f\circ d_{\alpha,\beta})(\mathbf{T})\\
&=
P_{\mathcal{H}}
(f\circ d_{\alpha,\beta})(\mathbf{U})
|_{\mathcal{H}}\\
&=
P_{\mathcal{H}}
f(d_{\alpha,\beta}(\mathbf{U}))
|_{\mathcal{H}}
\end{aligned}
\]
for every rational function $f$ having no poles
on $\Gamma_{1,n}$.
Thus $d_{\alpha,\beta}(\mathbf{U})$ is a
$\Gamma_{1,n}$-unitary dilation of
$d_{\alpha,\beta}(\mathbf{T})$.
The converse follows by applying the same argument
to the inverse transformation
$d_{\overline{\alpha},\overline{\beta}}$.
This completes the proof.
\end{proof}
The polynomial convexity of $\Gamma_{1,n}$, together
with the weighted radial transformations established
above, has important consequences for the function
algebras naturally associated with $G_{1,n}$.
In particular, these geometric properties enable us
to establish a uniform polynomial approximation theorem
for functions that are holomorphic on $G_{1,n}$ and
continuous on its closure.
Let $P(\Gamma_{1,n})$ denote the uniform closure in
$C(\Gamma_{1,n})$ of the restrictions of polynomials
in $2n+1$ complex variables, and let $R(\Gamma_{1,n})$
denote the uniform closure of rational functions having
no poles on $\Gamma_{1,n}$. We also consider the domain
algebra
\[
A(G_{1,n})
=
\left\{
f\in C(\Gamma_{1,n}):
f|_{G_{1,n}}\in\mathcal{O}(G_{1,n})
\right\}.
\]
All these algebras are equipped with the uniform norm
\[
\|f\|_{\infty,\Gamma_{1,n}}
=
\sup_{\boldsymbol{\zeta}\in\Gamma_{1,n}}
|f(\boldsymbol{\zeta})|.
\]
For an arbitrary bounded domain, the natural inclusions
\[
P(\Gamma_{1,n})
\subseteq R(\Gamma_{1,n})
\subseteq A(G_{1,n})
\]
need not be equalities. In the present setting, however,
the weighted radial transformations allow us to
approximate every function in $A(G_{1,n})$ uniformly
by functions holomorphic on open neighbourhoods of
$\Gamma_{1,n}$. The polynomial convexity of
$\Gamma_{1,n}$ then enables us to apply the Oka--Weil
approximation theorem.
The following theorem establishes that the three
uniform algebras associated with $G_{1,n}$ coincide.
Besides its intrinsic function-theoretic significance,
this result plays an important role in the operator
theory of $\Gamma_{1,n}$, since it allows us to formulate
both scalar and matrix-valued rational spectral
inequalities entirely in terms of polynomials.

\begin{thm}\label{rational-polynomial-algebra}
Every function in $A(G_{1,n})$ can be approximated
uniformly on $\Gamma_{1,n}$ by polynomials in
$2n+1$ complex variables. In particular,
\[
P(\Gamma_{1,n})
=
R(\Gamma_{1,n})
=
A(G_{1,n}).
\]
\end{thm}

\begin{proof}
Since every polynomial is a rational function having
no poles on $\Gamma_{1,n}$, and every rational function
having no poles on $\Gamma_{1,n}$ is holomorphic on
$G_{1,n}$ and continuous on $\Gamma_{1,n}$, we have
\[
P(\Gamma_{1,n})
\subseteq R(\Gamma_{1,n})
\subseteq A(G_{1,n}).
\]
Here the second inclusion also uses the fact that
a locally uniform limit of holomorphic functions
is holomorphic.
It therefore suffices to establish the reverse inclusion
\(
A(G_{1,n})\subseteq P(\Gamma_{1,n}).
\)
Let $f\in A(G_{1,n})$ and fix $\varepsilon>0$.
For $0<r<1$, consider the weighted radial transformation
\[
d_{r,r}(\mathbf{x},\mathbf{y})
=
(rx_1,r^2x_2,\ldots,r^{n+1}x_{n+1},
ry_1,r^2y_2,\ldots,r^ny_n).
\]
Define
\(
f_r=f\circ d_{r,r}.
\)
By Proposition \ref{weighted-rotations}, we have
\(
d_{r,r}(\Gamma_{1,n})\Subset G_{1,n}.
\)
Consequently, the set
\(
\Omega_r=d_{r,r}^{-1}(G_{1,n})
\)
is an open neighbourhood of $\Gamma_{1,n}$.
Since $d_{r,r}$ is a polynomial mapping and $f$ is
holomorphic on $G_{1,n}$, it follows that
\(
f_r\in\mathcal{O}(\Omega_r).
\)
Thus, for each $0<r<1$, the function $f_r$ is
holomorphic on an open neighbourhood of
$\Gamma_{1,n}$.
Furthermore, the compactness of $\Gamma_{1,n}$
and the explicit form of $d_{r,r}$ imply that
\[
\lim_{r\uparrow1}
\sup_{\boldsymbol{\zeta}\in\Gamma_{1,n}}
\|d_{r,r}(\boldsymbol{\zeta})
-\boldsymbol{\zeta}\|=0.
\]
Since $f$ is uniformly continuous on $\Gamma_{1,n}$,
we obtain
\[
\begin{aligned}
\lim_{r\uparrow1}
\|f_r-f\|_{\infty,\Gamma_{1,n}}
&=
\lim_{r\uparrow1}
\sup_{\boldsymbol{\zeta}\in\Gamma_{1,n}}
\left|
f(d_{r,r}(\boldsymbol{\zeta}))
-f(\boldsymbol{\zeta})
\right|\\
&=0.
\end{aligned}
\]
Hence, there exists $r_0\in(0,1)$ sufficiently
close to $1$ such that
\begin{equation}\label{radial-approximation-error}
\|f-f_{r_0}\|_{\infty,\Gamma_{1,n}}
<\frac{\varepsilon}{2}.
\end{equation}
Recall that $\Gamma_{1,n}$ is polynomially convex.
Since $f_{r_0}$ is holomorphic on an open neighbourhood
of $\Gamma_{1,n}$, the Oka--Weil approximation theorem
ensures the existence of a polynomial
\(
p\in\mathbb{C}[z_1,\ldots,z_{2n+1}]
\)
such that
\begin{equation}\label{polynomial-approximation-error}
\|f_{r_0}-p\|_{\infty,\Gamma_{1,n}}
<\frac{\varepsilon}{2}.
\end{equation}
Combining \eqref{radial-approximation-error} and
\eqref{polynomial-approximation-error}, we obtain
\[
\begin{aligned}
\|f-p\|_{\infty,\Gamma_{1,n}}
&\leq
\|f-f_{r_0}\|_{\infty,\Gamma_{1,n}}
+
\|f_{r_0}-p\|_{\infty,\Gamma_{1,n}}\\
&<
\frac{\varepsilon}{2}
+
\frac{\varepsilon}{2}\\
&=\varepsilon.
\end{aligned}
\]
Since $\varepsilon>0$ was arbitrary, we conclude that
$f\in P(\Gamma_{1,n})$. Consequently,
\(
A(G_{1,n})\subseteq P(\Gamma_{1,n}).
\)
Together with the reverse inclusions established
at the beginning of the proof, this yields
\[
P(\Gamma_{1,n})
=
R(\Gamma_{1,n})
=
A(G_{1,n}),
\]
as desired.
\end{proof}	
The preceding theorem shows that the polynomial,
rational and holomorphic function theories associated
with $\Gamma_{1,n}$ are governed by the same uniform
algebra. This observation is particularly useful in
the study of commuting operator tuples having
$\Gamma_{1,n}$ as a spectral set.
In general, a polynomial spectral inequality need not
imply the corresponding rational spectral inequality.
However, the polynomial convexity of $\Gamma_{1,n}$
and Theorem \ref{rational-polynomial-algebra} eliminate
this distinction in the present setting.
Furthermore, the same argument applies at every matrix
level, thereby providing a polynomial characterization
of complete spectral sets. The following theorem
makes these observations precise.
\begin{thm}\label{polynomial-rational-spectral-set}
Let
\(
\mathbf{T}
=
(T_1,\ldots,T_{n+1},S_1,\ldots,S_n)
\)
be a commuting $(2n+1)$-tuple of bounded operators
on a Hilbert space $\mathcal{H}$. Then the following
statements hold:
\begin{enumerate}
    \item $\mathbf{T}$ is a $\Gamma_{1,n}$-contraction
    if and only if
    \[
    \|p(\mathbf{T})\|
    \leq
    \|p\|_{\infty,\Gamma_{1,n}}
    \]
    for every polynomial
    $p\in\mathbb{C}[z_1,\ldots,z_{2n+1}]$.

    \item $\Gamma_{1,n}$ is a complete spectral set
    for $\mathbf{T}$ if and only if
    \[
    \|P(\mathbf{T})\|
    \leq
    \sup_{\boldsymbol{\zeta}\in\Gamma_{1,n}}
    \|P(\boldsymbol{\zeta})\|
    \]
    for every positive integer $m$ and every
    \(
    P\in
    M_m(\mathbb{C}[z_1,\ldots,z_{2n+1}]).
    \)
\end{enumerate}
\end{thm}

\begin{proof}
The necessity of the inequalities in both assertions
follows immediately from the definitions of spectral
sets and complete spectral sets. We establish their
sufficiency.

\medskip
\noindent
$(1)$:
Suppose that
\begin{equation}\label{scalar-polynomial-inequality}
\|p(\mathbf{T})\|
\leq
\|p\|_{\infty,\Gamma_{1,n}}
\end{equation}
for every polynomial
$p\in\mathbb{C}[z_1,\ldots,z_{2n+1}]$.
We first show that
\(
\sigma_{\mathbf{T}}(\mathbf{T})\subseteq\Gamma_{1,n}.
\)
Let $\boldsymbol{\lambda}\in\sigma_{\mathbf{T}}(\mathbf{T})$.
By the spectral mapping theorem for the Taylor joint
spectrum,
\(
p(\boldsymbol{\lambda})
\in\sigma_{\mathbf{T}}(p(\mathbf{T}))
\)
for every polynomial $p$. Consequently,
\[
\begin{aligned}
|p(\boldsymbol{\lambda})|
&\leq r(p(\mathbf{T}))\\
&\leq\|p(\mathbf{T})\|\\
&\leq\|p\|_{\infty,\Gamma_{1,n}},
\end{aligned}
\]
where $r(p(\mathbf{T}))$ denotes the spectral radius
of $p(\mathbf{T})$.
By the definition of the polynomial hull, it follows
that
\(
\boldsymbol{\lambda}\in\widehat{\Gamma_{1,n}}.
\)
Since $\Gamma_{1,n}$ is polynomially convex,
\(
\widehat{\Gamma_{1,n}}=\Gamma_{1,n}.
\)
Thus
\begin{equation}\label{joint-spectrum-inclusion}
\sigma_{\mathbf{T}}(\mathbf{T})\subseteq\Gamma_{1,n}.
\end{equation}
By \eqref{scalar-polynomial-inequality}, the polynomial
functional calculus
\(
p\longmapsto p(\mathbf{T})
\)
extends uniquely to a unital contractive homomorphism
\[
\rho_{\mathbf{T}}:
P(\Gamma_{1,n})\longrightarrow
\mathcal{B}(\mathcal{H}).
\]
By Theorem \ref{rational-polynomial-algebra},
\(
P(\Gamma_{1,n})=R(\Gamma_{1,n}).
\)
Therefore, $\rho_{\mathbf{T}}$ is defined on the
rational uniform algebra $R(\Gamma_{1,n})$.
We next verify that $\rho_{\mathbf{T}}$ agrees with
the rational functional calculus of $\mathbf{T}$.
Let
\(
f=\frac{p}{q}
\)
be a rational function having no poles on
$\Gamma_{1,n}$, where $p$ and $q$ are polynomials
and $q$ does not vanish on $\Gamma_{1,n}$.
By \eqref{joint-spectrum-inclusion} and the spectral
mapping theorem,
\(
0\notin\sigma(q(\mathbf{T})).
\)
Hence $q(\mathbf{T})$ is invertible.
Since $1/q\in R(\Gamma_{1,n})$, the multiplicativity
of $\rho_{\mathbf{T}}$ gives
\[
\begin{aligned}
q(\mathbf{T})\rho_{\mathbf{T}}(1/q)
&=
\rho_{\mathbf{T}}(q)\rho_{\mathbf{T}}(1/q)\\
&=\rho_{\mathbf{T}}(1)\\
&=I_{\mathcal{H}}.
\end{aligned}
\]
Consequently,
\(
\rho_{\mathbf{T}}(1/q)=q(\mathbf{T})^{-1}.
\)
It follows that
\[
\begin{aligned}
\rho_{\mathbf{T}}(f)
&=
\rho_{\mathbf{T}}(p)\rho_{\mathbf{T}}(1/q)\\
&=
p(\mathbf{T})q(\mathbf{T})^{-1}\\
&=
f(\mathbf{T}).
\end{aligned}
\]
Since $\rho_{\mathbf{T}}$ is contractive, we obtain
\[
\|f(\mathbf{T})\|
=
\|\rho_{\mathbf{T}}(f)\|
\leq
\|f\|_{\infty,\Gamma_{1,n}}.
\]
Together with \eqref{joint-spectrum-inclusion},
this proves that $\Gamma_{1,n}$ is a spectral set
for $\mathbf{T}$. Hence $\mathbf{T}$ is a
$\Gamma_{1,n}$-contraction.

\medskip
\noindent
$(2)$:
Suppose that
\begin{equation}\label{matrix-polynomial-inequality}
\|P(\mathbf{T})\|
\leq
\sup_{\boldsymbol{\zeta}\in\Gamma_{1,n}}
\|P(\boldsymbol{\zeta})\|
\end{equation}
for every positive integer $m$ and every
$m\times m$ matrix-valued polynomial $P$.
Taking $m=1$ and applying the first assertion,
we conclude that $\mathbf{T}$ is a
$\Gamma_{1,n}$-contraction. In particular, its
rational functional calculus determines a unital
contractive homomorphism
\[
\rho_{\mathbf{T}}:
R(\Gamma_{1,n})\longrightarrow
\mathcal{B}(\mathcal{H}).
\]
Fix a positive integer $m$ and let
\(
F=[f_{ij}]_{i,j=1}^{m}
\in M_m(R(\Gamma_{1,n})).
\)
By Theorem \ref{rational-polynomial-algebra}, for
each $1\leq i,j\leq m$, there exists a sequence
of polynomials $\{p_{ij}^{(k)}\}_{k\geq1}$ such that
\[
\lim_{k\to\infty}
\|p_{ij}^{(k)}-f_{ij}\|_{\infty,\Gamma_{1,n}}=0.
\]
Set
\(
P_k=[p_{ij}^{(k)}]_{i,j=1}^{m}.
\)
Using the elementary matrix norm estimate
\[
\|[a_{ij}]\|
\leq
m\max_{1\leq i,j\leq m}|a_{ij}|,
\]
we obtain
\[
\lim_{k\to\infty}
\|P_k-F\|_{\infty,\Gamma_{1,n}}=0.
\]
Moreover, the contractivity of $\rho_{\mathbf{T}}$
implies that
\[
\begin{aligned}
\|\rho_{\mathbf{T}}^{(m)}(P_k-F)\|
&\leq
m\max_{1\leq i,j\leq m}
\|\rho_{\mathbf{T}}(p_{ij}^{(k)}-f_{ij})\|\\
&\leq
m\max_{1\leq i,j\leq m}
\|p_{ij}^{(k)}-f_{ij}\|_{\infty,\Gamma_{1,n}}\\
&\longrightarrow0.
\end{aligned}
\]
Consequently,
\(
\rho_{\mathbf{T}}^{(m)}(P_k)
\longrightarrow
\rho_{\mathbf{T}}^{(m)}(F)
\)
in the operator norm.
By \eqref{matrix-polynomial-inequality},
\(
\|\rho_{\mathbf{T}}^{(m)}(P_k)\|
\leq
\|P_k\|_{\infty,\Gamma_{1,n}}.
\)
Passing to the limit as $k\to\infty$, we obtain
\(
\|\rho_{\mathbf{T}}^{(m)}(F)\|
\leq
\|F\|_{\infty,\Gamma_{1,n}}.
\)
Since $m$ and $F$ were arbitrary, the rational
functional calculus $\rho_{\mathbf{T}}$ is completely
contractive. Therefore, $\Gamma_{1,n}$ is a complete
spectral set for $\mathbf{T}$.
This completes the proof.
\end{proof}
Theorem \ref{polynomial-rational-spectral-set},
in conjunction with Theorem \ref{arv}, provides
a polynomial formulation of the rational dilation
problem on $\Gamma_{1,n}$.
In particular, it shows that the existence of a
$\Gamma_{1,n}$-unitary dilation is completely
determined by matrix-valued polynomial inequalities.
Thus, in studying the rational dilation problem,
it is not necessary to work directly with arbitrary
matrix-valued rational functions.
\begin{cor}\label{polynomial-unitary-dilation}
Let
\(
\mathbf{T}
=
(T_1,\ldots,T_{n+1},S_1,\ldots,S_n)
\)
be a commuting $(2n+1)$-tuple of bounded operators
on a Hilbert space $\mathcal{H}$. Then the following
statements are equivalent:
\begin{enumerate}
    \item $\Gamma_{1,n}$ is a complete spectral set
    for $\mathbf{T}$.

    \item The rational functional calculus of
    $\mathbf{T}$ is completely contractive on
    $R(\Gamma_{1,n})$.

    \item For every positive integer $m$ and every
    matrix-valued polynomial
    \(
    P\in
    M_m(\mathbb{C}[z_1,\ldots,z_{2n+1}]),
    \)
    we have
    \[
    \|P(\mathbf{T})\|
    \leq
    \sup_{\boldsymbol{\zeta}\in\Gamma_{1,n}}
    \|P(\boldsymbol{\zeta})\|.
    \]

    \item There exist a Hilbert space
    $\mathcal{K}\supseteq\mathcal{H}$ and a
    $\Gamma_{1,n}$-unitary $\mathbf{U}$ on
    $\mathcal{K}$ such that
    \[
    p(\mathbf{T})
    =
    P_{\mathcal{H}}p(\mathbf{U})|_{\mathcal{H}}
    \]
    for every polynomial
    $p\in\mathbb{C}[z_1,\ldots,z_{2n+1}]$.

    \item There exist a Hilbert space
    $\mathcal{K}\supseteq\mathcal{H}$ and a
    $\Gamma_{1,n}$-unitary $\mathbf{U}$ on
    $\mathcal{K}$ such that
    \[
    f(\mathbf{T})
    =
    P_{\mathcal{H}}f(\mathbf{U})|_{\mathcal{H}}
    \]
    for every rational function $f$ having no poles
    on $\Gamma_{1,n}$.
\end{enumerate}
\end{cor}

\begin{proof}
The equivalence of $(1)$ and $(3)$ follows from
Theorem \ref{polynomial-rational-spectral-set}.
The equivalence of $(1)$, $(2)$ and $(5)$ follows
from Theorem \ref{arv}, with the rational functional
calculus in $(2)$ understood to be defined on
$R(\Gamma_{1,n})$.

Clearly, $(5)$ implies $(4)$, since every polynomial
is a rational function having no poles on
$\Gamma_{1,n}$.

It remains to establish $(4)\Rightarrow(3)$.
Suppose that there exist a Hilbert space
$\mathcal{K}\supseteq\mathcal{H}$ and a
$\Gamma_{1,n}$-unitary $\mathbf{U}$ such that
\(
p(\mathbf{T})
=
P_{\mathcal{H}}p(\mathbf{U})|_{\mathcal{H}}
\)
for every polynomial $p$.
Let $m$ be a positive integer and let
\(
P=[p_{ij}]_{i,j=1}^{m}
\)
be an $m\times m$ matrix-valued polynomial.
Applying the dilation identity entrywise, we obtain
\[
P(\mathbf{T})
=
P_{\mathcal{H}^{\oplus m}}
P(\mathbf{U})|_{\mathcal{H}^{\oplus m}}.
\]
Consequently,
\(
\|P(\mathbf{T})\|
\leq
\|P(\mathbf{U})\|.
\)
Since $\mathbf{U}$ is a commuting normal tuple
whose Taylor joint spectrum is contained in
$bG_{1,n}$, the matrix-valued continuous joint
functional calculus yields
\[
\begin{aligned}
\|P(\mathbf{U})\|
&=
\max_{\boldsymbol{\zeta}\in\sigma_T(\mathbf{U})}
\|P(\boldsymbol{\zeta})\|\\
&\leq
\max_{\boldsymbol{\zeta}\in bG_{1,n}}
\|P(\boldsymbol{\zeta})\|\\
&\leq
\max_{\boldsymbol{\zeta}\in\Gamma_{1,n}}
\|P(\boldsymbol{\zeta})\|.
\end{aligned}
\]
Therefore,
\[
\|P(\mathbf{T})\|
\leq
\sup_{\boldsymbol{\zeta}\in\Gamma_{1,n}}
\|P(\boldsymbol{\zeta})\|.
\]
This proves $(3)$ and completes the proof.
\end{proof}	
Corollary \ref{polynomial-unitary-dilation} identifies
the precise obstruction to rational dilation on
$\Gamma_{1,n}$. Namely, although the scalar polynomial
spectral inequalities characterize
$\Gamma_{1,n}$-contractions, the existence of a
$\Gamma_{1,n}$-unitary dilation requires the
corresponding inequalities to hold at every matrix
level.
Consequently, in order to establish the failure of
rational dilation on $\Gamma_{1,n}$, it suffices to
construct a commuting tuple $\mathbf{T}$ satisfying
\[
\|p(\mathbf{T})\|
\leq
\sup_{\boldsymbol{\zeta}\in\Gamma_{1,n}}
|p(\boldsymbol{\zeta})|
\]
for every scalar-valued polynomial $p$, together
with a positive integer $m\geq2$ and a matrix-valued
polynomial
\(
P\in
M_m(\mathbb{C}[z_1,\ldots,z_{2n+1}])
\)
for which
\[
\|P(\mathbf{T})\|
>
\sup_{\boldsymbol{\zeta}\in\Gamma_{1,n}}
\|P(\boldsymbol{\zeta})\|.
\]
Thus the failure of rational dilation on
$\Gamma_{1,n}$ can be detected entirely within
the polynomial functional calculus. This formulation
will be particularly useful in the subsequent
investigation of polynomial retracts and in
transferring obstructions to rational dilation
from other coefficient domains to $\Gamma_{1,n}$.
	
	\section{Characterization of $\Gamma_{1,n}$-isometries
and Wold decomposition}
\label{sec:isometries-wold}
The study of isometric tuples constitutes an important
intermediate stage between the theory of commuting
normal tuples and that of arbitrary commuting operator
tuples having a prescribed spectral set. In particular,
isometric tuples provide a natural framework for the
construction of functional models and for the investigation
of dilation-theoretic problems.
In the classical theory of a single contraction, the
Wold decomposition theorem asserts that every isometry
admits a unique orthogonal decomposition into a unitary
operator and a pure isometry; see \cite{sz}. The pure
isometric summand is, in turn, unitarily equivalent to
a unilateral shift of an appropriate multiplicity.
This decomposition plays a fundamental role in the
Sz.-Nagy--Foias model theory.
Analogous structural results have been established
for several classes of commuting operator tuples
associated with domains arising in multivariable
operator theory. In the present setting, however,
the distinguished component of a $\Gamma_{1,n}$-isometry
is accompanied by two families of operators that are
related through the reflection identities determined
by the distinguished boundary of $G_{1,n}$. The principal difficulty in extending the classical
Wold decomposition to this setting is that the
canonical reducing subspaces of the distinguished
isometry need not, merely by commutativity, reduce
the remaining components of the tuple. Although
commutativity ensures the invariance of the unitary
summand under each component, it does not in general
ensure its invariance under the corresponding adjoints.
We shall demonstrate that the paired reflection
identities associated with a $\Gamma_{1,n}$-isometry
provide precisely the additional relations required
to obtain a simultaneous reducing decomposition.
Furthermore, we establish that the minimal unitary
extension of the distinguished isometry admits
compatible extensions of all the remaining components
of the tuple. The resulting extension is a
$\Gamma_{1,n}$-unitary, and it is unique up to a
unitary equivalence fixing the original Hilbert space.
These results yield several equivalent characterizations
of $\Gamma_{1,n}$-isometries, involving spectral-set
inequalities, reflection identities, minimal unitary
extensions and Hardy-space functional models.
Throughout this section, we write
\(
\mathbf{V}
=
(V_1,\ldots,V_{n+1},\tilde{V}_1,\ldots,\tilde{V}_n),
\)
and, for notational convenience, set
\[
P=V_{n+1},\quad
A_j=V_j,\quad
B_j=\tilde{V}_{n+1-j},
\quad 1\leq j\leq n.
\]
We also write
\(
Y=(\tilde{V}_1,\ldots,\tilde{V}_n).
\)
Thus the reflection identities associated with
$\mathbf{T}$ take the symmetric form
\(
A_j=B_j^*P, B_j=A_j^*P,
 1\leq j\leq n.
\)
\subsection{Preliminary properties of
$\Gamma_{1,n}$-isometries}

Before proceeding to the simultaneous Wold decomposition
and the characterization of $\Gamma_{1,n}$-isometries,
we establish some elementary but fundamental properties
of such operator tuples. These properties describe the
interplay between the spectral-set condition, the
isometric nature of the distinguished component and
the reflection identities inherited from the
distinguished boundary of $G_{1,n}$.
By definition, a $\Gamma_{1,n}$-isometry is the
restriction of a $\Gamma_{1,n}$-unitary to a common
invariant subspace. It is therefore natural to
investigate which of the algebraic and spectral
properties of the normal extension are inherited
by the restricted tuple.
Although the restriction of a normal operator
to an invariant subspace need not be normal,
the spectral-set inequalities and certain algebraic
relations involving adjoints may nevertheless be
preserved. In the present setting, the invariance
of the underlying Hilbert space under the
distinguished unitary component plays a crucial
role in establishing the reflection identities.
The following lemma identifies these inherited
properties. In particular, it shows that every
$\Gamma_{1,n}$-isometry is a completely contractive
$\Gamma_{1,n}$-contraction and that its denominator
tuple is a $\Gamma_n$-contraction. The reflection
identities established below will be used repeatedly
in the subsequent structural analysis.

\begin{lem}\label{isometry-preliminary}
Let
\(
\mathbf{V}
=
(V_1,\ldots,V_{n+1},
\tilde{V}_1,\ldots,\tilde{V}_n)
\)
be a $\Gamma_{1,n}$-isometry on a Hilbert space
$\mathcal{H}$. Then the following statements hold:
\begin{enumerate}
    \item The distinguished component
    $P=V_{n+1}$ is an isometry.

    \item $\mathbf{V}$ is a $\Gamma_{1,n}$-contraction.

    \item The denominator tuple
    \(
    Y=(\tilde{V}_1,\ldots,\tilde{V}_n)
    \)
    is a $\Gamma_n$-contraction.

    \item The reflection identities
    \begin{equation}\label{Wold 1}
    \begin{aligned}
    V_j=\tilde{V}_{n+1-j}^*V_{n+1},
    \tilde{V}_j=V_{n+1-j}^*V_{n+1},
    \end{aligned}
    \quad 1\leq j\leq n,
    \end{equation}
    hold. Equivalently,
    \begin{equation}\label{isometry-paired-reflection}
    A_j=B_j^*P,\quad B_j=A_j^*P,
    \quad 1\leq j\leq n.
    \end{equation}

    \item $\Gamma_{1,n}$ is a complete spectral
    set for $\mathbf{V}$.
\end{enumerate}
\end{lem}

\begin{proof}
Since $\mathbf{V}$ is a $\Gamma_{1,n}$-isometry,
by definition, there exist a Hilbert space
$\mathcal{K}$ containing $\mathcal{H}$ as a closed
subspace and a $\Gamma_{1,n}$-unitary
\(
\mathbf{U}
=
(U_1,\ldots,U_{n+1},
\tilde{U}_1,\ldots,\tilde{U}_n)
\)
on $\mathcal{K}$ such that $\mathcal{H}$ is
invariant under every component of $\mathbf{U}$
and
\(
\mathbf{V}=\mathbf{U}|_{\mathcal{H}}.
\)
More explicitly,
\begin{equation}\label{isometry-unitary-restriction}
\begin{aligned}
V_j=U_j|_{\mathcal{H}},~1\leq j\leq n+1,~
\tilde{V}_j=\tilde{U}_j|_{\mathcal{H}},~1\leq j\leq n.
\end{aligned}
\end{equation}
Let $P_{\mathcal{H}}$ denote the orthogonal
projection of $\mathcal{K}$ onto $\mathcal{H}$.
Since $\mathbf{U}$ is a $\Gamma_{1,n}$-unitary,
it follows from Theorem \ref{Main Unitary Thm}
that $U_{n+1}$ is unitary and
\begin{equation}\label{unitary-reflection-preliminary}
\begin{aligned}
U_j=\tilde{U}_{n+1-j}^*U_{n+1},\quad
\tilde{U}_j=U_{n+1-j}^*U_{n+1},
\end{aligned}
\quad 1\leq j\leq n.
\end{equation}
We now establish the assertions of the lemma.

\medskip
\noindent
$(1)$.
Since $\mathcal{H}$ is invariant under $U_{n+1}$
and
\(
P=V_{n+1}=U_{n+1}|_{\mathcal{H}},
\)
the unitarity of $U_{n+1}$ implies that
\[
\|Ph\|
=
\|U_{n+1}h\|
=
\|h\|,
\quad h\in\mathcal{H}.
\]
Consequently,
\(
P^*P=I_{\mathcal{H}}.
\)
Thus $P$ is an isometry.

\medskip
\noindent
$(2)$.
Let $p$ be a polynomial in $2n+1$ variables.
Since $\mathcal{H}$ is a common invariant
subspace for the components of $\mathbf{U}$,
we have
\(
p(\mathbf{V})
=
p(\mathbf{U})|_{\mathcal{H}}.
\)
In particular,
\(
\|p(\mathbf{V})\|
\leq
\|p(\mathbf{U})\|.
\)
Moreover, since $\mathbf{U}$ is a commuting
normal tuple with
\(
\sigma_{\mathbf{U}}(\mathbf{U})\subseteq bG_{1,n},
\)
the continuous joint functional calculus gives
\[
\begin{aligned}
\|p(\mathbf{V})\|
&\leq \|p(\mathbf{U})\|\\
&=
\max_{\boldsymbol{\zeta}\in
\sigma_T(\mathbf{U})}
|p(\boldsymbol{\zeta})|\\
&\leq
\max_{\boldsymbol{\zeta}\in bG_{1,n}}
|p(\boldsymbol{\zeta})|\\
&\leq
\sup_{\boldsymbol{\zeta}\in\Gamma_{1,n}}
|p(\boldsymbol{\zeta})|.
\end{aligned}
\]
Therefore,
\begin{equation}\label{isometry-polynomial-bound}
\|p(\mathbf{V})\|
\leq
\|p\|_{\infty,\Gamma_{1,n}}
\end{equation}
for every polynomial $p$ in $2n+1$ variables.
Since $\Gamma_{1,n}$ is polynomially convex,
the polynomial characterization of spectral
sets established earlier yields
\(
\sigma_{\mathbf{V}}(\mathbf{V})\subseteq\Gamma_{1,n}.
\)
Furthermore, every rational function having no
poles on $\Gamma_{1,n}$ can be approximated
uniformly on $\Gamma_{1,n}$ by polynomials.
Consequently, \eqref{isometry-polynomial-bound}
extends to
\(
\|f(\mathbf{V})\|
\leq
\|f\|_{\infty,\Gamma_{1,n}}
\)
for every rational function $f$ having no poles
on $\Gamma_{1,n}$.
Hence $\Gamma_{1,n}$ is a spectral set for
$\mathbf{V}$, proving that $\mathbf{V}$ is a
$\Gamma_{1,n}$-contraction.

\medskip
\noindent
$(3)$.
We recall that the projection of $\Gamma_{1,n}$
onto its denominator coordinates is contained
in $\Gamma_n$. More precisely, if
\[
(\mathbf{x},\mathbf{y})
=
(x_1,\ldots,x_{n+1},y_1,\ldots,y_n)
\in\Gamma_{1,n},
\]
then
\(
\mathbf{y}=(y_1,\ldots,y_n)\in\Gamma_n.
\)
Let $q\in\mathbb{C}[z_1,\ldots,z_n]$ and define
the polynomial $p$ in $2n+1$ variables by
\(
p(\mathbf{x},\mathbf{y})=q(\mathbf{y}).
\)
Then
\[
p(\mathbf{V})
=
q(\tilde{V}_1,\ldots,\tilde{V}_n)
=
q(Y).
\]
Since $\mathbf{V}$ is a $\Gamma_{1,n}$-contraction,
we obtain
\[
\begin{aligned}
\|q(Y)\|
&=
\|p(\mathbf{V})\|\\
&\leq
\sup_{(\mathbf{x},\mathbf{y})\in\Gamma_{1,n}}
|q(\mathbf{y})|\\
&\leq
\sup_{\mathbf{y}\in\Gamma_n}|q(\mathbf{y})|.
\end{aligned}
\]
Thus
\begin{equation}\label{isometry-denominator-bound}
\|q(Y)\|
\leq
\|q\|_{\infty,\Gamma_n}
\end{equation}
for every polynomial $q$ in $n$ variables.
To verify the joint spectral inclusion, let
$\boldsymbol{\lambda}\in\sigma_T(Y)$.
By the Taylor spectral mapping theorem,
\(
q(\boldsymbol{\lambda})
\in\sigma(q(Y)).
\)
It follows from \eqref{isometry-denominator-bound}
that
\[
\begin{aligned}
|q(\boldsymbol{\lambda})|
&\leq r(q(Y))\\
&\leq \|q(Y)\|\\
&\leq
\sup_{\mathbf{y}\in\Gamma_n}|q(\mathbf{y})|.
\end{aligned}
\]
Since this inequality holds for every polynomial
$q$, we conclude that
\(
\boldsymbol{\lambda}\in\widehat{\Gamma_n}.
\)
As
$\Gamma_n$ is polynomially convex. Hence
\(
\widehat{\Gamma_n}=\Gamma_n,
\)
and therefore
\(
\sigma_Y(Y)\subseteq\Gamma_n.
\)
Using polynomial approximation of rational
functions on $\Gamma_n$, we obtain
\(
\|g(Y)\|
\leq
\|g\|_{\infty,\Gamma_n}
\)
for every rational function $g$ having no poles
on $\Gamma_n$.
Consequently, $\Gamma_n$ is a spectral set for
$Y$, that is, $Y$ is a $\Gamma_n$-contraction.

\medskip
\noindent
$(4)$.
We now establish the reflection identities for
the restricted tuple $\mathbf{V}$.
Since $\mathcal{H}$ is invariant under every
component of $\mathbf{U}$, the restriction
identities \eqref{isometry-unitary-restriction}
give
\begin{equation}\label{isometry-adjoint-compression}
\begin{aligned}
V_j^*
=
P_{\mathcal{H}}U_j^*|_{\mathcal{H}},
~1\leq j\leq n+1,~
\tilde{V}_j^*
=
P_{\mathcal{H}}\tilde{U}_j^*|_{\mathcal{H}},~
1\leq j\leq n.
\end{aligned}
\end{equation}
Fix $j\in\{1,\ldots,n\}$ and let
$h\in\mathcal{H}$. By
\eqref{unitary-reflection-preliminary},
\(
U_j=\tilde{U}_{n+1-j}^*U_{n+1}.
\)
Consequently,
\[
\begin{aligned}
V_jh
&=
P_{\mathcal{H}}U_jh\\
&=
P_{\mathcal{H}}
\tilde{U}_{n+1-j}^*U_{n+1}h\\
&=
P_{\mathcal{H}}
\tilde{U}_{n+1-j}^*V_{n+1}h.
\end{aligned}
\]
Since $V_{n+1}h\in\mathcal{H}$, it follows from
\eqref{isometry-adjoint-compression} that
\(
V_jh
=
\tilde{V}_{n+1-j}^*V_{n+1}h.
\)
As $h\in\mathcal{H}$ was arbitrary, we obtain
\begin{equation}\label{first-isometry-reflection}
V_j=\tilde{V}_{n+1-j}^*V_{n+1},
\quad 1\leq j\leq n.
\end{equation}
Similarly, using the identity
\(
\tilde{U}_j=U_{n+1-j}^*U_{n+1},
\)
we obtain
\[
\begin{aligned}
\tilde{V}_jh
&=
P_{\mathcal{H}}\tilde{U}_jh\\
&=
P_{\mathcal{H}}
U_{n+1-j}^*U_{n+1}h\\
&=
P_{\mathcal{H}}
U_{n+1-j}^*V_{n+1}h\\
&=
V_{n+1-j}^*V_{n+1}h.
\end{aligned}
\]
Therefore,
\begin{equation}\label{second-isometry-reflection}
\tilde{V}_j=V_{n+1-j}^*V_{n+1},
\quad 1\leq j\leq n.
\end{equation}
Combining \eqref{first-isometry-reflection}
and \eqref{second-isometry-reflection}, we obtain
\[
V_j=\tilde{V}_{n+1-j}^*V_{n+1},
\quad
\tilde{V}_j=V_{n+1-j}^*V_{n+1},
\quad 1\leq j\leq n.
\]
In terms of the notation
\(
A_j=V_j,
B_j=\tilde{V}_{n+1-j},
P=V_{n+1},
\)
these identities can be written as
\[
A_j=B_j^*P,\quad B_j=A_j^*P,
\quad 1\leq j\leq n.
\]
This establishes the desired reflection identities.

\medskip
\noindent
$(5)$.
We finally establish the complete spectral-set
property of $\Gamma_{1,n}$ for $\mathbf{V}$.
Let $m\geq1$ and let
\(
Q=[q_{ij}]_{i,j=1}^{m}
\)
be an $m\times m$ matrix-valued polynomial in
$2n+1$ variables.
The common invariance of $\mathcal{H}$ under
the components of $\mathbf{U}$ implies that
$\mathcal{H}^{\oplus m}$ is invariant under
$Q(\mathbf{U})$. Moreover,
\(
Q(\mathbf{V})
=
Q(\mathbf{U})|_{\mathcal{H}^{\oplus m}}.
\)
Consequently,
\(
\|Q(\mathbf{V})\|
\leq
\|Q(\mathbf{U})\|.
\)
Since $\mathbf{U}$ is a commuting normal tuple,
the matrix-valued continuous joint functional
calculus gives
\[
\begin{aligned}
\|Q(\mathbf{V})\|
&\leq
\|Q(\mathbf{U})\|\\
&=
\max_{\boldsymbol{\zeta}\in
\sigma_T(\mathbf{U})}
\|Q(\boldsymbol{\zeta})\|_{\mathcal{M}_m}\\
&\leq
\max_{\boldsymbol{\zeta}\in bG_{1,n}}
\|Q(\boldsymbol{\zeta})\|_{\mathcal{M}_m}\\
&\leq
\sup_{\boldsymbol{\zeta}\in\Gamma_{1,n}}
\|Q(\boldsymbol{\zeta})\|_{\mathcal{M}_m}.
\end{aligned}
\]
Thus
\begin{equation}\label{isometry-complete-polynomial-bound}
\|Q(\mathbf{V})\|
\leq
\|Q\|_{\infty,\Gamma_{1,n}}
\end{equation}
for every matrix-valued polynomial $Q$ and
every $m\geq1$.
Now let
\(
F=[f_{ij}]_{i,j=1}^{m}
\)
be an $m\times m$ matrix-valued rational function
having no poles on $\Gamma_{1,n}$.
Since $\Gamma_{1,n}$ is polynomially convex,
the Oka--Weil approximation theorem, applied
entrywise, yields a sequence of matrix-valued
polynomials $\{Q_k\}_{k\geq1}$ such that
\[
\lim_{k\to\infty}
\|Q_k-F\|_{\infty,\Gamma_{1,n}}=0.
\]
By the continuity of the rational functional
calculus, applied entrywise, we have
\[
Q_k(\mathbf{V})\longrightarrow F(\mathbf{V})
\]
in the operator norm.
Passing to the limit in
\eqref{isometry-complete-polynomial-bound},
we obtain
\(
\|F(\mathbf{V})\|
\leq
\|F\|_{\infty,\Gamma_{1,n}}.
\)
Since $m\geq1$ was arbitrary, the rational
functional calculus associated with $\mathbf{V}$
is completely contractive.
Therefore, $\Gamma_{1,n}$ is a complete spectral
set for $\mathbf{V}$.
This completes the proof.
\end{proof}
The preceding lemma shows that the existence of
a $\Gamma_{1,n}$-unitary extension imposes strong
algebraic and spectral restrictions on a
$\Gamma_{1,n}$-isometry.
Among these properties, the paired reflection
identities
\[
A_j=B_j^*P,\quad B_j=A_j^*P,
\quad 1\leq j\leq n,
\]
are particularly significant. Indeed, although
commutativity with the distinguished isometry
$P$ ensures the invariance of its unitary
summand under the remaining components, it does
not, in general, ensure the corresponding
reducing property.
As we shall see in the following subsection,
the reflection identities provide precisely
the additional relations required to establish
that both canonical subspaces in the classical
Wold decomposition of $P$ reduce every component
of $\mathbf{V}$. This leads to a simultaneous
Wold decomposition of the entire
$\Gamma_{1,n}$-isometry.	
The classical Wold decomposition theorem asserts that
every isometry admits a unique orthogonal decomposition
into a unitary operator and a pure isometry. In the
context of a $\Gamma_{1,n}$-isometry, the distinguished
component $P=V_{n+1}$ therefore determines two canonical
reducing subspaces of the underlying Hilbert space.
For a commuting tuple, however, the Wold decomposition
of one of its components does not, in general, induce
a simultaneous reducing decomposition of the entire
tuple. Indeed, although commutativity with an isometry
ensures the invariance of its unitary summand, it does
not necessarily ensure the invariance of the orthogonal
complement of that summand.
The distinctive feature of a $\Gamma_{1,n}$-isometry
is that its remaining components occur in pairs
satisfying the reflection identities established in
Lemma \ref{isometry-preliminary}. These relations impose additional restrictions on
the off-diagonal blocks of the components of
$\mathbf{V}$ relative to the classical Wold
decomposition of $P$. We shall demonstrate that
commutativity with $P$ forces the blocks mapping
the unitary summand into the pure isometric summand
to vanish, whereas the reflection identities force
the blocks in the opposite direction to vanish.
Consequently, the canonical Wold subspaces of the
distinguished isometry reduce every component of
$\mathbf{V}$. This observation enables us to lift
the classical one-variable Wold decomposition to
a simultaneous decomposition of the entire
$\Gamma_{1,n}$-isometry.
The resulting decomposition separates a
$\Gamma_{1,n}$-isometry into two structurally
different parts: a $\Gamma_{1,n}$-unitary, which
can be described through the joint spectral
theorem, and a pure $\Gamma_{1,n}$-isometry,
which admits a Hardy-space functional model.
The following theorem establishes this canonical
decomposition, together with its uniqueness and
maximality properties.

\begin{thm}\label{Wold Decomposition}
Let
\(
\mathbf{V}
=
(V_1,\ldots,V_{n+1},
\tilde{V}_1,\ldots,\tilde{V}_n)
\)
be a $\Gamma_{1,n}$-isometry on a Hilbert space
$\mathcal{H}$. Set
\[
P=V_{n+1},\quad
A_j=V_j,\quad
B_j=\tilde{V}_{n+1-j},
\quad 1\leq j\leq n.
\]
Then there exists a unique orthogonal decomposition
\(
\mathcal{H}=\mathcal{H}_u\oplus\mathcal{H}_p
\)
satisfying the following properties:
\begin{enumerate}
    \item Both $\mathcal{H}_u$ and $\mathcal{H}_p$
    are common reducing subspaces of every
    component of $\mathbf{V}$.

    \item The restricted tuple
    \(
    \begin{aligned}
    \mathbf{V}_u
    =\big(
    V_1|_{\mathcal{H}_u},\ldots,
    V_{n+1}|_{\mathcal{H}_u},\tilde{V}_1|_{\mathcal{H}_u},\ldots,
    \tilde{V}_n|_{\mathcal{H}_u}
    \big)
    \end{aligned}
    \)
    is a $\Gamma_{1,n}$-unitary.

    \item The restricted tuple
    \(
    \begin{aligned}
    \mathbf{V}_p
    =\big(
    V_1|_{\mathcal{H}_p},\ldots,
    V_{n+1}|_{\mathcal{H}_p},\tilde{V}_1|_{\mathcal{H}_p},\ldots,
    \tilde{V}_n|_{\mathcal{H}_p}
    \big)
    \end{aligned}
    \)
    is a pure $\Gamma_{1,n}$-isometry.

    \item The subspace $\mathcal{H}_u$ is the
    largest common reducing subspace of
    $\mathbf{V}$ on which the restricted tuple
    is a $\Gamma_{1,n}$-unitary.

    \item The subspaces $\mathcal{H}_u$ and
    $\mathcal{H}_p$ are determined entirely
    by the distinguished component $P$.
    More precisely,
    \begin{equation}\label{wold-explicit-subspaces}
    \mathcal{H}_u
    =
    \bigcap_{m=0}^{\infty}P^m\mathcal{H},
    \qquad
    \mathcal{H}_p
    =
    \bigoplus_{m=0}^{\infty}P^m\ker P^*.
    \end{equation}
\end{enumerate}
In particular,
\(
\mathbf{V}=\mathbf{V}_u\oplus\mathbf{V}_p.
\)
Either of the two summands is allowed to be trivial.
\end{thm}

\begin{proof}
Since $\mathbf{V}$ is a $\Gamma_{1,n}$-isometry,
it follows from Lemma \ref{isometry-preliminary}
that the distinguished component $P=V_{n+1}$
is an isometry and that
\begin{equation}\label{wold-reflection-identities}
A_j=B_j^*P,\quad
B_j=A_j^*P,
\quad 1\leq j\leq n.
\end{equation}
Moreover, $\mathbf{V}$ is a $\Gamma_{1,n}$-contraction.
We shall establish the desired decomposition
in several steps. Since $P$ is an isometry, by the classical Wold
decomposition theorem \cite{sz}, there exists
a unique orthogonal decomposition
\(
\mathcal{H}
=
\mathcal{H}_u\oplus\mathcal{H}_p
\)
such that both $\mathcal{H}_u$ and $\mathcal{H}_p$
reduce $P$, and
\[
P=
\begin{bmatrix}
P_u&0\\
0&P_p
\end{bmatrix},
\]
where
\(
P_u=P|_{\mathcal{H}_u}
\)
is a unitary operator and
\(
P_p=P|_{\mathcal{H}_p}
\)
is a pure isometry.
Recall that the purity of $P_p$ is equivalent to
\begin{equation}\label{pure-isometry-range}
\bigcap_{m=0}^{\infty}
P_p^m\mathcal{H}_p
=
\{0\}.
\end{equation}
Equivalently,
\(
P_p^{*m}\longrightarrow 0
\)
in the strong operator topology as $m\to\infty$.
Our first objective is to establish that the
canonical reducing subspaces of $P$ also reduce
all the remaining components of $\mathbf{V}$.
Fix $j\in\{1,\ldots,n\}$. Relative to the
orthogonal decomposition
\(
\mathcal{H}
=
\mathcal{H}_u\oplus\mathcal{H}_p,
\)
write
\[
A_j=
\begin{bmatrix}
A_{11}^{(j)}&A_{12}^{(j)}\\
A_{21}^{(j)}&A_{22}^{(j)}
\end{bmatrix}\quad \text{
and}
\quad
B_j=
\begin{bmatrix}
B_{11}^{(j)}&B_{12}^{(j)}\\
B_{21}^{(j)}&B_{22}^{(j)}
\end{bmatrix}.
\]
Here
\(
\begin{aligned}
A_{11}^{(j)},B_{11}^{(j)}
\in\mathcal{B}(\mathcal{H}_u),
A_{12}^{(j)},B_{12}^{(j)}
\in\mathcal{B}(\mathcal{H}_p,\mathcal{H}_u),
A_{21}^{(j)},B_{21}^{(j)}
\in\mathcal{B}(\mathcal{H}_u,\mathcal{H}_p),
A_{22}^{(j)},B_{22}^{(j)}
\in\mathcal{B}(\mathcal{H}_p).
\end{aligned}
\)
Since $\mathbf{V}$ is a commuting tuple,
each of $A_j$ and $B_j$ commutes with $P$.
Consequently,
\(
A_jP=PA_j,\qquad B_jP=PB_j.
\)
Expanding the first identity with respect to
the above orthogonal decomposition, we obtain
\[
\begin{bmatrix}
A_{11}^{(j)}P_u&A_{12}^{(j)}P_p\\
A_{21}^{(j)}P_u&A_{22}^{(j)}P_p
\end{bmatrix}
=
\begin{bmatrix}
P_uA_{11}^{(j)}&P_uA_{12}^{(j)}\\
P_pA_{21}^{(j)}&P_pA_{22}^{(j)}
\end{bmatrix}.
\]
Comparing the corresponding off-diagonal entries
gives
\begin{equation}\label{wold-A-intertwining}
\begin{aligned}
A_{12}^{(j)}P_p=P_uA_{12}^{(j)},
A_{21}^{(j)}P_u=P_pA_{21}^{(j)}.
\end{aligned}
\end{equation}
Similarly, the identity $B_jP=PB_j$ yields
\begin{equation}\label{wold-B-intertwining}
\begin{aligned}
B_{12}^{(j)}P_p=P_uB_{12}^{(j)},
B_{21}^{(j)}P_u=P_pB_{21}^{(j)}.
\end{aligned}
\end{equation}
Thus the off-diagonal blocks of $A_j$ and $B_j$
satisfy intertwining relations between the unitary
operator $P_u$ and the pure isometry $P_p$.
We first show that
\(
A_{21}^{(j)}=0=B_{21}^{(j)},
 1\leq j\leq n.
\)
By \eqref{wold-A-intertwining},
\(
A_{21}^{(j)}P_u=P_pA_{21}^{(j)}.
\)
Since $P_u$ is unitary, right multiplication
by $P_u^*$ gives
\(
A_{21}^{(j)}
=
P_pA_{21}^{(j)}P_u^*.
\)
Iterating this identity, we obtain
\begin{equation}\label{wold-iteration-A}
A_{21}^{(j)}
=
P_p^mA_{21}^{(j)}P_u^{*m},
\quad m\geq1.
\end{equation}
Let $h\in\mathcal{H}_u$. It follows from
\eqref{wold-iteration-A} that
\[
A_{21}^{(j)}h
=
P_p^mA_{21}^{(j)}P_u^{*m}h
\in P_p^m\mathcal{H}_p
\]
for every positive integer $m$.
Consequently,
\[
A_{21}^{(j)}h
\in
\bigcap_{m=0}^{\infty}
P_p^m\mathcal{H}_p.
\]
By \eqref{pure-isometry-range}, the intersection
on the right-hand side is trivial. Therefore,
\(
A_{21}^{(j)}h=0.
\)
Since $h\in\mathcal{H}_u$ was arbitrary,
we conclude that
\(
A_{21}^{(j)}=0.
\)
Applying the same argument to the identity
\(
B_{21}^{(j)}P_u=P_pB_{21}^{(j)}
\)
in \eqref{wold-B-intertwining}, we obtain
\(
B_{21}^{(j)}=0.
\)
Hence the block operator representations of
$A_j$ and $B_j$ reduce to
\begin{equation}\label{wold-upper-triangular}
A_j=
\begin{bmatrix}
A_{11}^{(j)}&A_{12}^{(j)}\\
0&A_{22}^{(j)}
\end{bmatrix},
\qquad
B_j=
\begin{bmatrix}
B_{11}^{(j)}&B_{12}^{(j)}\\
0&B_{22}^{(j)}
\end{bmatrix}.
\end{equation}
This establishes that $\mathcal{H}_u$ is invariant
under every component of $\mathbf{V}$.
We emphasize that this conclusion follows solely
from the commutativity of the tuple with the
distinguished isometry $P$. To establish the
corresponding reducing property, however, we
must also show that the upper-right blocks vanish.
For this purpose, the reflection identities
\eqref{wold-reflection-identities} play a crucial
role.
By \eqref{wold-reflection-identities},
\(
A_j=B_j^*P.
\)
Using the block operator representations in
\eqref{wold-upper-triangular}, we obtain
\[
\begin{aligned}
\begin{bmatrix}
A_{11}^{(j)}&A_{12}^{(j)}\\
0&A_{22}^{(j)}
\end{bmatrix}
&=
\begin{bmatrix}
B_{11}^{(j)*}&0\\
B_{12}^{(j)*}&B_{22}^{(j)*}
\end{bmatrix}
\begin{bmatrix}
P_u&0\\
0&P_p
\end{bmatrix}\\
&=
\begin{bmatrix}
B_{11}^{(j)*}P_u&0\\
B_{12}^{(j)*}P_u&B_{22}^{(j)*}P_p
\end{bmatrix}.
\end{aligned}
\]
Comparing the $(1,2)$ entries yields
\(
A_{12}^{(j)}=0.
\)
On the other hand, comparing the $(2,1)$ entries
gives
\(
B_{12}^{(j)*}P_u=0.
\)
Since $P_u$ is unitary, we obtain
\(
B_{12}^{(j)*}
=
B_{12}^{(j)*}P_uP_u^*
=
0.
\)
Consequently,
\(
B_{12}^{(j)}=0.
\)
Thus all the off-diagonal blocks of $A_j$ and
$B_j$ vanish, and hence
\begin{equation}\label{wold-block-diagonal}
A_j=
\begin{bmatrix}
A_{11}^{(j)}&0\\
0&A_{22}^{(j)}
\end{bmatrix},
\quad
B_j=
\begin{bmatrix}
B_{11}^{(j)}&0\\
0&B_{22}^{(j)}
\end{bmatrix}.
\end{equation}
Since $j\in\{1,\ldots,n\}$ was arbitrary, and
\(
A_j=V_j,
B_j=\tilde{V}_{n+1-j},
\)
it follows that both $\mathcal{H}_u$ and
$\mathcal{H}_p$ reduce
\(
V_1,\ldots,V_n,
\tilde{V}_1,\ldots,\tilde{V}_n.
\)
By construction, these subspaces also reduce
$P=V_{n+1}$.
Therefore, $\mathcal{H}_u$ and $\mathcal{H}_p$
are common reducing subspaces of every component
of $\mathbf{V}$.
This proves assertion $(1)$.

It also follows from \eqref{wold-reflection-identities}
and \eqref{wold-block-diagonal} that the reflection
identities are inherited by both restricted tuples.
More precisely,
\[
\begin{aligned}
A_{11}^{(j)}
&=B_{11}^{(j)*}P_u,
&
B_{11}^{(j)}
&=A_{11}^{(j)*}P_u,\\
A_{22}^{(j)}
&=B_{22}^{(j)*}P_p,
&
B_{22}^{(j)}
&=A_{22}^{(j)*}P_p,
\end{aligned}
\]
for every $1\leq j\leq n$.
Let
\(
\begin{aligned}
\mathbf{V}_u
=\big(
V_1|_{\mathcal{H}_u},\ldots,
V_{n+1}|_{\mathcal{H}_u},\tilde{V}_1|_{\mathcal{H}_u},\ldots,
\tilde{V}_n|_{\mathcal{H}_u}
\big).
\end{aligned}
\)
We shall show that $\mathbf{V}_u$ is a
$\Gamma_{1,n}$-unitary.
Since $\mathbf{V}$ is a $\Gamma_{1,n}$-contraction
and $\mathcal{H}_u$ is a common reducing subspace
of its components, for every polynomial $q$ in
$2n+1$ variables, we have
\(
q(\mathbf{V}_u)
=
q(\mathbf{V})|_{\mathcal{H}_u}.
\)
Consequently,
\[
\begin{aligned}
\|q(\mathbf{V}_u)\|
&\leq
\|q(\mathbf{V})\|\\
&\leq
\sup_{\boldsymbol{\zeta}\in\Gamma_{1,n}}
|q(\boldsymbol{\zeta})|.
\end{aligned}
\]
Since $\Gamma_{1,n}$ is polynomially convex,
the polynomial characterization of spectral
sets established earlier implies that
$\mathbf{V}_u$ is a $\Gamma_{1,n}$-contraction.
Moreover, the distinguished component of
$\mathbf{V}_u$ is
\[
V_{n+1}|_{\mathcal{H}_u}
=
P|_{\mathcal{H}_u}
=
P_u,
\]
which is unitary.
Therefore, by the characterization of
$\Gamma_{1,n}$-unitaries established in
Theorem \ref{Main Unitary Thm}, we conclude
that $\mathbf{V}_u$ is a $\Gamma_{1,n}$-unitary.
This proves assertion $(2)$.

Let
\(
\begin{aligned}
\mathbf{V}_p
=\big(
V_1|_{\mathcal{H}_p},\ldots,
V_{n+1}|_{\mathcal{H}_p},\tilde{V}_1|_{\mathcal{H}_p},\ldots,
\tilde{V}_n|_{\mathcal{H}_p}
\big).
\end{aligned}
\)
We first establish that $\mathbf{V}_p$ is a
$\Gamma_{1,n}$-isometry.
Since $\mathbf{V}$ is a $\Gamma_{1,n}$-isometry,
there exist a Hilbert space
$\mathcal{K}\supseteq\mathcal{H}$ and a
$\Gamma_{1,n}$-unitary
\(
\mathbf{U}
=
(U_1,\ldots,U_{n+1},
\tilde{U}_1,\ldots,\tilde{U}_n)
\)
on $\mathcal{K}$ such that $\mathcal{H}$ is
invariant under every component of $\mathbf{U}$
and
\(
\mathbf{V}=\mathbf{U}|_{\mathcal{H}}.
\)
Since $\mathcal{H}_p$ reduces every component
of $\mathbf{V}$, for every $h\in\mathcal{H}_p$,
we have
\[
U_jh=V_jh\in\mathcal{H}_p,
\quad 1\leq j\leq n+1,
\quad\text{
and}\quad
\tilde{U}_jh
=
\tilde{V}_jh
\in\mathcal{H}_p,
\quad 1\leq j\leq n.
\]
Thus $\mathcal{H}_p$ is a common invariant
subspace of every component of $\mathbf{U}$.
Furthermore,
\(
\mathbf{V}_p
=
\mathbf{U}|_{\mathcal{H}_p}.
\)
It follows directly from the definition that
$\mathbf{V}_p$ is a $\Gamma_{1,n}$-isometry.
On the other hand, its distinguished component is
\[
V_{n+1}|_{\mathcal{H}_p}
=
P|_{\mathcal{H}_p}
=
P_p.
\]
By the classical Wold decomposition, $P_p$ is
a pure isometry. In particular,
\(
P_p^{*m}\longrightarrow0
\)
in the strong operator topology as $m\to\infty$.
Therefore, $\mathbf{V}_p$ is a pure
$\Gamma_{1,n}$-isometry.
This proves assertion $(3)$.

Let $\mathcal{M}$ be a common reducing subspace
of every component of $\mathbf{V}$ such that
\(
\mathbf{V}|_{\mathcal{M}}
\)
is a $\Gamma_{1,n}$-unitary.
By Theorem \ref{Main Unitary Thm}, the
distinguished component
\(
P|_{\mathcal{M}}
\)
is unitary.
Consequently, for every positive integer $m$,
\(
P^m\mathcal{M}=\mathcal{M}.
\)
Since $\mathcal{M}\subseteq\mathcal{H}$, it
follows that
\[
\mathcal{M}
=
P^m\mathcal{M}
\subseteq P^m\mathcal{H},
\quad m\geq0.
\]
Therefore,
\(
\mathcal{M}
\subseteq
\bigcap_{m=0}^{\infty}P^m\mathcal{H}.
\)
By the classical Wold decomposition,
\(
\mathcal{H}_u
=
\bigcap_{m=0}^{\infty}P^m\mathcal{H}.
\)
Hence
\(
\mathcal{M}\subseteq\mathcal{H}_u.
\)
Since $\mathcal{H}_u$ is itself a common
reducing subspace of $\mathbf{V}$ on which
the restricted tuple is a $\Gamma_{1,n}$-unitary,
it follows that $\mathcal{H}_u$ is the largest
such subspace.
This proves assertion $(4)$.

The classical Wold decomposition gives
\(
\mathcal{H}_u
=
\bigcap_{m=0}^{\infty}P^m\mathcal{H}.
\)
To describe the pure isometric summand, set
\(
\mathcal{E}=\ker P^*.
\)
Since $P$ is an isometry,
\(
\mathcal{E}
=
\mathcal{H}\ominus P\mathcal{H}.
\)
We first observe that the subspaces
\(
\mathcal{E},
P\mathcal{E},
P^2\mathcal{E},\ldots
\)
are mutually orthogonal.
Indeed, let $e,f\in\mathcal{E}$ and suppose
that $m>k\geq0$. Since $P$ is an isometry,
\[
\begin{aligned}
\langle P^me,P^kf\rangle
&=
\langle P^{m-k}e,f\rangle\\
&=
\langle e,P^{*(m-k)}f\rangle\\
&=0,
\end{aligned}
\]
because $f\in\ker P^*$.
Furthermore, for every positive integer $m$,
the telescoping identity
\[
I-P^mP^{*m}
=
\sum_{k=0}^{m-1}
P^k(I-PP^*)P^{*k}
\]
holds.
Since $I-PP^*$ is the orthogonal projection
onto $\mathcal{E}$, we obtain
\[
\mathcal{H}\ominus P^m\mathcal{H}
=
\bigoplus_{k=0}^{m-1}P^k\mathcal{E}.
\]
Taking the closed linear span over all positive
integers $m$ yields
\[
\mathcal{H}\ominus
\bigcap_{m=0}^{\infty}P^m\mathcal{H}
=
\bigoplus_{k=0}^{\infty}P^k\mathcal{E}.
\]
Since
\(
\mathcal{H}_p
=
\mathcal{H}\ominus\mathcal{H}_u,
\)
we conclude that
\[
\mathcal{H}_p
=
\bigoplus_{k=0}^{\infty}P^k\ker P^*.
\]
Therefore,
\[
\mathcal{H}_u
=
\bigcap_{m=0}^{\infty}P^m\mathcal{H},
\qquad
\mathcal{H}_p
=
\bigoplus_{m=0}^{\infty}P^m\ker P^*.
\]
This proves assertion $(5)$.

Suppose that
\(
\mathcal{H}
=
\mathcal{M}_u\oplus\mathcal{M}_p
\)
is another orthogonal decomposition into common
reducing subspaces of $\mathbf{V}$ such that
\(
\mathbf{V}|_{\mathcal{M}_u}
\)
is a $\Gamma_{1,n}$-unitary and
\(
\mathbf{V}|_{\mathcal{M}_p}
\)
is a pure $\Gamma_{1,n}$-isometry.
Then
\(
P|_{\mathcal{M}_u}
\)
is unitary, whereas
\(
P|_{\mathcal{M}_p}
\)
is a pure isometry.
Consequently,
\[
P
=
P|_{\mathcal{M}_u}
\oplus
P|_{\mathcal{M}_p}
\]
is a Wold decomposition of the distinguished
isometry $P$.
By the uniqueness of the classical Wold
decomposition,
\[
\mathcal{M}_u=\mathcal{H}_u,
\qquad
\mathcal{M}_p=\mathcal{H}_p.
\]
Thus the simultaneous decomposition
\(
\mathbf{V}
=
\mathbf{V}_u\oplus\mathbf{V}_p
\)
is unique.
Finally, if $\mathbf{V}$ is a $\Gamma_{1,n}$-unitary,
then $P$ is unitary, and hence
\[
\mathcal{H}_u=\mathcal{H},
\quad
\mathcal{H}_p=\{0\}.
\]
Similarly, if $\mathbf{V}$ is a pure
$\Gamma_{1,n}$-isometry, then $P$ is pure,
and consequently,
\[
\mathcal{H}_u=\{0\},
\quad
\mathcal{H}_p=\mathcal{H}.
\]
This completes the proof.
\end{proof}
Theorem \ref{Wold Decomposition} shows that the
simultaneous reducing decomposition of a
$\Gamma_{1,n}$-isometry is determined entirely
by its distinguished component. In particular,
neither the choice of a normal boundary extension
nor the remaining components of the tuple enter
into the construction of the canonical reducing
subspaces.
It is therefore natural to identify the orthogonal
projections onto these subspaces directly in terms
of the distinguished isometry $P$. Such a description
will also enable us to identify the coefficient
space of the Hardy-space model associated with
the pure isometric summand.

\begin{cor}\label{wold-canonical-projections}
Let
\(
\mathbf{V}
=
(V_1,\ldots,V_{n+1},
\tilde{V}_1,\ldots,\tilde{V}_n)
\)
be a $\Gamma_{1,n}$-isometry on a Hilbert space
$\mathcal{H}$, and let $P=V_{n+1}$.
Let
\(
\mathcal{H}
=
\mathcal{H}_u\oplus\mathcal{H}_p
\)
be the canonical decomposition obtained in
Theorem \ref{Wold Decomposition}.
Then the following statements hold:
\begin{enumerate}
    \item The orthogonal projection onto
    $\mathcal{H}_u$ is given by
    \[
    Q_u
    =
    \operatorname{SOT}\!-\!\lim_{m\to\infty}
    P^mP^{*m}.
    \]

    \item The orthogonal projection onto
    $\mathcal{H}_p$ is given by
    \[
    \begin{aligned}
    Q_p
    &=
    I-Q_u\\
    &=
    \operatorname{SOT}\!-\!
    \sum_{m=0}^{\infty}
    P^mD_{P^*}^{\,2}P^{*m}.
    \end{aligned}
    \]

    \item Both $Q_u$ and $Q_p$ commute with
    every component of $\mathbf{V}$ and
    its adjoint.

    \item The wandering subspace associated
    with the pure isometric summand is
    \[
    \mathcal{E}
    =
    \ker P^*
    =
    \mathcal{D}_{P^*}.
    \]

    \item The multiplicity of the unilateral
    shift $P_p=P|_{\mathcal{H}_p}$ is
    $\dim\mathcal{D}_{P^*}$.
\end{enumerate}
\end{cor}

\begin{proof}
Since $P$ is an isometry, for every nonnegative
integer $m$, the operator $P^mP^{*m}$ is the
orthogonal projection onto the closed subspace
$P^m\mathcal{H}$.
Moreover,
\[
P^{m+1}\mathcal{H}
\subseteq P^m\mathcal{H},
\qquad m\geq0.
\]
Thus $\{P^mP^{*m}\}_{m\geq0}$ is a decreasing
sequence of orthogonal projections.
Consequently, it converges in the strong operator
topology to the orthogonal projection onto
\[
\bigcap_{m=0}^{\infty}P^m\mathcal{H}
=
\mathcal{H}_u.
\]
Hence
\[
Q_u
=
\operatorname{SOT}\!-\!\lim_{m\to\infty}
P^mP^{*m}.
\]
This proves $(1)$.

Since
\(
\mathcal{H}_p=\mathcal{H}\ominus\mathcal{H}_u,
\)
we have
\(
Q_p=I-Q_u.
\)
For every positive integer $N$, the telescoping
identity
\[
I-P^NP^{*N}
=
\sum_{m=0}^{N-1}
P^m(I-PP^*)P^{*m}
\]
holds.
Recalling that
\(
D_{P^*}^{\,2}=I-PP^*,
\)
and passing to the strong operator limit as
$N\to\infty$, we obtain
\[
Q_p
=
\operatorname{SOT}\!-\!
\sum_{m=0}^{\infty}
P^mD_{P^*}^{\,2}P^{*m}.
\]
This establishes $(2)$.

By Theorem \ref{Wold Decomposition}, both
$\mathcal{H}_u$ and $\mathcal{H}_p$ reduce
every component of $\mathbf{V}$.
Therefore, their corresponding orthogonal
projections commute with every component
and its adjoint. In particular,
\[
\begin{aligned}
Q_uV_j&=V_jQ_u,
&
Q_pV_j&=V_jQ_p,
&&1\leq j\leq n+1,\\
Q_u\tilde{V}_j&=\tilde{V}_jQ_u,
&
Q_p\tilde{V}_j&=\tilde{V}_jQ_p,
&&1\leq j\leq n.
\end{aligned}
\]
Taking adjoints gives the corresponding
commutation relations with the adjoint
operators. Thus $(3)$ follows.
Since $P$ is an isometry, $PP^*$ is the
orthogonal projection onto $P\mathcal{H}$.
Consequently,
\[
I-PP^*=P_{\ker P^*}.
\]
Since an orthogonal projection is its own
positive square root, we obtain
\[
D_{P^*}
=
(I-PP^*)^{1/2}
=
P_{\ker P^*}.
\]
Therefore,
\(
\mathcal{D}_{P^*}
=
\overline{\operatorname{Ran}D_{P^*}}
=
\ker P^*
=
\mathcal{E}.
\)
Moreover, by Theorem \ref{Wold Decomposition},
\[
\mathcal{H}_p
=
\bigoplus_{m=0}^{\infty}P^m\mathcal{E}.
\]
Thus $\mathcal{E}$ is the wandering subspace
of $P_p$. This proves $(4)$.
Finally, by the classical Wold representation,
$P_p$ is unitarily equivalent to the unilateral
shift $M_z$ on the vector-valued Hardy space
$H^2(\mathcal{E})$.
Since $\mathcal{E}=\mathcal{D}_{P^*}$, the
multiplicity of this unilateral shift is
\(
\dim\mathcal{E}
=
\dim\mathcal{D}_{P^*}.
\)
This proves $(5)$ and completes the proof.
\end{proof}
The preceding results demonstrate that the
structural analysis of a $\Gamma_{1,n}$-isometry
reduces naturally to the study of its unitary
and pure isometric summands.
While the unitary summand is governed by the
distinguished-boundary characterization of
$G_{1,n}$, the pure isometric summand is
governed by the unilateral shift structure
of its distinguished component.
In particular, the canonical identification
\[
\mathcal{H}_p
=
\bigoplus_{m=0}^{\infty}
P^m\mathcal{D}_{P^*}
\]
provides a natural realization of $\mathcal{H}_p$
as the vector-valued Hardy space
$H^2(\mathcal{D}_{P^*})$.
Under this realization, the remaining components
of the pure $\Gamma_{1,n}$-isometry become
multiplication operators with bounded analytic
operator-valued symbols. The reflection identities
impose additional algebraic restrictions on
these symbols.
These observations motivate the Hardy-space
functional model for pure $\Gamma_{1,n}$-isometries
developed in the subsequent section.
\subsection{Extension to the minimal unitary extension}
Having established the simultaneous Wold decomposition
of a $\Gamma_{1,n}$-isometry, we now turn to the
problem of constructing a normal boundary extension
of a commuting operator tuple whose distinguished
component is an isometry.
Suppose that the distinguished component $P$ is
an isometry, and let $U$ be its minimal unitary
extension on a Hilbert space
$\mathcal{K}\supseteq\mathcal{H}$.
Thus $\mathcal{H}$ is invariant under $U$,
\(
U|_{\mathcal{H}}=P,
\)
and the minimality of $U$ means that
\[
\mathcal{K}
=
\overline{\operatorname{span}}
\{U^{-m}h:h\in\mathcal{H},\ m\geq0\}.
\]
Since $\mathbf{V}$ is a commuting tuple, each of
its components belongs to the commutant of $P$.
In particular,
\[
A_jP=PA_j,\quad B_jP=PB_j,
\quad 1\leq j\leq n.
\]
A natural approach to extending the entire tuple
$\mathbf{V}$ is therefore to extend each of its
components to the minimal unitary extension space
$\mathcal{K}$ in such a way that the extended
operators commute with $U$.
More generally, for an operator
$A\in\mathcal{B}(\mathcal{H})$ commuting with $P$,
one is led to consider the extension formula
\[
\widetilde{A}(U^{-m}h)=U^{-m}Ah,
\quad h\in\mathcal{H},\quad m\geq0.
\]
To justify this construction, it is necessary
to establish that the definition is independent
of the representation of a vector as a backward
translate, that the resulting operator is bounded,
and that it extends uniquely to the entire space
$\mathcal{K}$.
Furthermore, in order to obtain a simultaneous
extension of the commuting tuple $\mathbf{V}$,
the extension procedure must preserve products,
commutativity and operator norms.
The following lemma establishes these properties
and provides the principal operator-theoretic
tool for constructing a canonical
$\Gamma_{1,n}$-unitary extension.

\begin{lem}\label{commutant-minimal-extension}
Let $P$ be an isometry on a Hilbert space
$\mathcal{H}$, and let $U$ be its minimal unitary
extension on a Hilbert space
$\mathcal{K}\supseteq\mathcal{H}$.
For every operator $A\in\mathcal{B}(\mathcal{H})$
satisfying
\(
AP=PA,
\)
there exists a unique operator
$\widetilde{A}\in\mathcal{B}(\mathcal{K})$ such that
\[
\widetilde{A}|_{\mathcal{H}}=A,
\quad
\widetilde{A}U=U\widetilde{A}.
\]
Moreover, the following statements hold:
\begin{enumerate}
    \item For every $h\in\mathcal{H}$ and $m\geq0$,
    \begin{equation}\label{minimal-extension-action}
    \widetilde{A}(U^{-m}h)=U^{-m}Ah.
    \end{equation}

    \item The extension preserves the operator norm,
    that is,
    \(
    \|\widetilde{A}\|=\|A\|.
    \)

    \item The mapping
    \[
    \Lambda:\{P\}'\longrightarrow\{U\}',
    \quad
    \Lambda(A)=\widetilde{A},
    \]
    is a unital isometric algebra homomorphism.

    \item If $A,B\in\{P\}'$ satisfy $AB=BA$,
    then
    \(
    \widetilde{A}\widetilde{B}
    =
    \widetilde{B}\widetilde{A}.
    \)

    \item The distinguished isometry $P$ is
    extended to $U$, that is,
    \(
    \Lambda(P)=U.
    \)
\end{enumerate}
\end{lem}

\begin{proof}
For every nonnegative integer $m$, set
\(
\mathcal{K}_m=U^{-m}\mathcal{H}.
\)
Since $\mathcal{H}$ is invariant under $U$,
we have
\(
U\mathcal{H}\subseteq\mathcal{H}.
\)
Consequently,
\(
\mathcal{H}\subseteq U^{-1}\mathcal{H}.
\)
Applying $U^{-m}$ to both sides yields
\(
\mathcal{K}_m\subseteq\mathcal{K}_{m+1},
 m\geq0.
\)
Thus
\(
\mathcal{K}_0\subseteq\mathcal{K}_1
\subseteq\mathcal{K}_2\subseteq\cdots
\)
is an increasing sequence of closed subspaces
of $\mathcal{K}$.
By the minimality of $U$, we have
\[
\mathcal{K}
=
\overline{\bigcup_{m=0}^{\infty}\mathcal{K}_m}.
\]
Set
\(
\mathcal{K}_{\mathrm{alg}}
=
\bigcup_{m=0}^{\infty}\mathcal{K}_m.
\)
Since the subspaces $\mathcal{K}_m$ form an
increasing sequence, $\mathcal{K}_{\mathrm{alg}}$
is a dense linear subspace of $\mathcal{K}$.
We shall establish the assertions of the lemma
in several steps. Define an operator $\widetilde{A}_0$ on
$\mathcal{K}_{\mathrm{alg}}$ by
\begin{equation}\label{extension-formula}
\widetilde{A}_0(U^{-m}h)=U^{-m}Ah,
\quad h\in\mathcal{H},\quad m\geq0.
\end{equation}
We first verify that $\widetilde{A}_0$ is
well-defined.
Suppose that a vector in $\mathcal{K}_{\mathrm{alg}}$
admits two representations
\[
U^{-m}h=U^{-k}g,
\quad h,g\in\mathcal{H}.
\]
Without loss of generality, assume that $k\geq m$.
Multiplying both sides by $U^k$, we obtain
\(
g=U^{k-m}h.
\)
Since $\mathcal{H}$ is invariant under $U$ and
$U|_{\mathcal{H}}=P$, it follows that
\(
g=P^{k-m}h.
\)
Using the commutativity of $A$ and $P$, we obtain
\[
Ag
=
AP^{k-m}h
=
P^{k-m}Ah.
\]
Consequently,
\[
\begin{aligned}
U^{-k}Ag
&=
U^{-k}P^{k-m}Ah\\
&=
U^{-k}U^{k-m}Ah\\
&=
U^{-m}Ah.
\end{aligned}
\]
Therefore, the definition in
\eqref{extension-formula} is independent of
the chosen representation of a vector in
$\mathcal{K}_{\mathrm{alg}}$. Let
\(
x=U^{-m}h,y=U^{-k}g
\)
be arbitrary elements of
$\mathcal{K}_{\mathrm{alg}}$, and let
$\alpha,\beta\in\mathbb{C}$.
Choose an integer $N\geq\max\{m,k\}$. Then
\[
x=U^{-N}P^{N-m}h,
\quad
y=U^{-N}P^{N-k}g.
\]
Hence
\[
\alpha x+\beta y
=
U^{-N}
\left(
\alpha P^{N-m}h+\beta P^{N-k}g
\right).
\]
By \eqref{extension-formula} and the
commutativity of $A$ and $P$, we have
\[
\begin{aligned}
\widetilde{A}_0(\alpha x+\beta y)
&=
U^{-N}A
\left(
\alpha P^{N-m}h+\beta P^{N-k}g
\right)\\
&=
\alpha U^{-N}P^{N-m}Ah
+
\beta U^{-N}P^{N-k}Ag\\
&=
\alpha U^{-m}Ah+\beta U^{-k}Ag\\
&=
\alpha\widetilde{A}_0x
+
\beta\widetilde{A}_0y.
\end{aligned}
\]
Thus $\widetilde{A}_0$ is a linear operator
on $\mathcal{K}_{\mathrm{alg}}$.
Let $x=U^{-m}h\in\mathcal{K}_{\mathrm{alg}}$.
Since $U$ is unitary, we have
\[
\begin{aligned}
\|\widetilde{A}_0x\|
&=
\|U^{-m}Ah\|\\
&=
\|Ah\|\\
&\leq
\|A\|\|h\|\\
&=
\|A\|\|U^{-m}h\|\\
&=
\|A\|\|x\|.
\end{aligned}
\]
Consequently, $\widetilde{A}_0$ is bounded on
the dense subspace $\mathcal{K}_{\mathrm{alg}}$.
It therefore admits a unique bounded extension
$\widetilde{A}$ to $\mathcal{K}$ satisfying
\(
\|\widetilde{A}\|\leq\|A\|.
\)
Moreover, taking $m=0$ in
\eqref{extension-formula}, we obtain
\(
\widetilde{A}h=Ah,
h\in\mathcal{H}.
\)
Thus
\(
\widetilde{A}|_{\mathcal{H}}=A.
\)
It follows that
\(
\|A\|\leq\|\widetilde{A}\|.
\)
Combining the two inequalities yields
\begin{equation}\label{minimal-extension-norm}
\|\widetilde{A}\|=\|A\|.
\end{equation}
This proves assertions $(1)$ and $(2)$.

We now establish that $\widetilde{A}$ commutes
with $U$.
Let $x=U^{-m}h\in\mathcal{K}_{\mathrm{alg}}$.
Then
\[
\begin{aligned}
\widetilde{A}U^{-1}x
&=
\widetilde{A}(U^{-(m+1)}h)\\
&=
U^{-(m+1)}Ah\\
&=
U^{-1}U^{-m}Ah\\
&=
U^{-1}\widetilde{A}x.
\end{aligned}
\]
Since $\mathcal{K}_{\mathrm{alg}}$ is dense in
$\mathcal{K}$ and both operators are bounded,
we conclude that
\[
\widetilde{A}U^{-1}
=
U^{-1}\widetilde{A}.
\]
As $U$ is invertible, this identity implies
\[
\widetilde{A}U=U\widetilde{A}.
\]
Hence $\widetilde{A}\in\{U\}'$.
Let $A,B\in\{P\}'$. For every $h\in\mathcal{H}$
and $m\geq0$, we have
\[
\begin{aligned}
\widetilde{A}\widetilde{B}(U^{-m}h)
&=
\widetilde{A}(U^{-m}Bh)\\
&=
U^{-m}ABh\\
&=
\widetilde{AB}(U^{-m}h).
\end{aligned}
\]
By the density of $\mathcal{K}_{\mathrm{alg}}$,
it follows that
\begin{equation}\label{extension-product}
\widetilde{AB}
=
\widetilde{A}\widetilde{B}.
\end{equation}
Similarly, for $\alpha,\beta\in\mathbb{C}$,
\[
\begin{aligned}
\widetilde{\alpha A+\beta B}(U^{-m}h)
&=
U^{-m}(\alpha A+\beta B)h\\
&=
\alpha\widetilde{A}(U^{-m}h)
+
\beta\widetilde{B}(U^{-m}h).
\end{aligned}
\]
Consequently,
\[
\widetilde{\alpha A+\beta B}
=
\alpha\widetilde{A}
+
\beta\widetilde{B}.
\]
Furthermore,
\(
\widetilde{I_{\mathcal{H}}}(U^{-m}h)
=
U^{-m}h,
\)
which implies that
\(
\widetilde{I_{\mathcal{H}}}
=
I_{\mathcal{K}}.
\)
Therefore, the mapping
\[
\Lambda:\{P\}'\longrightarrow\{U\}',
\quad
\Lambda(A)=\widetilde{A},
\]
is a unital algebra homomorphism.
By \eqref{minimal-extension-norm}, it is also
isometric. This proves assertion $(3)$.

In particular, if $AB=BA$, then
\[
\begin{aligned}
\widetilde{A}\widetilde{B}
&=
\widetilde{AB}\\
&=
\widetilde{BA}\\
&=
\widetilde{B}\widetilde{A}.
\end{aligned}
\]
Thus the extension procedure preserves
commutativity, proving assertion $(4)$.
Applying the extension procedure to $P$ itself,
we obtain
\[
\begin{aligned}
\Lambda(P)(U^{-m}h)
&=
U^{-m}Ph\\
&=
U^{-m}Uh\\
&=
U(U^{-m}h)
\end{aligned}
\]
for every $h\in\mathcal{H}$ and $m\geq0$.
By density,
\(
\Lambda(P)=U.
\)
This proves assertion $(5)$.

Suppose that $X\in\mathcal{B}(\mathcal{K})$
satisfies
\[
X|_{\mathcal{H}}=A,
\quad
XU=UX.
\]
Since $U$ is unitary, $X$ commutes with $U^{-m}$
for every nonnegative integer $m$.
Consequently, for every $h\in\mathcal{H}$,
\[
\begin{aligned}
X(U^{-m}h)
&=
U^{-m}Xh\\
&=
U^{-m}Ah\\
&=
\widetilde{A}(U^{-m}h).
\end{aligned}
\]
Thus $X$ and $\widetilde{A}$ agree on the dense
subspace $\mathcal{K}_{\mathrm{alg}}$ of
$\mathcal{K}$.
Since both operators are bounded, we conclude
that
\(
X=\widetilde{A}.
\)
This establishes the uniqueness of the extension
and completes the proof.
\end{proof}
The preceding lemma provides a canonical extension
procedure for every operator in the commutant of
an isometry. Since all the components of the
commuting tuple $\mathbf{V}$ belong to the
commutant of its distinguished component $P$,
we may apply this construction simultaneously
to all the components of $\mathbf{V}$.
The multiplicative nature of the extension
mapping ensures that the resulting tuple remains
commuting. Furthermore, the isometric nature
of this mapping ensures that the polynomial
spectral inequalities satisfied by the original
tuple are preserved by its extension.
The following corollary makes these observations
precise.
\begin{cor}\label{simultaneous-minimal-extension}
Let
\(
\mathbf{V}
=
(V_1,\ldots,V_{n+1},
\tilde{V}_1,\ldots,\tilde{V}_n)
\)
be a commuting $(2n+1)$-tuple of bounded operators
on a Hilbert space $\mathcal{H}$ such that
$P=V_{n+1}$ is an isometry.
Let $U$ be the minimal unitary extension of $P$
on a Hilbert space
$\mathcal{K}\supseteq\mathcal{H}$.
Then there exists a unique commuting tuple
\(
\mathbf{W}
=
(W_1,\ldots,W_{n+1},
\tilde{W}_1,\ldots,\tilde{W}_n)
\)
on $\mathcal{K}$ satisfying the following
properties:
\begin{enumerate}
    \item $\mathcal{H}$ is a common invariant
    subspace for every component of $\mathbf{W}$,
    and
    \(
    \mathbf{W}|_{\mathcal{H}}=\mathbf{V}.
    \)

    \item $W_{n+1}=U$.

    \item For every $h\in\mathcal{H}$ and $m\geq0$,
    \[
    \begin{aligned}
    W_j(U^{-m}h)
    &=
    U^{-m}V_jh,
    &&1\leq j\leq n+1,\\
    \tilde{W}_j(U^{-m}h)
    &=
    U^{-m}\tilde{V}_jh,
    &&1\leq j\leq n.
    \end{aligned}
    \]

    \item For every polynomial $q$ in $2n+1$
    variables,
    \[
    \|q(\mathbf{W})\|
    =
    \|q(\mathbf{V})\|.
    \]

    \item For every positive integer $r$ and
    every $r\times r$ matrix-valued polynomial
    $Q$ in $2n+1$ variables,
    \[
    \|Q(\mathbf{W})\|
    =
    \|Q(\mathbf{V})\|.
    \]

    \item If $\mathbf{V}$ is a
    $\Gamma_{1,n}$-contraction, then
    $\mathbf{W}$ is a $\Gamma_{1,n}$-unitary.
\end{enumerate}
\end{cor}

\begin{proof}
Let
\(
\Lambda:\{P\}'\longrightarrow\{U\}'
\)
be the unital isometric algebra homomorphism
obtained in Lemma
\ref{commutant-minimal-extension}. Since $\mathbf{V}$ is a commuting tuple,
all its components belong to $\{P\}'$.
Define
\[
W_j=\Lambda(V_j),
\quad 1\leq j\leq n+1,
\quad\text{
and}\quad
\tilde{W}_j=\Lambda(\tilde{V}_j),
\quad 1\leq j\leq n.
\]
Since $\Lambda$ preserves products and
commutativity, the tuple
\(
\mathbf{W}
=
(W_1,\ldots,W_{n+1},
\tilde{W}_1,\ldots,\tilde{W}_n)
\)
is commuting.
Moreover, by Lemma
\ref{commutant-minimal-extension},
\[
W_j|_{\mathcal{H}}=V_j,
\quad
\tilde{W}_j|_{\mathcal{H}}=\tilde{V}_j.
\]
Also,
\(
W_{n+1}
=
\Lambda(V_{n+1})
=
\Lambda(P)
=
U.
\)
The extension formulas follow directly from
\eqref{minimal-extension-action}. This proves
assertions $(1)$--$(3)$.

Let $q$ be a polynomial in $2n+1$ variables.
Since $\Lambda$ is a unital algebra homomorphism,
we obtain
\(
q(\mathbf{W})
=
\Lambda(q(\mathbf{V})).
\)
Using the isometric property of $\Lambda$,
we conclude that
\[
\|q(\mathbf{W})\|
=
\|\Lambda(q(\mathbf{V}))\|
=
\|q(\mathbf{V})\|.
\]
This proves assertion $(4)$.

To establish assertion $(5)$, let $r\geq1$
and let
\(
Q=[q_{ij}]_{i,j=1}^{r}
\)
be an $r\times r$ matrix-valued polynomial.
For every
\(
\boldsymbol{h}=(h_1,\ldots,h_r)
\in\mathcal{H}^{\oplus r}
\)
and $m\geq0$, the extension formula gives
\[
Q(\mathbf{W})
(U^{-m})^{\oplus r}\boldsymbol{h}
=
(U^{-m})^{\oplus r}
Q(\mathbf{V})\boldsymbol{h}.
\]
Since $(U^{-m})^{\oplus r}$ is unitary, we have
\[
\begin{aligned}
&\|Q(\mathbf{W})
(U^{-m})^{\oplus r}\boldsymbol{h}\|\\
&\qquad=
\|Q(\mathbf{V})\boldsymbol{h}\|\\
&\qquad\leq
\|Q(\mathbf{V})\|\|\boldsymbol{h}\|\\
&\qquad=
\|Q(\mathbf{V})\|
\|(U^{-m})^{\oplus r}\boldsymbol{h}\|.
\end{aligned}
\]
By the minimality of $U$, the subspace
\[
\bigcup_{m=0}^{\infty}
(U^{-m})^{\oplus r}\mathcal{H}^{\oplus r}
\]
is dense in $\mathcal{K}^{\oplus r}$.
Consequently,
\[
\|Q(\mathbf{W})\|
\leq
\|Q(\mathbf{V})\|.
\]
On the other hand, since $\mathcal{H}^{\oplus r}$
is invariant under $Q(\mathbf{W})$ and
\[
Q(\mathbf{W})|_{\mathcal{H}^{\oplus r}}
=
Q(\mathbf{V}),
\]
we have
\[
\|Q(\mathbf{V})\|
\leq
\|Q(\mathbf{W})\|.
\]
Combining the two inequalities gives
\[
\|Q(\mathbf{W})\|
=
\|Q(\mathbf{V})\|.
\]
This proves assertion $(5)$.

Finally, suppose that $\mathbf{V}$ is a
$\Gamma_{1,n}$-contraction.
Then for every polynomial $q$ in $2n+1$
variables, assertion $(4)$ gives
\[
\begin{aligned}
\|q(\mathbf{W})\|
&=
\|q(\mathbf{V})\|\\
&\leq
\sup_{\boldsymbol{\zeta}\in\Gamma_{1,n}}
|q(\boldsymbol{\zeta})|.
\end{aligned}
\]
Since $\Gamma_{1,n}$ is polynomially convex,
the polynomial characterization of spectral
sets implies that $\mathbf{W}$ is a
$\Gamma_{1,n}$-contraction.
Furthermore, its distinguished component
$W_{n+1}=U$ is unitary.
Therefore, by Theorem \ref{Main Unitary Thm},
$\mathbf{W}$ is a $\Gamma_{1,n}$-unitary.
This proves assertion $(6)$.
The uniqueness of $\mathbf{W}$ follows from
the uniqueness assertion in Lemma
\ref{commutant-minimal-extension}, applied
to each component of $\mathbf{V}$.
This completes the proof.
\end{proof}

The preceding corollary establishes that a
$\Gamma_{1,n}$-contraction whose distinguished
component is an isometry admits a canonical
$\Gamma_{1,n}$-unitary extension. An important feature of this construction is
that the ambient extension space is determined
entirely by the distinguished isometry $P$.
Indeed, no enlargement beyond the minimal
unitary extension space of $P$ is required.
Furthermore, the extension preserves all scalar
and matrix-valued polynomial norms. Consequently,
the construction is compatible with both the
spectral-set and complete spectral-set frameworks.
These observations provide the foundation for
the equivalent characterizations of
$\Gamma_{1,n}$-isometries established in the
following subsection.

The extension mapping constructed in
Lemma \ref{commutant-minimal-extension} preserves
products and commutation relations. However, since
the commutant of an isometry is not necessarily
self-adjoint, the preservation of relations involving
adjoints requires a separate argument.

In the present setting, the relevant relations
are precisely the paired reflection identities
associated with the distinguished boundary of
$G_{1,n}$.

The following lemma shows that these identities
persist under the passage from an isometry to its
minimal unitary extension.

\begin{lem}\label{extension-reflection-identities}
Let $P$ be an isometry on $\mathcal{H}$ and let
$U$ be its minimal unitary extension on
$\mathcal{K}\supseteq\mathcal{H}$.
Suppose that $A,B\in\{P\}'$ satisfy
\[
A=B^*P,\quad B=A^*P.
\]
Let $\widetilde A$ and $\widetilde B$ denote
their extensions obtained from
Lemma \ref{commutant-minimal-extension}.
Then
\[
\widetilde A=\widetilde B^*U,
\quad
\widetilde B=\widetilde A^*U.
\]
\end{lem}
\begin{proof}
Let
\(
\mathcal{K}_{\mathrm{alg}}
=
\bigcup_{m=0}^{\infty}U^{-m}\mathcal{H}.
\)
Fix $x,y\in\mathcal{K}_{\mathrm{alg}}$.
Since the subspaces $U^{-m}\mathcal{H}$ are
increasing, there exist a nonnegative integer
$N$ and vectors $h,k\in\mathcal{H}$ such that
\[
x=U^{-N}h,\quad y=U^{-N}k.
\]
Using the defining formula for $\widetilde A$
and the unitarity of $U$, we obtain
\[
\begin{aligned}
\langle\widetilde Ax,y\rangle
&=
\langle U^{-N}Ah,U^{-N}k\rangle\\
&=
\langle Ah,k\rangle\\
&=
\langle B^*Ph,k\rangle\\
&=
\langle Ph,Bk\rangle.
\end{aligned}
\]
On the other hand,
\[
\begin{aligned}
\langle\widetilde B^*Ux,y\rangle
&=
\langle Ux,\widetilde By\rangle\\
&=
\langle UU^{-N}h,U^{-N}Bk\rangle\\
&=
\langle Uh,Bk\rangle\\
&=
\langle Ph,Bk\rangle.
\end{aligned}
\]
Consequently,
\[
\langle
(\widetilde A-\widetilde B^*U)x,y
\rangle=0
\]
for all $x,y\in\mathcal{K}_{\mathrm{alg}}$.
By the density of $\mathcal{K}_{\mathrm{alg}}$
in $\mathcal{K}$, we conclude that
\(
\widetilde A=\widetilde B^*U.
\)
Applying the same argument to the identity
$B=A^*P$ gives
\(
\widetilde B=\widetilde A^*U.
\)
This completes the proof.
\end{proof}
\subsection{Minimal $\Gamma_{1,n}$-unitary extensions}

The preceding lemmas provide the ingredients
necessary to construct a $\Gamma_{1,n}$-unitary
extension of a commuting tuple whose distinguished
component is an isometry.
The essential observation is that the minimal
unitary extension of the distinguished isometry
provides a canonical ambient Hilbert space on
which all the remaining components can be extended
simultaneously.
The paired reflection identities ensure that the
extended components are normal, while the spectral-set
condition on the denominator tuple guarantees that
their joint spectrum belongs to the distinguished
boundary of $G_{1,n}$.
Thus the construction does not require an a priori
normal extension of the entire tuple. Rather,
the existence of such an extension follows from
the algebraic reflection identities and the
spectral-set condition on the denominator coordinates.
The following theorem establishes the existence
and uniqueness of this canonical extension.

\begin{thm}\label{minimal-gamma1n-unitary-extension}
Let
\(
\mathbf{V}
=
(V_1,\ldots,V_{n+1},\tilde{V}_1,\ldots,\tilde{V}_n)
\)
be a commuting $(2n+1)$-tuple of bounded operators
on a Hilbert space $\mathcal{H}$.
Suppose that
\begin{enumerate}
    \item $P=V_{n+1}$ is an isometry;

    \item the reflection identities
    \(
    V_j=\tilde{V}_{n+1-j}^*P,
    \tilde{V}_j=V_{n+1-j}^*P,
    1\leq j\leq n,
    \)
    hold;

    \item the denominator tuple
    \(
    Y=(\tilde{V}_1,\ldots,\tilde{V}_n)
    \)
    is a $\Gamma_n$-contraction.
\end{enumerate}
Let $U$ be the minimal unitary extension of $P$
on a Hilbert space $\mathcal{K}\supseteq\mathcal{H}$.
Then there exists a unique $\Gamma_{1,n}$-unitary
\(
\mathbf{W}
=
(W_1,\ldots,W_n,U,
\tilde{W}_1,\ldots,\tilde{W}_n)
\)
on $\mathcal{K}$ such that
$\mathcal{H}$ is invariant under every component
of $\mathbf{W}$ and
\(
\mathbf{W}|_{\mathcal{H}}
=
\mathbf{V}.
\)
Moreover, for every $h\in\mathcal{H}$ and $m\geq0$,
\begin{equation}\label{canonical-unitary-extension-formula}
\begin{aligned}
W_j(U^{-m}h)
=
U^{-m}V_jh,
\tilde{W}_j(U^{-m}h)
=
U^{-m}\tilde{V}_jh,
\quad 1\leq j\leq n.
\end{aligned}
\end{equation}
The extension is unique up to a unitary equivalence
fixing $\mathcal{H}$ when the minimal unitary
extension space of $P$ is allowed to vary.
\end{thm}

\begin{proof}
Let $U$ be the minimal unitary extension of $P$
on $\mathcal{K}\supseteq\mathcal{H}$.
By minimality,
\[
\mathcal{K}
=
\overline{\bigcup_{m=0}^{\infty}U^{-m}\mathcal{H}}.
\]
Since $\mathbf{V}$ is commuting, each of the
operators $V_j$ and $\tilde{V}_j$ commutes with $P$.
By Lemma \ref{commutant-minimal-extension}, there
exist unique bounded operators $W_j$
and $\tilde{W}_j$ on $\mathcal{K}$ satisfying
\[
W_j|_{\mathcal{H}}=V_j,
\quad
\tilde{W}_j|_{\mathcal{H}}=\tilde{V}_j,
\quad\text{
and}
\quad
W_jU=UW_j,
\quad
\tilde{W}_jU=U\tilde{W}_j.
\]
Moreover, these operators are given by
\eqref{canonical-unitary-extension-formula}.
Since the extension mapping preserves products
and commutation relations, the tuple
\(
\mathbf{W}
=
(W_1,\ldots,W_n,U,
\tilde{W}_1,\ldots,\tilde{W}_n)
\)
is commuting.
By hypothesis,
\(
V_j=\tilde{V}_{n+1-j}^*P,
\tilde{V}_{n+1-j}=V_j^*P.
\)
Applying Lemma \ref{extension-reflection-identities}
to each pair $(V_j,\tilde{V}_{n+1-j})$, we obtain
\begin{equation}\label{extended-reflection-identities}
W_j
=
\tilde{W}_{n+1-j}^*U,
\quad
\tilde{W}_{n+1-j}
=
W_j^*U.
\end{equation}
Equivalently,
\(
\tilde{W}_j
=
W_{n+1-j}^*U, 1\leq j\leq n.
\)
Fix $j\in\{1,\ldots,n\}$ and write
\(
A=W_j,
B=\tilde{W}_{n+1-j}.
\)
Then
\(
A=B^*U, B=A^*U.
\)
Since $A$ and $B$ commute,
\(
AB=BA.
\)
Using the second reflection identity, we obtain
\[
AB=AA^*U.
\]
On the other hand, since $A$ commutes with $U$,
\[
BA=A^*UA=A^*AU.
\]
Therefore,
\(
AA^*U=A^*AU.
\)
Right multiplication by $U^*$ yields
\(
AA^*=A^*A.
\)
Thus $A$ is normal.
Similarly, using $A=B^*U$, we obtain
\(
BB^*U=B^*BU,
\)
and hence
\(
BB^*=B^*B.
\)
Therefore, $B$ is normal.
Since $j$ was arbitrary, every component of
$\mathbf{W}$ is normal.
Let
\(
\widetilde Y
=
(\tilde{W}_1,\ldots,\tilde{W}_n).
\)
We claim that $\widetilde Y$ is a
$\Gamma_n$-contraction.
Let $q\in\mathbb{C}[z_1,\ldots,z_n]$.
By the algebra-homomorphism property of the
extension mapping,
\(
q(\widetilde Y)
=
\widetilde{q(Y)}.
\)
Consequently, by norm preservation,
\(
\|q(\widetilde Y)\|
=
\|q(Y)\|.
\)
Since $Y$ is a $\Gamma_n$-contraction,
\[
\|q(Y)\|
\leq
\sup_{\mathbf{y}\in\Gamma_n}|q(\mathbf{y})|.
\]
Hence
\begin{equation}\label{extended-denominator-bound}
\|q(\widetilde Y)\|
\leq
\sup_{\mathbf{y}\in\Gamma_n}|q(\mathbf{y})|.
\end{equation}
We now verify the required joint spectral inclusion.
Let
\(
\boldsymbol{\lambda}
\in\sigma_{\widetilde Y}(\widetilde Y).
\)
By the Taylor spectral mapping theorem,
\(
q(\boldsymbol{\lambda})
\in\sigma(q(\widetilde Y)).
\)
Therefore,
\[
\begin{aligned}
|q(\boldsymbol{\lambda})|
&\leq
r(q(\widetilde Y))\\
&\leq
\|q(\widetilde Y)\|\\
&\leq
\sup_{\mathbf{y}\in\Gamma_n}|q(\mathbf{y})|.
\end{aligned}
\]
It follows that
\(
\boldsymbol{\lambda}\in\widehat{\Gamma_n}.
\)
Since $\Gamma_n$ is polynomially convex,
\(
\widehat{\Gamma_n}=\Gamma_n.
\)
Thus
\(
\sigma_{\widetilde Y}(\widetilde Y)\subseteq\Gamma_n.
\)
Since $\widetilde Y$ is a commuting normal tuple,
its continuous joint functional calculus gives
\[
\|f(\widetilde Y)\|
=
\max_{\boldsymbol{\lambda}\in
\sigma_T(\widetilde Y)}
|f(\boldsymbol{\lambda})|
\leq
\sup_{\mathbf{y}\in\Gamma_n}|f(\mathbf{y})|
\]
for every rational function $f$ having no poles
on $\Gamma_n$.
Therefore, $\widetilde Y$ is a normal
$\Gamma_n$-contraction.
We have established that:
\begin{enumerate}
    \item $U$ is unitary;

    \item $\widetilde Y$ is a normal
    $\Gamma_n$-contraction;

    \item the extended reflection identities
    \(
    W_j
    =
    \tilde{W}_{n+1-j}^*U
    \)
    hold for every $1\leq j\leq n$.
\end{enumerate}
It follows from Theorem \ref{Main Unitary Thm}
that $\mathbf{W}$ is a
$\Gamma_{1,n}$-unitary.
In particular, its joint spectrum is contained
in $bG_{1,n}$.
By construction, $\mathcal{H}$ is invariant under
every component of $\mathbf{W}$ and
\(
\mathbf{W}|_{\mathcal{H}}
=
\mathbf{V}.
\)
Thus $\mathbf{W}$ is the desired
$\Gamma_{1,n}$-unitary extension.
Suppose that
\(
\mathbf{R}
=
(R_1,\ldots,R_n,U,Q_1,\ldots,Q_n)
\)
is another $\Gamma_{1,n}$-unitary extension of
$\mathbf{V}$ on $\mathcal{K}$ with the same
distinguished component $U$.
Since $\mathbf{R}$ is commuting,
\[
R_jU=UR_j,\quad Q_jU=UQ_j.
\]
Furthermore,
\(
R_j|_{\mathcal{H}}=V_j,
Q_j|_{\mathcal{H}}=\tilde{V}_j.
\)
By the uniqueness assertion of
Lemma \ref{commutant-minimal-extension},
\(
R_j=W_j,
Q_j=\tilde{W}_j.
\)
Consequently,
\(
\mathbf{R}=\mathbf{W}.
\)
Suppose that $U'$ is another minimal unitary
extension of $P$ on a Hilbert space
$\mathcal{K}'\supseteq\mathcal{H}$, and let
\(
\mathbf{W}'
=
(W_1',\ldots,W_n',U',
\tilde{W}_1',\ldots,\tilde{W}_n')
\)
be the corresponding $\Gamma_{1,n}$-unitary
extension.
By the uniqueness of the minimal unitary extension
of an isometry, there exists a unique unitary
operator
\[
L:\mathcal{K}\longrightarrow\mathcal{K}'
\]
such that
\[
L|_{\mathcal{H}}=I_{\mathcal{H}},
\qquad LU=U'L.
\]
In particular,
\[
L(U^{-m}h)=U'^{-m}h,
\qquad h\in\mathcal{H},\quad m\geq0.
\]
For every $h\in\mathcal{H}$ and $m\geq0$,
\[
\begin{aligned}
LW_j(U^{-m}h)
&=
L(U^{-m}V_jh)\\
&=
U'^{-m}V_jh\\
&=
W_j'(U'^{-m}h)\\
&=
W_j'L(U^{-m}h).
\end{aligned}
\]
By density,
\(
LW_j=W_j'L.
\)
Similarly,
\(
L\tilde{W}_j=\tilde{W}_j'L.
\)
Therefore, $L$ intertwines every component of
$\mathbf{W}$ with the corresponding
component of $\mathbf{W}'$.
This proves the asserted uniqueness up to
unitary equivalence fixing $\mathcal{H}$.
\end{proof}
\subsection{Equivalent characterizations of
$\Gamma_{1,n}$-isometries}
We are now in a position to establish several
equivalent characterizations of
$\Gamma_{1,n}$-isometries.
The definition of a $\Gamma_{1,n}$-isometry is
extrinsic in nature, since it requires the existence
of a $\Gamma_{1,n}$-unitary acting on a larger
Hilbert space. For applications, however, it is
desirable to characterize such tuples entirely in
terms of operators acting on the original Hilbert
space.
The fundamental equations developed in the
preceding section show that the reflection defects
of a $\Gamma_{1,n}$-contraction vanish whenever
its distinguished component is an isometry.
Indeed, if $P$ is an isometry, then $D_P=0$,
and the fundamental equations reduce to
\[
V_j=\tilde{V}_{n+1-j}^*P,\quad
\tilde{V}_j=V_{n+1-j}^*P.
\]
Conversely, Theorem
\ref{minimal-gamma1n-unitary-extension} shows that
these reflection identities, together with the
spectral-set condition on the denominator tuple,
are sufficient to construct a normal boundary
extension.
Combining these observations with the polynomial
characterization of spectral sets, the simultaneous
Wold decomposition and the Hardy-space model for
pure $\Gamma_{1,n}$-isometries, we obtain the
following equivalence theorem.
This result is particularly useful because it
connects the geometric, algebraic, spectral and
functional-model descriptions of
$\Gamma_{1,n}$-isometries.

\begin{thm}\label{characterization-gamma1n-isometries}
Let
\(
\mathbf{V}
=
(V_1,\ldots,V_{n+1},\tilde{V}_1,\ldots,\tilde{V}_n)
\)
be a commuting $(2n+1)$-tuple of bounded operators
on a Hilbert space $\mathcal{H}$.
Set
\[
P=V_{n+1},\quad
A_j=V_j,\quad B_j=\tilde{V}_{n+1-j},
\quad 1\leq j\leq n,
\quad\text{
and}
\quad
Y=(\tilde{V}_1,\ldots,\tilde{V}_n).
\]
Then the following statements are equivalent:
\begin{enumerate}
    \item $\mathbf{V}$ is a $\Gamma_{1,n}$-isometry.

    \item $\mathbf{V}$ is a $\Gamma_{1,n}$-contraction
    and $P$ is an isometry.

    \item $P$ is an isometry and
    \(
    \|p(\mathbf{V})\|
    \leq
    \|p\|_{\infty,\Gamma_{1,n}}
    \)
    for every polynomial
    $p\in\mathbb{C}[z_1,\ldots,z_{2n+1}]$.

    \item $P$ is an isometry,
    \(
    A_j=B_j^*P,B_j=A_j^*P,
    \quad 1\leq j\leq n,
    \)
    and $Y$ is a $\Gamma_n$-contraction.

    \item $\mathbf{V}$ is unitarily equivalent
    to the orthogonal direct sum of a
    $\Gamma_{1,n}$-unitary and a pure
    $\Gamma_{1,n}$-isometry of the Hardy-space
    form described in Theorem \ref{model},
    with the coefficient operators satisfying
    the conditions stated therein.

    \item $\mathbf{V}$ admits a
    $\Gamma_{1,n}$-unitary extension
    $\mathbf{W}$ on a Hilbert space
    $\mathcal{K}\supseteq\mathcal{H}$ whose
    distinguished component $U$ is the minimal
    unitary extension of $P$, that is,
    \[
    \mathcal{K}
    =
    \overline{\operatorname{span}}
    \{U^{-m}h:h\in\mathcal{H},\ m\geq0\}.
    \]

    \item $P$ is an isometry and $\Gamma_{1,n}$
    is a complete spectral set for $\mathbf{V}$.
\end{enumerate}
\end{thm}

\begin{proof}
We establish the equivalences through the
following chain of implications.

\medskip
\noindent
$(1)\Rightarrow(2)$: Suppose that $\mathbf{V}$ is a
$\Gamma_{1,n}$-isometry.
By Lemma \ref{isometry-preliminary},
$\mathbf{V}$ is a $\Gamma_{1,n}$-contraction
and its distinguished component $P$ is an
isometry.
Thus $(2)$ follows.

\medskip
\noindent
$(2)\Rightarrow(3)$:

Suppose that $\mathbf{V}$ is a
$\Gamma_{1,n}$-contraction and $P$ is an
isometry.
By the definition of a spectral set,
\[
\|f(\mathbf{V})\|
\leq
\|f\|_{\infty,\Gamma_{1,n}}
\]
for every rational function $f$ having no poles
on $\Gamma_{1,n}$.
Since every polynomial is such a rational
function, we obtain
\[
\|p(\mathbf{V})\|
\leq
\|p\|_{\infty,\Gamma_{1,n}}
\]
for every polynomial $p$.
Hence $(3)$ holds.

\medskip
\noindent
$(3)\Rightarrow(2)$:
Suppose that $P$ is an isometry and that
\[
\|p(\mathbf{V})\|
\leq
\|p\|_{\infty,\Gamma_{1,n}}
\]
for every polynomial $p$.
Since $\Gamma_{1,n}$ is polynomially convex,
the polynomial characterization of spectral
sets established earlier implies that
\(
\sigma_{\mathbf{V}}(\mathbf{V})\subseteq\Gamma_{1,n}
\)
and that the rational functional calculus
of $\mathbf{V}$ is contractive.
Consequently, $\Gamma_{1,n}$ is a spectral
set for $\mathbf{V}$.
Therefore, $\mathbf{V}$ is a
$\Gamma_{1,n}$-contraction, proving $(2)$.

\medskip
\noindent
$(2)\Rightarrow(4)$:
Suppose that $\mathbf{V}$ is a
$\Gamma_{1,n}$-contraction and $P$ is an
isometry.
By the existence theorem for fundamental
operators, there exist operators
$F_j,E_j\in\mathcal{B}(\mathcal{D}_P)$
satisfying
\[
V_j-\tilde{V}_{n+1-j}^*P=D_PF_jD_P
\quad\text{
and}
\quad
\tilde{V}_j-V_{n+1-j}^*P=D_PE_jD_P.
\]
Since $P$ is an isometry,
\(
P^*P=I.
\)
Hence
\(
D_P=(I-P^*P)^{1/2}=0.
\)
The fundamental equations therefore reduce to
\[
V_j=\tilde{V}_{n+1-j}^*P,\quad
\tilde{V}_j=V_{n+1-j}^*P,
\quad 1\leq j\leq n.
\]
Equivalently,
\(
A_j=B_j^*P,B_j=A_j^*P.
\)
We next show that $Y$ is a
$\Gamma_n$-contraction.
For every polynomial $q$ in $n$ variables,
the spectral-set inequality for $\mathbf{V}$
gives
\[
\begin{aligned}
\|q(Y)\|
&\leq
\sup_{(\mathbf{x},\mathbf{y})\in\Gamma_{1,n}}
|q(\mathbf{y})|\\
&\leq
\sup_{\mathbf{y}\in\Gamma_n}|q(\mathbf{y})|.
\end{aligned}
\]
Since $\Gamma_n$ is polynomially convex,
these inequalities imply that $Y$ is a
$\Gamma_n$-contraction.
Thus $(4)$ follows.

\medskip
\noindent
$(4)\Rightarrow(6)$:
Suppose that $P$ is an isometry, the paired
reflection identities hold, and $Y$ is a
$\Gamma_n$-contraction.
These are precisely the hypotheses of
Theorem \ref{minimal-gamma1n-unitary-extension}.
Consequently, the minimal unitary extension
$U$ of $P$ admits compatible extensions of
all the remaining components of $\mathbf{V}$,
and the resulting tuple is a
$\Gamma_{1,n}$-unitary.
This establishes $(6)$.

\medskip
\noindent
$(6)\Rightarrow(1)$:
By hypothesis, $\mathbf{V}$ is the restriction
of a $\Gamma_{1,n}$-unitary to a common invariant
subspace.
Therefore, by definition, $\mathbf{V}$ is a
$\Gamma_{1,n}$-isometry.

\medskip
\noindent
$(1)\Rightarrow(5)$:
Suppose that $\mathbf{V}$ is a
$\Gamma_{1,n}$-isometry.
By Theorem \ref{Wold Decomposition}, there exists
a unique orthogonal decomposition
\(
\mathcal{H}
=
\mathcal{H}_u\oplus\mathcal{H}_p
\)
reducing every component of $\mathbf{V}$ and
such that
\(
\mathbf{V}=\mathbf{V}_u\oplus\mathbf{V}_p,
\)
where $\mathbf{V}_u$ is a
$\Gamma_{1,n}$-unitary and $\mathbf{V}_p$
is a pure $\Gamma_{1,n}$-isometry.
By Theorem \ref{model}, the pure summand
$\mathbf{V}_p$ is unitarily equivalent to
the corresponding Hardy-space multiplication
tuple.
Consequently, $\mathbf{V}$ is unitarily equivalent
to the orthogonal direct sum of a
$\Gamma_{1,n}$-unitary and the Hardy-space tuple
described in Theorem \ref{model}.
Thus $(5)$ holds.

\medskip
\noindent
$(5)\Rightarrow(1)$:
Suppose that $\mathbf{V}$ is unitarily equivalent
to
\(
\mathbf{U}\oplus\mathbf{M},
\)
where $\mathbf{U}$ is a $\Gamma_{1,n}$-unitary
and $\mathbf{M}$ is a Hardy-space tuple satisfying
the conditions of Theorem \ref{model}.
By that theorem, $\mathbf{M}$ is a pure
$\Gamma_{1,n}$-isometry. Hence it admits a
$\Gamma_{1,n}$-unitary extension
$\widetilde{\mathbf{M}}$.
The orthogonal direct sum
\(
\mathbf{U}\oplus\widetilde{\mathbf{M}}
\)
is a commuting normal tuple whose joint spectrum
is contained in $bG_{1,n}$. Thus it is a
$\Gamma_{1,n}$-unitary.
Since $\mathbf{U}\oplus\mathbf{M}$ is its
restriction to a common invariant subspace,
$\mathbf{U}\oplus\mathbf{M}$ is a
$\Gamma_{1,n}$-isometry.
Unitary equivalence now implies that
$\mathbf{V}$ is a $\Gamma_{1,n}$-isometry.

\medskip
\noindent
$(1)\Rightarrow(7)$:
This follows from assertions $(1)$ and $(5)$
of Lemma \ref{isometry-preliminary}.

\medskip
\noindent
$(7)\Rightarrow(2)$:
Since every complete spectral set is, in
particular, a spectral set, $\mathbf{V}$ is
a $\Gamma_{1,n}$-contraction.
Together with the hypothesis that $P$ is an
isometry, this establishes $(2)$.
All seven assertions are therefore equivalent.
\end{proof}
The conjugation symmetry of $\Gamma_{1,n}$ allows
us to obtain a corresponding statement for
coisometric distinguished components.
Indeed, the adjoint tuple of a
$\Gamma_{1,n}$-contraction is again a
$\Gamma_{1,n}$-contraction. Thus, when the
distinguished component is a coisometry,
the adjoint tuple belongs to the class of
$\Gamma_{1,n}$-isometries.
\begin{cor}\label{coisometric-characterization}
Let $\mathbf{V}$ be a $\Gamma_{1,n}$-contraction
and suppose that $P=V_{n+1}$ is a coisometry.
Then $\mathbf{V}^*$ is a
$\Gamma_{1,n}$-isometry and $\Gamma_{1,n}$ is
a complete spectral set for $\mathbf{V}$.
In particular, $\mathbf{V}$ admits a
$\Gamma_{1,n}$-unitary dilation.
\end{cor}

\begin{proof}
Since $\Gamma_{1,n}$ is invariant under
coordinatewise complex conjugation, the adjoint
tuple $\mathbf{V}^*$ is a
$\Gamma_{1,n}$-contraction.
Moreover, since $P$ is a coisometry,
\(
PP^*=I.
\)
Thus $P^*$ is an isometry.
By Theorem
\ref{characterization-gamma1n-isometries},
$\mathbf{V}^*$ is a $\Gamma_{1,n}$-isometry.
Consequently, there exists a
$\Gamma_{1,n}$-unitary $\mathbf{U}$ on a
Hilbert space $\mathcal{K}\supseteq\mathcal{H}$
such that
\(
\mathbf{V}^*=\mathbf{U}|_{\mathcal{H}}.
\)
Since the distinguished boundary is invariant
under coordinatewise complex conjugation,
$\mathbf{U}^*$ is also a
$\Gamma_{1,n}$-unitary.
For a polynomial $p$, define
\[
p^\sharp(\boldsymbol{\zeta})
=
\overline{p(\overline{\boldsymbol{\zeta}})}.
\]
Then
\(
p^\sharp(\mathbf{V}^*)
=
p(\mathbf{V})^*.
\)
Since $\mathbf{V}^*$ is the restriction of
$\mathbf{U}$ to $\mathcal{H}$,
\[
p(\mathbf{V})^*
=
p^\sharp(\mathbf{U})|_{\mathcal{H}}.
\]
Taking adjoints gives
\[
p(\mathbf{V})
=
P_{\mathcal{H}}
p(\mathbf{U}^*)|_{\mathcal{H}}.
\]
Thus $\mathbf{U}^*$ is a
$\Gamma_{1,n}$-unitary dilation of $\mathbf{V}$
for polynomials.
By the equivalence between polynomial and
rational unitary dilations, it is also a
$\Gamma_{1,n}$-unitary dilation for rational
functions having no poles on $\Gamma_{1,n}$.
Hence $\Gamma_{1,n}$ is a complete spectral
set for $\mathbf{V}$.
\end{proof}
\subsection{Complete contractivity of isometric tuples}
The distinction between scalar contractivity and
complete contractivity is fundamental in the
study of rational dilation.
For an arbitrary $\Gamma_{1,n}$-contraction,
the scalar spectral-set inequalities need not
imply their matrix-valued counterparts. However,
Theorem \ref{characterization-gamma1n-isometries}
shows that the situation changes when the
distinguished component is an isometry.
In that case, the vanishing of the fundamental
reflection defects forces the tuple to admit
a normal boundary extension. Consequently,
scalar contractivity automatically upgrades to
complete contractivity.
The following corollary makes this observation
precise.
\begin{cor}\label{complete-contractivity-isometric}
Let $\mathbf{T}$ be a $\Gamma_{1,n}$-contraction
on a Hilbert space $\mathcal{H}$.
If $P=T_{n+1}$ is an isometry, then
$\Gamma_{1,n}$ is a complete spectral set for
$\mathbf{T}$.
Moreover, there exists a $\Gamma_{1,n}$-unitary
$\widetilde{\mathbf{T}}$ on a Hilbert space
$\mathcal{K}\supseteq\mathcal{H}$ such that
\[
f(\mathbf{T})
=
f(\widetilde{\mathbf{T}})|_{\mathcal{H}}
\]
for every $f\in A(G_{1,n})$, where the functional
calculi are understood through uniform polynomial
approximation.
\end{cor}

\begin{proof}
By Theorem
\ref{characterization-gamma1n-isometries},
$\mathbf{T}$ is a $\Gamma_{1,n}$-isometry.
Let $\widetilde{\mathbf{T}}$ be its minimal
$\Gamma_{1,n}$-unitary extension obtained from
Theorem \ref{minimal-gamma1n-unitary-extension}.
For every polynomial $p$, the common invariance
of $\mathcal{H}$ gives
\[
p(\mathbf{T})
=
p(\widetilde{\mathbf{T}})|_{\mathcal{H}}.
\]
Let $f\in A(G_{1,n})$. Since
\(
P(\Gamma_{1,n})=A(G_{1,n}),
\)
there exists a sequence of polynomials
$\{p_k\}_{k\geq1}$ such that
\[
\lim_{k\to\infty}
\|p_k-f\|_{\infty,\Gamma_{1,n}}=0.
\]
By the contractivity of the functional calculus
of $\mathbf{T}$,
\[
p_k(\mathbf{T})\longrightarrow f(\mathbf{T})
\]
in the operator norm.
Similarly, by the continuous joint functional
calculus of the commuting normal tuple
$\widetilde{\mathbf{T}}$,
\[
p_k(\widetilde{\mathbf{T}})
\longrightarrow f(\widetilde{\mathbf{T}})
\]
in the operator norm.
Passing to the limit in
\[
p_k(\mathbf{T})
=
p_k(\widetilde{\mathbf{T}})|_{\mathcal{H}},
\]
we obtain
\[
f(\mathbf{T})
=
f(\widetilde{\mathbf{T}})|_{\mathcal{H}}.
\]
Finally, the existence of a
$\Gamma_{1,n}$-unitary extension implies that
$\Gamma_{1,n}$ is a complete spectral set
for $\mathbf{T}$.
This completes the proof.
\end{proof}
\subsection{Connection with Hardy-space functional models}
The results established in this section show that
the structure of a $\Gamma_{1,n}$-isometry is
governed by its distinguished component.
More precisely, every $\Gamma_{1,n}$-isometry
admits a unique orthogonal decomposition into
a $\Gamma_{1,n}$-unitary and a pure
$\Gamma_{1,n}$-isometry.
The unitary summand is described by the joint
spectral theorem and the distinguished-boundary
characterization of $G_{1,n}$. Consequently,
the principal remaining problem is to obtain an
explicit representation of the pure summand.
Let $\mathbf{V}$ be a pure
$\Gamma_{1,n}$-isometry and set
\[
\mathcal{E}=\ker P^*.
\]
By Corollary \ref{wold-canonical-projections},
\(
\mathcal{H}
=
\bigoplus_{m=0}^{\infty}P^m\mathcal{E}.
\)
The classical Wold representation identifies
$P$ with the unilateral shift
\[
M_z:H^2(\mathcal{E})\longrightarrow
H^2(\mathcal{E}).
\]
Under this identification, every component
commuting with $P$ becomes a multiplication
operator with an operator-valued bounded analytic
symbol.
The reflection identities impose strong restrictions
on these symbols. In particular, they force the
symbols associated with the remaining components
to be operator-valued polynomials of degree at
most one.
The problem of characterizing pure
$\Gamma_{1,n}$-isometries therefore reduces to
determining the precise algebraic and spectral
conditions on the coefficient operators of
these linear operator-valued polynomials.
This observation forms the starting point of
the Hardy-space functional model developed in
the next section.
\section{Functional models for pure isometries}
\label{sec:pure-functional-models}
The simultaneous Wold decomposition reduces the study of $\Gamma_{1,n}$-isometries to that of normal boundary tuples and pure isometric tuples. In the latter case, the distinguished component can be realized as the unilateral shift on a vector-valued Hardy space. This realization provides a natural setting in which to investigate the remaining coordinates through the commutant of the shift. The models for the symmetrized bidisc and the tetrablock motivate this approach. The essential additional feature here is that the spectral condition involves the entire symmetrized polydisc $\Gamma_n$, rather than separate bounds on individual coordinates.
\subsection{Affine multiplier representations}
For a Hilbert space $\mathcal E$, let $H^2(\mathcal E)$ denote the space of analytic functions $f(z)=\sum_{k\ge0}z^ke_k$ with $\sum_{k\ge0}\|e_k\|^2<\infty$. We identify $\mathcal E$ with the constant functions. The operator $M_z$ is the unilateral shift, and $\ker M_z^*=\mathcal E$. For an operator-valued bounded analytic function $F$, let $M_F$ denote multiplication by $F$.
The commutant theorem for $M_z$ gives analytic symbols for the coordinates of a pure isometric tuple. However, this theorem alone places no restriction on their degrees. The next lemma isolates the role of the reflection identities: a pair of analytic multipliers related by an adjoint and a shift necessarily has affine symbols.

\begin{lem}\label{affine-pair}
Let $F,G\in H^\infty(\mathcal B(\mathcal E))$. If $M_F=M_G^*M_z$, then there exist $C,D\in\mathcal B(\mathcal E)$ such that
\[
 F(z)=C+zD^*,\quad G(z)=D+zC^*.
\]
Conversely, these formulas imply both $M_F=M_G^*M_z$ and $M_G=M_F^*M_z$.
\end{lem}
\begin{proof}
Write $F(z)=\sum_{k\ge0}F_kz^k$ and $G(z)=\sum_{k\ge0}G_kz^k$. For $e\in\mathcal E$ and $m\ge0$, the coefficient formula for the adjoint multiplier gives
\[
 M_G^*(z^me)=\sum_{k=0}^m z^{m-k}G_k^*e.
\]
Indeed, this follows by taking inner products against the monomials $z^\ell f$, which span a dense subspace. Applying the assumed identity to a constant vector yields
\[
 F(z)e=G_1^*e+zG_0^*e.
\]
Thus $F_0=G_1^*$, $F_1=G_0^*$ and $F_k=0$ for $k\ge2$. Applying the same identity to $z^me$ gives
\[
 z^mF(z)e=\sum_{k=0}^{m+1}z^{m+1-k}G_k^*e.
\]
For $m\ge1$, comparison of constant coefficients gives $G_{m+1}^*=0$. Consequently $G$ is affine as well. Set $C=F_0$ and $D=G_0$. Conversely, on identifying constant operators with their diagonal actions on the Hardy space, one has
\[
 M_G^*M_z=(D^*+M_z^*C)M_z=D^*M_z+C=M_F.
\]
Interchanging $C$ and $D$ gives the other identity.
\end{proof}
The preceding lemma identifies the precise algebraic shape of the model. A separate joint spectral condition is required to ensure that the resulting multipliers arise from the geometry of $G_{1,n}$. The following theorem combines these two requirements and gives a necessary and sufficient description of pure $\Gamma_{1,n}$-isometries.
\begin{thm}\label{model}
A commuting tuple $\mathbf V$ is a pure $\Gamma_{1,n}$-isometry if and only if it is unitarily equivalent to
\begin{equation}\label{fm-tuple}
 (M_{L_1},\ldots,M_{L_n},M_z,M_{J_1},\ldots,M_{J_n})
\end{equation}
on $H^2(\mathcal E)$, where
\begin{equation}\label{fm-symbols}
 L_j(z)=C_j+zD_{n+1-j}^*,\quad J_j(z)=D_j+zC_{n+1-j}^*,
\end{equation}
for $C_j,D_j\in\mathcal B(\mathcal E)$, $1\le j\le n$, satisfying the following conditions:
\begin{enumerate}
\item All $2n$ symbols commute pairwise at every $z\in\mathbb D$.
\item For every $\zeta\in\mathbb T$, the tuple $(J_1(\zeta),\ldots,J_n(\zeta))$ is a $\Gamma_n$-contraction.
\end{enumerate}
Moreover, one may take $\mathcal E=\ker P^*$, with $C_j$ and $D_j$ equal to the compressions of $V_j$ and $\tilde V_j$, respectively, to $\mathcal E$.
\end{thm}
\begin{proof}
Suppose first that $\mathbf V$ is a pure $\Gamma_{1,n}$-isometry.
Put $\mathcal E=\ker P^*$. By the Wold decomposition, $\mathcal H=\bigoplus_{k\ge0}P^k\mathcal E$. The mapping $\mathcal U(P^ke)=z^ke$ extends to a unitary $\mathcal U:\mathcal H\to H^2(\mathcal E)$ satisfying $\mathcal UP=M_z\mathcal U$. Every transformed coordinate commutes with $M_z$. By the shift commutant theorem there exist bounded analytic symbols $L_j,J_j$ such that
\(
 \mathcal UV_j\mathcal U^*=M_{L_j},\qquad \mathcal U\tilde V_j\mathcal U^*=M_{J_j}.
\)
The reflection identities give $M_{L_j}=M_{J_{n+1-j}}^*M_z$. Applying Lemma~\ref{affine-pair} to each pair yields \eqref{fm-symbols}, with $C_j=L_j(0)$ and $D_j=J_j(0)$. Since $\mathcal U$ identifies the wandering subspace with the constants, taking constant terms gives
\[
 C_j=P_{\mathcal E}V_j|_{\mathcal E},\quad D_j=P_{\mathcal E}\tilde V_j|_{\mathcal E}.
\]
The original tuple is commuting, so its multipliers commute. Applying each commutator to constant functions proves pointwise commutativity. Since the symbols are polynomials, commutativity persists on the closed disc.
The denominator tuple of a $\Gamma_{1,n}$-isometry is a $\Gamma_n$-contraction. Hence, for every polynomial $q$ in $n$ variables,
\[
 \|M_{q(J)}\|=\|q(M_{J_1},\ldots,M_{J_n})\|\le \sup_{y\in\Gamma_n}|q(y)|.
\]
For $w\in\mathbb D$, the reproducing kernel $k_w(z)=(1-z\bar w)^{-1}$ satisfies $M_F^*(k_we)=k_wF(w)^*e$. Taking norms gives $\|F(w)\|\le\|M_F\|$. Applying this to $q(J)$ and passing radially to $\zeta\in\mathbb T$ gives
\begin{equation}\label{fm-bound}
 \|q(J_1(\zeta),\ldots,J_n(\zeta))\|\le\sup_{y\in\Gamma_n}|q(y)|.
\end{equation}
On the circle, the affine formulas imply
\begin{equation}\label{fm-circle}
 L_j(\zeta)=\zeta J_{n+1-j}(\zeta)^*,\qquad J_{n+1-j}(\zeta)=\zeta L_j(\zeta)^*.
\end{equation}
Each symbol therefore commutes with its own adjoint, because it commutes with its reflected partner. All symbols are normal. By Taylor spectral mapping, \eqref{fm-bound} places the joint spectrum of the $J$ tuple in the polynomial hull of $\Gamma_n$, which equals $\Gamma_n$. The normal joint functional calculus now yields the rational spectral inequalities. This proves necessity.

Conversely, suppose the coefficients satisfy the stated conditions. On $L^2(\mathbb T,\mathcal E)$, with normalized Haar measure, consider the multiplication tuple
\(
 \mathbf W=(M_{L_1},\ldots,M_{L_n},M_\zeta,M_{J_1},\ldots,M_{J_n}).
\)
Here the multipliers are interpreted as boundary functions. By continuity, the pointwise commutation relations hold on the circle. Equation \eqref{fm-circle} implies the operator reflection identities for $\mathbf W$. The distinguished component $M_\zeta$ is unitary. All the remaining components are normal, as follows either pointwise or directly from the reflection identities and commutation.
For every polynomial $q$ in $n$ variables, the assumed spectral condition gives
\[
 \|q(M_{J_1},\ldots,M_{J_n})\|\le\sup_{\zeta\in\mathbb T}\|q(J(\zeta))\|\le\sup_{y\in\Gamma_n}|q(y)|.
\]
Polynomial convexity again gives joint spectral inclusion in $\Gamma_n$. By the normal joint functional calculus the denominator tuple is a normal $\Gamma_n$-contraction. Applying the characters of the commutative $C^*$-algebra generated by $\mathbf W$ to its reflection identities,  shows that its joint spectrum lies in $bG_{1,n}$. Thus $\mathbf W$ is a $\Gamma_{1,n}$-unitary.
The analytic polynomial symbols preserve $H^2(\mathcal E)$, as does multiplication by $\zeta$. Their restrictions are exactly the operators in \eqref{fm-tuple}. Thus the model is a $\Gamma_{1,n}$-isometry. Since $\bigcap_{k\ge0}z^kH^2(\mathcal E)=\{0\}$, its distinguished shift is pure. This completes the proof.
\end{proof}

\subsection{Algebraic and spectral conditions on the coefficients}
The pointwise commutation requirement in Theorem~\ref{model} can be checked using finitely many operator identities. This is useful for constructing examples and for comparing the model with fundamental-operator conditions in dilation theory. It is important that these identities do not replace the joint spectral condition.
\begin{prop}\label{fm-commutation}
Set $H_j=C_j$ and $H_{n+j}=D_j$ for $1\le j\le n$, and define the involution $i'=2n+1-i$ on $\{1,\ldots,2n\}$. Then the symbols $F_i(z)=H_i+zH_{i'}^*$ commute pairwise if and only if
\begin{align}
 [H_i,H_j]&=0,\label{fm-constant}\\
 [H_i,H_{j'}^*]&=[H_j,H_{i'}^*]\label{fm-linear}
\end{align}
for all $1\le i,j\le2n$.
\end{prop}
\begin{proof}
Expanding the commutator gives
\[
 [F_i(z),F_j(z)]=[H_i,H_j]+z\big([H_i,H_{j'}^*]-[H_j,H_{i'}^*]\big)+z^2[H_{i'}^*,H_{j'}^*].
\]
If the symbols commute, all coefficients vanish. Conversely, \eqref{fm-constant} applied to $i',j'$ and then adjointed gives the vanishing of the quadratic coefficient. Together with \eqref{fm-linear}, this proves the assertion.
\end{proof}
The spectral condition can also be expressed solely in terms of polynomial inequalities. The next consequence is convenient when verifying a proposed coefficient family without first computing its joint spectrum.
\begin{cor}\label{fm-polynomial-test}
Assume \eqref{fm-constant}--\eqref{fm-linear}. Then condition (2) of Theorem~\ref{model} is equivalent to
\[
 \sup_{\zeta\in\mathbb T}\|q(J_1(\zeta),\ldots,J_n(\zeta))\|\le\sup_{y\in\Gamma_n}|q(y)|
\]
for every polynomial $q$ in $n$ variables.
\end{cor}
\begin{proof}
Necessity follows from the spectral-set inequality. Conversely, the commutation identities and \eqref{fm-circle} imply normality on the circle. Taylor spectral mapping and polynomial convexity give joint spectral inclusion in $\Gamma_n$ for each $\zeta$. The normal joint functional calculus yields the rational inequalities.
\end{proof}

\begin{rem}
Separate coordinate norm bounds are not sufficient to characterize the model. For example, when $n\ge2$, take scalar coefficients $C_j=0$, $D_1=1$, $D_2=\cdots=D_{n-1}=0$, $D_n=-1$ (for $n=2$ this means $D_1=1,D_2=-1$). All symbols commute and satisfy the usual binomial coordinate bounds. However, $y=(1,0,\ldots,0,-1)$ does not belong to $\Gamma_n$: if it did, its representing roots would all have modulus one since $|y_n|=1$, and hence $y_{n-1}=y_n\overline{y_1}$. For $n=2$ this would give $1=-1$, and for $n>2$ it would give $0=-1$. Thus the full joint condition is indispensable.
\end{rem}

\subsection{Unitary invariants and minimal boundary extensions}
The affine model raises the question of whether the coefficient operators depend on the choice of the Hardy-space realization. Since an intertwining unitary must identify the distinguished shifts, it must also identify their wandering subspaces. The following theorem shows that this observation gives a complete unitary invariant consisting of a finite family of bounded operators.

\begin{thm}\label{fm-unitary-invariants}
Let $\mathbf V$ and $\mathbf V'$ be pure $\Gamma_{1,n}$-isometries with model coefficient families $(C_j,D_j)_{j=1}^n$ on $\mathcal E$ and $(C_j',D_j')_{j=1}^n$ on $\mathcal E'$, respectively. Then the tuples are unitarily equivalent if and only if there exists a unitary $J:\mathcal E\to\mathcal E'$ such that
\[
 JC_j=C_j'J,\quad JD_j=D_j'J,\quad 1\le j\le n.
\]
Moreover, every unitary intertwining the model tuples is of the form $I_{H^2}\otimes J$.
\end{thm}
\begin{proof}
Let $X:H^2(\mathcal E)\to H^2(\mathcal E')$ be a unitary intertwining the model tuples. In particular $XM_z=M_z'X$. Since $X$ is unitary, $XM_z^*=M_z'^*X$. Thus $X$ maps $\ker M_z^*$ onto $\ker M_z'^*$. Identifying these spaces with the constant functions gives a unitary $J=X|_{\mathcal E}$. For every $k\ge0$ and $e\in\mathcal E$,
\[
 X(z^ke)=XM_z^ke=(M_z')^kXe=z^kJe.
\]
By density of vector-valued polynomials, $X=I_{H^2}\otimes J$. Intertwining the $L_j$ and $J_j$ multipliers and comparing constant terms on constant vectors gives $JC_j=C_j'J$ and $JD_j=D_j'J$.

Conversely, suppose these identities hold. Since $J$ is unitary, they imply $JC_j^*=C_j'^*J$ and $JD_j^*=D_j'^*J$. Therefore $JL_j(z)=L_j'(z)J$ and $JJ_j(z)=J_j'(z)J$ for every $z$. The coefficientwise unitary $I_{H^2}\otimes J$ intertwines all the multipliers and the distinguished shift. This proves the equivalence and the final assertion.
\end{proof}
The boundary extension constructed in Theorem~\ref{model} acts on the vector-valued Lebesgue space. The bilateral shift on this space is generated by backward translates of the Hardy space. Consequently, the boundary extension is not merely a convenient realization; it is canonical in the sense of minimal unitary extensions.
\begin{lem}\label{fm-minimal-boundary}
The boundary extension $\mathbf W$ of the model tuple in Theorem~\ref{model} on $L^2(\mathbb T,\mathcal E)$ is minimal with respect to its distinguished unitary $M_\zeta$. It is unique up to a unitary fixing $H^2(\mathcal E)$ among boundary extensions whose distinguished component is a minimal unitary extension of $M_z$.
\end{lem}
\begin{proof}
Every vector-valued trigonometric polynomial belongs to $M_\zeta^{-m}H^2(\mathcal E)$ for some $m\ge0$, since multiplication by a sufficiently large positive power of $\zeta$ removes all negative powers. Such polynomials are dense in $L^2(\mathbb T,\mathcal E)$. Hence
\[
 L^2(\mathbb T,\mathcal E)=\overline{\bigcup_{m\ge0}M_\zeta^{-m}H^2(\mathcal E)}.
\]
Let $\mathbf W'$ be another boundary extension on $\mathcal K'$ with minimal distinguished unitary $U'$. By uniqueness of the minimal unitary extension of an isometry, there is a unique unitary $X:L^2(\mathbb T,\mathcal E)\to\mathcal K'$ fixing the Hardy space and satisfying $XM_\zeta=U'X$. If $A$ is any original coordinate and $\widehat A,\widehat A'$ are its two extensions, commutativity gives, for $h\in H^2(\mathcal E)$,
\[
 X\widehat A M_\zeta^{-m}h=X M_\zeta^{-m}Ah=U'^{-m}Ah=\widehat A'X M_\zeta^{-m}h.
\]
Density gives $X\widehat A=\widehat A'X$ for every coordinate. Thus $X$ intertwines the entire boundary tuple.
\end{proof}
In summary, the pure isometric part is determined by its wandering space and its paired constant coefficients. The affine structure encodes the reflection identities, the joint boundary spectral condition encodes the geometry of the domain, and the bilateral extension realizes these data as a normal boundary tuple. These features provide the natural starting point for functional models and conditional isometric dilations of general $\Gamma_{1,n}$-contractions.

	\section{A Beurling--Lax--Halmos theorem for pure isometries}
The functional model for pure $\Gamma_{1,n}$-isometries provides a natural setting in which to investigate their joint invariant subspaces. While the classical Beurling--Lax--Halmos theorem \cite{Lax,Halmos} describes the invariant subspaces of a vector-valued unilateral shift, invariance under the other components of a pure $\Gamma_{1,n}$-isometry imposes additional compatibility conditions. The purpose of this section is to identify these conditions explicitly and to describe the associated quotient tuples and common reducing subspaces.
Let $\mathcal E$ be a Hilbert space and let
\[
\mathbf M=(M_{L_1},\ldots,M_{L_n},M_z,M_{J_1},\ldots,M_{J_n})
\]
be the pure model of Theorem~\ref{model}, where
\[
 L_j(z)=C_j+zD_{n+1-j}^*,\qquad J_j(z)=D_j+zC_{n+1-j}^*,
 \quad 1\le j\le n.
\]
Here the symbols commute pairwise and $(J_1(\zeta),\ldots,J_n(\zeta))$ is a $\Gamma_n$-contraction for every $\zeta\in\mathbb T$. We write $H^2(\mathcal E)$ for the vector-valued Hardy space. An analytic multiplier $\Theta:\mathbb D\to\mathcal B(\mathcal F,\mathcal E)$ is called inner if $M_\Theta:H^2(\mathcal F)\to H^2(\mathcal E)$ is an isometry. We use $P_{\mathcal M}$ to denote the orthogonal projection onto a closed subspace $\mathcal M$.
\subsection{Joint invariant subspaces}
The first issue is whether restriction to a common invariant subspace preserves the pure isometric structure. This is important because it allows the functional model to be applied to the restriction itself, without imposing an additional spectral hypothesis on the restricted operators.
\begin{lem}\label{blh-restriction}
If $\mathbf V$ is a pure $\Gamma_{1,n}$-isometry on $\mathcal H$ and $\mathcal S$ is a closed common invariant subspace, then $\mathbf V|_{\mathcal S}$ is a pure $\Gamma_{1,n}$-isometry.
\end{lem}
\begin{proof}
Choose a $\Gamma_{1,n}$-unitary extension $\mathbf U$ on $\mathcal K\supseteq\mathcal H$. Since $\mathcal H$ is invariant for $\mathbf U$ and $\mathcal S$ is invariant for $\mathbf V$, the space $\mathcal S$ is invariant for every component of $\mathbf U$. Hence $\mathbf V|_{\mathcal S}=\mathbf U|_{\mathcal S}$ is a $\Gamma_{1,n}$-isometry. Put $P=V_{n+1}$ and $R=P|_{\mathcal S}$. For every $m\geq 1$, invariance gives $R^m=P^m|_{\mathcal S}$ and therefore
\[
 R^{*m}=P_{\mathcal S}P^{*m}|_{\mathcal S}.
\]
For $s\in\mathcal S$, we have $\|R^{*m}s\|\leq\|P^{*m}s\|\to0$, since $P$ is pure. Thus $R$ is a pure isometry, as required.
\end{proof}

The classical invariant-subspace theorem supplies an inner multiplier representing a shift-invariant subspace. Joint invariance under the affine symbols requires that this multiplier intertwine the original symbols with a new family of symbols. By the preceding lemma, the new family must itself represent a pure $\Gamma_{1,n}$-isometry. The next theorem identifies the precise intertwining relations and shows that the new coefficient space is the wandering space of the restricted shift.
\begin{thm}\label{blh}
Let $\mathcal S$ be a nonzero closed subspace of $H^2(\mathcal E)$. Then $\mathcal S$ is jointly invariant for $\mathbf M$ if and only if there exist a Hilbert space $\mathcal F$, an inner multiplier $\Theta:\mathbb D\to\mathcal B(\mathcal F,\mathcal E)$, and operators $C'_j,D'_j\in\mathcal B(\mathcal F)$, $1\le j\le n$, such that
\begin{align}
\mathcal S&=M_\Theta H^2(\mathcal F),\label{blh-range}\\
L_j(z)\Theta(z)&=\Theta(z)L'_j(z),\label{blh-L}\\
J_j(z)\Theta(z)&=\Theta(z)J'_j(z),\label{blh-J}
\end{align}
where
\(
 L'_j(z)=C'_j+z(D'_{n+1-j})^*,
 J'_j(z)=D'_j+z(C'_{n+1-j})^*.
\)
The primed symbols commute pairwise, and $(J'_1(\zeta),\ldots,J'_n(\zeta))$ is a $\Gamma_n$-contraction for every $\zeta\in\mathbb T$. Moreover, $\mathcal F$ is unitarily equivalent to $\mathcal S\ominus z\mathcal S$. The data are unique up to a constant unitary between coefficient spaces.
\end{thm}
\begin{proof}
Suppose $\mathcal S$ is jointly invariant. By the vector-valued Beurling--Lax--Halmos theorem, there exist $\mathcal F$ and an inner multiplier $\Theta$ satisfying \eqref{blh-range}. Regard $X=M_\Theta$ as a unitary from $H^2(\mathcal F)$ onto $\mathcal S$. If $R=M_z|_{\mathcal S}$, then $XM_z=RX$.
Define operators on $H^2(\mathcal F)$ by
\[
 A_j=X^*(M_{L_j}|_{\mathcal S})X,\quad
 B_j=X^*(M_{J_j}|_{\mathcal S})X.
\]
By Lemma~\ref{blh-restriction}, the tuple $(A_1,\ldots,A_n,M_z,B_1,\ldots,B_n)$ is a pure $\Gamma_{1,n}$-isometry. Each $A_j,B_j$ commutes with $M_z$, so the shift commutant theorem gives analytic multipliers $A_j=M_{F_j}$ and $B_j=M_{G_j}$. The reflection identities imply
\[
 M_{F_j}=M_{G_{n+1-j}}^*M_z,\quad
 M_{G_j}=M_{F_{n+1-j}}^*M_z.
\]
For clarity, if $G_{n+1-j}(z)=\sum_{k\ge0}G_kz^k$, application of the first identity to a constant vector $e\in\mathcal F$ gives
\[
 F_j(z)e=G_1^*e+zG_0^*e.
\]
Indeed, the adjoint multiplier applied to $ze$ has only the constant and first-degree terms. Applying the reversed identity to constants yields the analogous formula for $G_j$. Setting $C'_j=F_j(0)$ and $D'_j=G_j(0)$ gives $F_j=L'_j$ and $G_j=J'_j$. The necessity argument of Theorem~\ref{model} now supplies pairwise commutation and the full boundary $\Gamma_n$-condition for these symbols. In particular, these conditions are obtained in the fixed Hardy-space realization, not merely after an unspecified unitary equivalence.
From the definition of $A_j$ and $B_j$ we have
\[
 M_{L_j}X=XM_{L'_j},\quad M_{J_j}X=XM_{J'_j}.
\]
Applying these identities to constant vectors and evaluating at $z\in\mathbb D$ proves \eqref{blh-L} and \eqref{blh-J}.

 Conversely, suppose the stated data exist. The range of $M_\Theta$ is closed since $M_\Theta$ is isometric. For $f\in H^2(\mathcal F)$, the intertwining equations give
\begin{align*}
 M_{L_j}M_\Theta f&=M_\Theta M_{L'_j}f\in\mathcal S,\\
 M_{J_j}M_\Theta f&=M_\Theta M_{J'_j}f\in\mathcal S.
\end{align*}
Also $M_zM_\Theta f=M_\Theta M_zf\in\mathcal S$. Thus $\mathcal S$ is jointly invariant. Since $X$ intertwines the shifts and is unitary onto $\mathcal S$,
\[
 X\mathcal F=X(H^2(\mathcal F)\ominus zH^2(\mathcal F))
 =\mathcal S\ominus z\mathcal S,
\]
where $\mathcal F$ is identified with the constant functions. Suppose a second family of data $(\mathcal F_1,\Theta_1,C''_j,D''_j)$ gives the same subspace. The operator $Z=M_\Theta^*M_{\Theta_1}$ is a unitary from $H^2(\mathcal F_1)$ onto $H^2(\mathcal F)$ intertwining the shifts. It therefore intertwines their adjoints and maps the constant functions onto the constant functions. Its restriction is a unitary $u:\mathcal F_1\to\mathcal F$. For $k\ge0$ and $e\in\mathcal F_1$, $Z(z^ke)=z^kue$. Density of polynomials gives $Z=M_u$. Consequently,
\[
 \Theta_1(z)=\Theta(z)u,\qquad C''_j=u^*C'_ju,\qquad D''_j=u^*D'_ju.
\]
The last two identities follow by intertwining the transported multipliers and comparing constant coefficients. This proves the asserted uniqueness.
\end{proof}
\begin{rem}
The primed commutation and spectral conditions in Theorem~\ref{blh} are automatic if the affine intertwining equations hold with an inner multiplier. Indeed, those equations identify the primed tuple with the restriction, and Lemma~\ref{blh-restriction} and Theorem~\ref{model} apply. The primed symbols need not be constant.
\end{rem}
The preceding theorem also yields an intrinsic description of the induced coefficients. This description is useful when the invariant subspace is given concretely but its inner multiplier is not known explicitly.
\begin{cor}\label{blh-coefficients}
Let $\mathcal W=\mathcal S\ominus z\mathcal S$ and choose the coefficient space $\mathcal F=\mathcal W$ with $M_\Theta e=e$ for constant vectors $e\in\mathcal W$. Then
\[
 C'_j=P_{\mathcal W}M_{L_j}|_{\mathcal W},\quad
 D'_j=P_{\mathcal W}M_{J_j}|_{\mathcal W}.
\]
\end{cor}
\begin{proof}
The constant coefficient of an analytic multiplier is its compression to constant functions. Under the unitary $X=M_\Theta$, the constants are identified with $\mathcal W$. Compressing the transported operators $X^*M_{L_j}|_{\mathcal S}X$ and $X^*M_{J_j}|_{\mathcal S}X$ to the constants proves the formulas.
\end{proof}

\subsection{Quotient-space models}
Passing to orthogonal complements converts common invariance into common co-invariance. The associated compressions need not be isometries, but they retain the complete spectral inequalities of the original model. Moreover, their distinguished components are pure contractions in the sense that their adjoint powers converge strongly to zero. This provides a natural connection between the invariant-subspace theorem and dilation theory.
\begin{thm}\label{blh-quotient}
A closed subspace $\mathcal Q\subseteq H^2(\mathcal E)$ is jointly co-invariant for $\mathbf M$ if and only if
\[
 \mathcal Q=H^2(\mathcal E)\ominus M_\Theta H^2(\mathcal F)
\]
for data as in Theorem~\ref{blh}, allowing $\mathcal F=\{0\}$. The compressed tuple $\mathbf T=P_{\mathcal Q}\mathbf M|_{\mathcal Q}$ is commuting and has $\Gamma_{1,n}$ as a complete spectral set. Its distinguished component $T_{n+1}$ satisfies $T_{n+1}^{*m}\to0$ strongly. Moreover, the normal boundary extension of $\mathbf M$ is a $\Gamma_{1,n}$-unitary dilation of $\mathbf T$.
\end{thm}
\begin{proof}
The equivalence follows from Theorem~\ref{blh} applied to $\mathcal S=\mathcal Q^\perp$, since invariance of $\mathcal S$ is equivalent to co-invariance of $\mathcal Q$. The zero subspace $\mathcal S$ corresponds to $\mathcal F=\{0\}$, and $\mathcal S=H^2(\mathcal E)$ is represented by the constant identity multiplier.
Write each component $M_i$ of $\mathbf M$ relative to $H^2(\mathcal E)=\mathcal S\oplus\mathcal Q$ as
\[
 M_i=\begin{bmatrix}X_i&Y_i\\0&T_i\end{bmatrix}.
\]
The lower-right block of $M_iM_k$ is $T_iT_k$. Thus commutativity of $\mathbf M$ implies commutativity of $\mathbf T$, and induction on monomials gives
\[
 p(\mathbf T)=P_{\mathcal Q}p(\mathbf M)|_{\mathcal Q}
\]
for every polynomial $p$. Let $\mathbf N$ be the normal boundary extension on $L^2(\mathbb T,\mathcal E)$ from Theorem~\ref{model}. Since $H^2(\mathcal E)$ is invariant for $\mathbf N$, the preceding identity yields
\[
 p(\mathbf T)=P_{\mathcal Q}p(\mathbf N)|_{\mathcal Q}.
\]
At each matrix level $r$, the same identity holds with the projection onto $\mathcal Q^{\oplus r}$. For every matrix polynomial $F$, the joint spectral theorem gives
\[
 \|F(\mathbf T)\|\leq\|F(\mathbf N)\|
 \leq\sup_{\xi\in\Gamma_{1,n}}\|F(\xi)\|.
\]
Polynomial convexity of $\Gamma_{1,n}$ and the Taylor spectral mapping theorem imply $\sigma_T(\mathbf T)\subseteq\Gamma_{1,n}$. By the polynomial--rational spectral-set equivalence established earlier, the matrix inequalities extend to rational functions with no poles on $\Gamma_{1,n}$. Hence $\Gamma_{1,n}$ is a complete spectral set. Uniform polynomial approximation of such rational functions also extends the compression identity to their rational functional calculi, proving the dilation assertion.
Finally, $T_{n+1}^*=M_z^*|_{\mathcal Q}$ by co-invariance. Thus for $h\in\mathcal Q$,
\[
 \|T_{n+1}^{*m}h\|=\|M_z^{*m}h\|\longrightarrow0,
\]
which proves purity in the stated sense.
\end{proof}

\subsection{Common reducing subspaces}
Unlike invariant subspaces, reducing subspaces must be invariant under both the multipliers and their adjoints. Reduction for the distinguished shift already forces a constant coefficient-space decomposition. The remaining question is exactly which such decompositions are compatible with the affine symbols. The following theorem reduces this question to a simultaneous reducing-subspace problem for the constant coefficient operators.
\begin{thm}[Joint reducing subspaces]\label{blh-reducing}
A closed subspace $\mathcal R\subseteq H^2(\mathcal E)$ jointly reduces $\mathbf M$ if and only if $\mathcal R=H^2(\mathcal E_0)$ for a closed subspace $\mathcal E_0\subseteq\mathcal E$ reducing every $C_j,D_j$, $1\le j\le n$. In that case the restricted tuple is the pure model obtained by restricting the coefficient operators to $\mathcal E_0$.
\end{thm}
\begin{proof}
Suppose $\mathcal R$ jointly reduces $\mathbf M$ and let $Q$ be its orthogonal projection. Then $QM_z=M_zQ$ and $QM_z^*=M_z^*Q$. In particular, $Q$ preserves $\ker M_z^*=\mathcal E$. Its restriction $Q_0$ to the constants is an orthogonal projection on $\mathcal E$. For every $k\ge0$ and $e\in\mathcal E$,
\[
 Q(z^ke)=M_z^kQe=z^kQ_0e.
\]
By density, $Q=M_{Q_0}$. Consequently, $\mathcal R=H^2(\operatorname{Ran}Q_0)$.
Since $Q$ commutes with $M_{L_j}$, application to constants gives
\[
 Q_0C_je+zQ_0D_{n+1-j}^*e
 =C_jQ_0e+zD_{n+1-j}^*Q_0e.
\]
Comparison of coefficients yields $Q_0C_j=C_jQ_0$ and $Q_0D_{n+1-j}^*=D_{n+1-j}^*Q_0$. Similarly, commutation with $M_{J_j}$ yields $Q_0D_j=D_jQ_0$ and $Q_0C_{n+1-j}^*=C_{n+1-j}^*Q_0$. Thus $\mathcal E_0=\operatorname{Ran}Q_0$ reduces every coefficient operator.

Conversely, suppose $\mathcal E_0$ reduces every $C_j,D_j$. Its orthogonal projection $Q_0$ commutes with the coefficients and their adjoints. Hence $M_{Q_0}$ commutes with $M_z$ and all affine multipliers. Since $M_{Q_0}$ is self-adjoint, taking adjoints shows that it commutes with their adjoints as well. Its range $H^2(\mathcal E_0)$ therefore jointly reduces $\mathbf M$. Restriction of each multiplier gives exactly the asserted restricted symbols.
\end{proof}

The preceding theorem gives a direct criterion for irreducibility of the pure model: there is no need to examine arbitrary subspaces of the Hardy space.
\begin{cor}\label{blh-irreducible}
For $\mathcal E\ne\{0\}$, the tuple $\mathbf M$ has no nontrivial common reducing subspace if and only if the family $(C_1,\ldots,C_n,D_1,\ldots,D_n)$ has no nontrivial common reducing subspace in $\mathcal E$.
\end{cor}
\begin{proof}
This follows from the correspondence $\mathcal E_0\mapsto H^2(\mathcal E_0)$ in Theorem~\ref{blh-reducing}, which preserves the zero and full subspaces and is injective by intersection with the constants.
\end{proof}

\subsection{An illustrative invariant subspace}
For any integer $k\ge1$, the subspace $z^kH^2(\mathcal E)$ is jointly invariant for $\mathbf M$, with inner multiplier $\Theta(z)=z^kI_{\mathcal E}$ and unchanged coefficient families. If $\mathcal E\ne\{0\}$, it does not reduce the shift, since $M_z^*(z^ke)=z^{k-1}e$ for nonzero $e\in\mathcal E$. Its orthogonal complement consists of polynomials of degree less than $k$. On this quotient space, the distinguished compression is the truncated shift $N_k$ and the other compressions, under the coefficient identification with $\mathcal E^{\oplus k}$, are
\[
 I_k\otimes C_j+S_k\otimes D_{n+1-j}^*,\qquad
 I_k\otimes D_j+S_k\otimes C_{n+1-j}^*,
\]
where $S_k$ is the scalar truncated shift and $N_k=S_k\otimes I_{\mathcal E}$. In particular, $N_k^k=0$. Theorem~\ref{blh-quotient} gives a complete spectral set for this tuple. This example illustrates explicitly the distinction between invariant and reducing subspaces and the manner in which pure contractions arise from the pure isometric model.
		
\section{Failure of rational dilation via tetrablock retracts}
The preceding functional models identify important classes of $\Gamma_{1,n}$-contractions admitting normal boundary dilations. We now show that such a dilation cannot exist for every contraction associated with this domain. Our starting point is the recent preprint of Mandal and Ray \cite{MR}, which establishes failure of complete contractivity on the tetrablock through Parrott homomorphisms and cotangent operator spaces. Rather than computing the full cotangent space of the higher-dimensional domain, we exhibit an explicit linear retract onto the tetrablock. The construction preserves the origin and therefore also transfers first-order functional calculi.
Throughout, write $K_n=\Gamma_{1,n}$ and $K=\overline{\mathbb E}$. We use the zero-free descriptions
\begin{align*}
R_{x,y}(z,w)&=1+\sum_{j=1}^n(-1)^jy_jw^j
-z\sum_{j=1}^{n+1}(-1)^{j-1}x_jw^{j-1},\\
K_n&=\{(x,y):R_{x,y}(z,w)\ne0\text{ for }(z,w)\in\mathbb D^2\},\\
K&=\{(a,b,p):1-az-bw+pzw\ne0\text{ for }(z,w)\in\mathbb D^2\}.
\end{align*}
The corresponding open domains are described by nonvanishing on the closed bidisc. We use the established polynomial convexity and distinguished-boundary characterization of $K_n$ when passing from polynomial inequalities to rational dilation.

\subsection{A linear retract onto the tetrablock}
The essential geometric observation is that the constant and highest coefficients of a zero-free polynomial in the second variable already encode a tetrablock point. This is a consequence of the elementary product formula for the roots; no polarization or convexity assumption is needed.

\begin{lem}\label{leading-coeff}
Let $q(w)=c_0+c_1w+\cdots+c_nw^n$ have no zeros in $\mathbb D$, where $c_0\ne0$. Then $|c_n|\le |c_0|$. If $q$ has no zeros in $\overline{\mathbb D}$, then $|c_n|<|c_0|$ for $n\ge1$.
\end{lem}
\begin{proof}
If the degree is less than $n$, then $c_n=0$. Otherwise factor $q(w)=c_0\prod_{j=1}^n(1-\lambda_jw)$. The nonvanishing hypothesis implies $|\lambda_j|\le1$, and consequently $|c_n|=|c_0|\prod_j|\lambda_j|\le|c_0|$. For nonvanishing on the closed disc every inequality $|\lambda_j|\le1$ is strict, which proves the second assertion.
\end{proof}

The preceding estimate suggests retaining only the first numerator coordinate, the highest denominator coordinate and the distinguished coordinate. The reverse map inserts the tetrablock polynomial into the higher-degree polynomial by replacing its second variable by a power. A sign adjustment is necessary when the degree is even.

\begin{thm}\label{tetrablock-retract}
For every $n\ge1$, define linear mappings by
\begin{align*}
\rho_n(x,y)&=(x_1,y_n,x_{n+1}),\\
\iota_n(a,b,p)&=(a,0,\ldots,0,p;0,\ldots,0,b).
\end{align*}
Then $\rho_n(K_n)=K$, $\iota_n(K)\subset K_n$ and $\rho_n\iota_n=\mathrm{id}_K$. The same maps restrict to a holomorphic retraction between the corresponding open domains.
\end{thm}
\begin{proof}
Fix $(x,y)\in K_n$ and $z\in\mathbb D$. The polynomial $R_{x,y}(z,\cdot)$ is zero-free in $\mathbb D$. Its constant coefficient is $1-zx_1$, which is nonzero, and its coefficient of $w^n$ is $(-1)^n(y_n-zx_{n+1})$. Lemma \ref{leading-coeff} yields
\begin{equation}\label{ratio}
 |y_n-zx_{n+1}|\le |1-zx_1|.
\end{equation}
Thus for every $w\in\mathbb D$,
\[
1-zx_1-w(y_n-zx_{n+1})\ne0,
\]
 since the absolute value of the second term is strictly less than that of the first. Hence $\rho_n(x,y)\in K$.

Conversely, for $(a,b,p)\in K$, direct substitution yields
\[
R_{\iota_n(a,b,p)}(z,w)=1-az+(-1)^n(b-pz)w^n.
\]
Put $v=(-1)^{n+1}w^n$. Then this expression equals $1-az-bv+pzv$, which is nonzero whenever $z,w\in\mathbb D$, since $v\in\mathbb D$. This proves $\iota_n(K)\subset K_n$. The identity $\rho_n\iota_n=\mathrm{id}_K$ follows immediately from the coordinate formulas and also establishes surjectivity of $\rho_n$.

For the open domains the same proof applies with $z,w\in\overline{\mathbb D}$. In the projection argument the strict version of Lemma \ref{leading-coeff} gives strict inequality in \eqref{ratio}, even when $|w|=1$. In the inclusion argument $|v|\le1$. Both maps therefore preserve the open domains as asserted.
\end{proof}

\subsection{Transfer of spectral sets and complete spectral sets}
The retraction is especially useful because its coordinate functions are linear. Polynomial functional calculi consequently commute with both maps. The following result explains why failure of rational dilation on the smaller domain cannot disappear after embedding it in the larger one.

\begin{thm}\label{retract-transfer}
Let $X\subset\mathbb C^d$ and $Y\subset\mathbb C^e$ be compact sets. Suppose polynomial maps $i:X\to Y$ and $r:Y\to X$ satisfy $ri=\mathrm{id}_X$. If $X$ is a spectral set for a commuting tuple $A$, then $Y$ is a spectral set for $B=i(A)$. Moreover, $X$ is a complete spectral set for $A$ if and only if $Y$ is a complete spectral set for $B$.
\end{thm}
\begin{proof}
By Taylor spectral mapping, $\sigma_T(B)=i(\sigma_T(A))\subset Y$. For a rational function $f$ without poles on $Y$, the composition $f\circ i$ is rational without poles on $X$. Compatibility of rational functional calculus gives
\[
\|f(B)\|=\|(f\circ i)(A)\|\le\sup_X|f\circ i|\le\sup_Y|f|.
\]
The same calculation at every matrix level proves the forward implication for complete spectral sets. Conversely, $r(B)=A$: indeed the polynomial $ri-\mathrm{id}$ vanishes on $X$, so its value at $A$ vanishes by the spectral inequality. For any matrix rational function $F$ without poles on $X$, $F\circ r$ has no poles on $Y$, and
\[
\|F(A)\|=\|(F\circ r)(B)\|\le\sup_Y\|F\circ r\|=\sup_X\|F\|.
\]
The last equality follows from surjectivity of $r$. This proves the converse.
\end{proof}

We may now apply the geometric construction directly to the counterexample of Mandal and Ray. The substantive external input is their stated existence theorem for the tetrablock, not a claim about a dilation restricted to a particular ambient space.

\begin{thm}\label{failure-all-n}
Assuming the tetrablock counterexample established in \cite{MR}, rational dilation fails on $\Gamma_{1,n}$ for every positive integer $n$.
More explicitly, let $(A,B,P)$ be a tetrablock contraction for which $K$ is not a complete spectral set. Then the tuple
\[
\mathbf T=(A,0,\ldots,0,P;0,\ldots,0,B)
\]
has $K_n$ as a spectral set but not as a complete spectral set. In particular it admits no $\Gamma_{1,n}$-unitary dilation.
\end{thm}
\begin{proof}
By Theorems \ref{tetrablock-retract} and \ref{retract-transfer}, $K_n$ is a spectral set for $\mathbf T=\iota_n(A,B,P)$. If it were a complete spectral set, then $K$ would be a complete spectral set for the original tuple, a contradiction.

More explicitly, choose a matrix rational function $F$ with no poles on $K$ for which $\|F(A,B,P)\|>\sup_K\|F\|$. Define $G=F\circ\rho_n$. Then $G$ has no poles on $K_n$ and
\[
G(\mathbf T)=F(A,B,P),\qquad \sup_{K_n}\|G\|=\sup_K\|F\|.
\]
Thus $G$ witnesses failure of complete contractivity with exactly the same norm ratio. Finally, any normal boundary dilation would give the matrix spectral inequality by compression and the joint spectral theorem, contradicting this witness.
\end{proof}

\subsection{Cotangent spaces and first-order homomorphisms}
The previous argument already proves the desired failure theorem using the cited tetrablock result. Nevertheless, its relation to the first-order approach of Mandal and Ray is worth making explicit. The linear retract identifies the smaller cotangent operator space as a completely complemented subspace of the larger one.
For a bounded domain $\Omega$ containing the origin, write $A(\Omega)$ for its uniform algebra of functions continuous on the closure and holomorphic in the domain, with matrix norms given by the supremum of pointwise matrix norms. Let $\mathfrak m_\Omega$ be the ideal of functions vanishing at the origin and let
\[
\mathcal C_\Omega=\mathfrak m_\Omega/\overline{\mathfrak m_\Omega^2},
\]
where the square denotes the linear span of products. Equip this quotient with its operator-space quotient norms.

\begin{prop}\label{cotangent-retract}
The pullbacks by $\rho_n$ and $\iota_n$ induce complete contractions
\[
R:\mathcal C_{\mathbb E}\longrightarrow\mathcal C_{G_{1,n}},\qquad
I:\mathcal C_{G_{1,n}}\longrightarrow\mathcal C_{\mathbb E}
\]
with $IR=\mathrm{id}$. In particular $R$ is a complete isometry and $RI$ is a completely contractive projection onto its range.
\end{prop}
\begin{proof}
The two maps preserve closures and interiors, so composition defines unital homomorphisms of the uniform algebras. The supremum norm estimate holds at every matrix level. Both maps fix the origin and therefore carry the corresponding maximal ideals and closures of their squares into one another. Taking quotient matrix norms gives complete contractions $R$ and $I$. The identity $\rho_n\iota_n=\mathrm{id}$ implies $IR=\mathrm{id}$ on quotient classes. At every matrix level, for an element $u$ of the smaller quotient,
\[
\|u\|=\|I^{(m)}R^{(m)}u\|\le\|R^{(m)}u\|\le\|u\|.
\]
It follows that $R$ is completely isometric. Also $(RI)^2=RI$ and all its matrix amplifications are contractive.
\end{proof}

By the identification stated in \cite{MR}, this gives a completely complemented copy of $\operatorname{MIN}(\ell_1^2\oplus_\infty\mathbb C)$ inside $\mathcal C_{G_{1,n}}$. This does not identify the full cotangent operator space of the higher-dimensional domain.

To clarify the operator-theoretic mechanism, consider a tuple of first-order nilpotents. The ensuing formula shows directly that the retract preserves Parrott-type calculi whenever the original counterexample is of that form.

\begin{prop}\label{parrott-transfer}
Let $A_1,A_2,A_3$ be operators on a Hilbert space $\mathcal H_0$, and set $N_j=\left(\begin{smallmatrix}0&A_j\\0&0\end{smallmatrix}\right)$ on $\mathcal H_0\oplus\mathcal H_0$. Suppose $(N_1,N_2,N_3)$ has $K$ as a spectral set but not as a complete spectral set. Then $\iota_n(N_1,N_2,N_3)$ is a counterexample of the same first-order form on $K_n$. For any function $f$ holomorphic near $K_n$, its calculus is
\[
 f(\iota_n(N))=\begin{pmatrix} f(0)I & B_f\\0&f(0)I\end{pmatrix},
\]
where
\[
B_f=\partial_{x_1}f(0)A_1+\partial_{y_n}f(0)A_2+\partial_{x_{n+1}}f(0)A_3.
\]
\end{prop}
\begin{proof}
All products of two component operators vanish. Therefore the Taylor expansion at the origin reduces in the holomorphic functional calculus to the constant and linear terms. Only three coordinates of $\iota_n(N)$ are nonzero, giving precisely the displayed formula. The spectral and complete spectral assertions follow from Theorem \ref{retract-transfer}.
\end{proof}

\end{document}